\documentclass[11pt,reqno]{amsart} 

\usepackage{amsmath,amssymb,amsfonts,amsthm,mathtools}
\usepackage{mathrsfs}
\usepackage{enumitem}
\usepackage{hyperref}
\usepackage{geometry} 
\usepackage{ulem}
\usepackage{longtable}
\usepackage{xcolor}

\hypersetup{colorlinks=true,linkcolor=black,citecolor=black,urlcolor=black}

\numberwithin{equation}{section}

\newtheorem{theorem}{Theorem}[section]
\newtheorem{proposition}{Proposition}[section]
\newtheorem{lemma}{Lemma}[section]

\newtheorem{remark}{Remark}[section]

\theoremstyle{definition}
\newtheorem{definition}{Definition}[section]

\newcommand{\R}{\mathbb R}
\newcommand{\N}{\mathbb N}
\newcommand{\eps}{\varepsilon}
\newcommand{\dd}{\mathrm d}
\newcommand{\Div}{\operatorname{div}}
\newcommand{\curl}{\operatorname{curl}}
\newcommand{\tr}{\operatorname{tr}}

\newcommand{\norm}[1]{\|#1\|}

\newcommand{\wt}{\widetilde}
\newcommand{\wh}{\widehat}
\newcommand{\ol}{\overline}
\newcommand{\cA}{\mathcal A}
\newcommand{\cB}{\mathcal B}
\newcommand{\cC}{\mathcal C}
\newcommand{\cD}{\mathcal D}
\newcommand{\cE}{\mathcal E}

\newcommand{\cG}{\mathcal G}

\newcommand{\cK}{\mathcal K}
\newcommand{\cL}{\mathcal L}

\newcommand{\cP}{\mathcal P}
\newcommand{\cR}{\mathcal R}
\newcommand{\cS}{\mathcal S}

\title[Degenerate Compressible Navier--Stokes Equations]
{Global Regular Solutions and Inviscid Limit for the Multidimensional Degenerate Compressible Navier--Stokes Equations with Large Initial Mass}

\author{Didier Bresch}
\address[Didier Bresch]{ LAMA, UMR CNRS 5127, Universit\'e Savoie Mont Blanc,
B\^at. Le Chablais, Campus Scientifique 73376 Le Bourget du Lac, France}
\email{\tt didier.bresch@univ-smb.fr}

\author{Jiawen Zhang}
\address[Jiawen Zhang]{School of Mathematical Sciences, Shanghai Jiao Tong University, Shanghai 200240, P. R. China.}
\email{\tt  zhangjiawen317@sjtu.edu.cn}

\author{Shengguo Zhu }
\address[Shengguo Zhu]{School of Mathematical Sciences, CMA-Shanghai, and MOE-LSC, Shanghai Jiao Tong University, Shanghai 200240, P. R. China.}
\email{\tt  zhushengguo@sjtu.edu.cn}

\date{\today}

\allowdisplaybreaks[4]
\begin{document}

\begin{abstract}
We study the Cauchy problem for the barotropic compressible Navier--Stokes equations with degenerate viscosity coefficients as in the shallow water equations in spatial dimensions $n=2,3$. When vacuum occurs, the momentum equations degenerate in both time evolution and spatial dissipation, making it difficult to maintain the smoothing mechanism and propagate regularity of the fluid velocity globally in time. For positive finite-mass density profiles prepared on a mass-preserving long-wave scale and for velocities generated by expanding solutions of the Burgers equation, we prove the global existence and uniqueness of regular solutions with far-field vacuum when the adiabatic exponent $\gamma>1+\frac{1}{n}$. The initial density is obtained by spreading a prescribed mass, however large, over a sufficiently large spatial scale. By combining estimates for the effective velocity with a div-curl energy structure, we establish global-in-time energy estimates that are uniform in the viscosity strength $\nu\in(0,1]$. These uniform estimates further imply that the regular solutions of the compressible Navier--Stokes equations converge strongly, with conserved total mass, to those of the compressible Euler equations on every finite time interval as $\nu \to 0$.  
\end{abstract}



\maketitle

\tableofcontents

\section{Introduction}

We study the global well-posedness of regular solutions for the following barotropic compressible Navier--Stokes equations (\textbf{CNS}) with degenerately density-dependent viscosity coefficients in $\R^n$ ($n=2$ or $3$):
\begin{equation}\label{eq:1.1}
\begin{cases}
\partial_t\rho^\nu+\Div_x(\rho^\nu u^\nu)=0,\\[6pt]
\partial_t(\rho^\nu u^\nu)+\Div_x(\rho^\nu u^\nu\otimes u^\nu)
+\nabla_x P(\rho^\nu) =\nu\Div_x \mathbb{T}^\nu,
\end{cases}
\end{equation}
with the initial data:
\begin{equation}\label{inin}
(\rho^\nu,u^\nu)|_{t=0}=(\rho_0^\nu,u_0^\nu),
\end{equation}
and the far-field asymptotic condition:
\begin{equation}\label{eq:1.4}
\rho^\nu (t,x)\to0
\qquad\text{as $|x|\to\infty$} \quad  \text{for each fixed $t\geq 0$}.
\end{equation}
Here $t\geq0$ and $x=(x_1,\cdots\!,x_n)^\top\in\mathbb R^n$ denote the time and Eulerian spatial coordinates, respectively. $\rho^\nu=\rho^\nu(t,x)\geq0$ is the density and  $u^\nu=u^\nu(t,x)\in\mathbb R^n$ is the velocity, $\nu\in(0,1]$ is the viscosity strength, and $P$ is the pressure. For polytropic fluids, the constitutive relation is given by $P(\rho^\nu)=K(\rho^\nu)^\gamma$,
where $K$ is a positive constant,  and   $\gamma>1$ the adiabatic exponent. $\mathbb{T}^\nu$ is the viscous stress tensor
\begin{equation}\label{fandan}
\mathbb{T}^\nu=2\mu(\rho^\nu)D(u^\nu)
+\lambda(\rho^\nu)(\Div_x u^\nu)\mathbb I_n,
\end{equation}
where $D(u^\nu):=\frac12\big(\nabla_x u^\nu+(\nabla_x u^\nu)^\top\big)$ is the deformation tensor, $\mathbb I_n$ is the $n\times n$ identity matrix, and $\mu(\rho^\nu)$ and $\lambda(\rho^\nu)+\frac{2}{n}\mu(\rho^\nu)$ are the shear and bulk viscosity coefficients, respectively, satisfying, for some constant $\delta>0$,
\begin{equation}\label{eq:1.3}
\mu(\rho^\nu)=\alpha(\rho^\nu)^\delta, \quad \lambda(\rho^\nu)=\beta(\rho^\nu)^\delta \qquad
\text{with} \ \ \alpha>0 \ \ \text{and} \ \ 2\alpha+n\beta\geq0.
\end{equation}

In this paper, we focus on the case when $\delta=1$. In particular, when $n=2$, $\delta=1$, and $\gamma=2$, system \eqref{eq:1.1} with \eqref{fandan}--\eqref{eq:1.3} corresponds to a physically important model---the viscous shallow water equations:
\begin{equation}\label{shallow}
\begin{cases}
\rho^\nu_t+\Div_x(\rho^\nu u^\nu)=0,\\[6pt]
(\rho^\nu u^\nu)_t+\Div_x(\rho^\nu u^\nu\otimes u^\nu)+ K\nabla_x (\rho^\nu)^2 =2\nu\alpha\Div_x(\rho^\nu D(u^\nu))+\nu\beta \nabla_x(\rho^\nu\Div_x u^\nu).\hspace{-8mm} 
\end{cases}
\end{equation}
In this case, $\rho^\nu$ denotes the height of the fluid surface and $u^\nu\in \mathbb{R}^2$ denotes the horizontal velocity. Moreover, if $\beta=0$, \eqref{shallow} is the viscous Saint--Venant system studied at the level of global entropy weak solutions. We refer to \cite{BP,BreschNoble2011,Gent,gpm,Lions,Mar,oran} and the references therein for more details
on different shallow-water type systems.

\subsection{Background and related results}

The study of vacuum is crucial for understanding compressible viscous flows. In fact, far-field vacuum is a natural condition for a fluid of finite mass in $\R^n$, since a positive far-field density would imply infinite total mass. The presence of vacuum leads to a degeneracy in the time evolution of \textbf{CNS}, which poses substantial challenges in establishing global well-posedness of large-data solutions; see, for example, \cite{Feireisl,Lions}. When the viscosity coefficients are constants ($\delta=0$ in \eqref{eq:1.3}), some singular behaviors of solutions with vacuum to \textbf{CNS}  have been observed, such as the failure of continuous dependence on initial data due to Hoff--Serre \cite{Hoff1991FailureContinuousDependence}, and the non-conservation of total momentum proved by Xin--Zhu \cite{Xin2021WellPosedness}. These counterintuitive behaviors can be attributed to the unphysical assumption that the viscosity coefficients are constants when one utilizes such a kind of \textbf{CNS} to deal with the vacuum problems in viscous fluids,  which makes the vacuum exert a force on the fluid at the interface that separates the vacuum and the fluid, according to the classical impulse-momentum theorem ({\it cf}. \cite{Goldstein2001ClassicalMechanics}). Thus, viscous compressible fluids near the vacuum should be better modeled by the degenerate \textbf{CNS}, which can be derived from the Boltzmann equations through the Chapman--Enskog expansion; see Chapman--Cowling \cite{ChapmanCowling}.

The \textbf{CNS} with density-dependent viscosity coefficients, as shown in \eqref{fandan} for barotropic flows, has received extensive attention in recent years. When vacuum appears, the momentum equations are degenerate both in the time evolution and spatial dissipation, which makes it formidable to establish the propagation and mollification mechanisms of the regularity of solutions. In the multi-dimensional (\text{M-D}) spaces, a fundamental structural development is the BD entropy estimate obtained by Bresch--Desjardins \cite{BreschDesjardins}. When the $(\mu,\lambda)(\rho^\nu)$ satisfy 
\begin{equation}\label{bd-relation}
\lambda(\rho^\nu)=2(\rho^\nu\mu'(\rho^\nu)-\mu(\rho^\nu)),
\end{equation}
this entropy estimate provides additional control of density gradients and is crucial to the compactness theory for weak solutions. Early existence results for \eqref{eq:1.1} with \eqref{fandan} and \eqref{bd-relation} included a drag term or a singular cold pressure \cite{BreschDesjardins,BDZ2015}. For the same equations without these terms, Mellet--Vasseur \cite{MV2007} established a compactness result for weak solutions. Vasseur--Yu \cite{VasseurYu} proved the global existence of weak solutions in torus $\mathbb{T}^n$ ($n=2$ or $3$) for $(\mu,\lambda)=(\alpha\rho^\nu,0)$ via a quantum capillarity regularization inspired by the approximation of Bresch--Desjardins \cite{BD2006}; see also \cite[Sections 4--5]{Rousset2017}. Li--Xin \cite{LiXin} independently obtained global weak solutions using a different approximation scheme. In $\mathbb{T}^3$, Bresch--Vasseur--Yu \cite{BVY} treated $(\mu,\lambda)$ satisfying \eqref{eq:1.3} and \eqref{bd-relation} for $\delta\in(\frac{2}{3},4)$, and Alazard--Bresch \cite[Appendix A]{AlazardBresch2020} removed the upper restriction
on $\delta$. In the whole space, Antonelli--Hientzsch--Spirito \cite{AHS2021} and Carles--Carrapatoso--Hillairet \cite{CCH} constructed the global weak solutions for $\gamma>1$ and $(\mu,\lambda)=(\alpha\rho^\nu,0)$.  However, the uniqueness problem of these M-D weak solutions is widely open due to their fairly low regularity.

For the global regularity theory of degenerate \textbf{CNS} with vacuum, when $(\mu,\lambda)$ satisfy \eqref{eq:1.3} and \eqref{bd-relation}, with $\delta \in (\frac{1}{2},1]$ and $\gamma\in (1,\infty)$ in $\mathbb{R}^2$ and  $\delta \in  (7-2\sqrt{10},1]$ and $\gamma\in (1,6\delta-3)$ in $\mathbb{R}^3$, Chen--Zhang--Zhu \cite{CZZ1,CZZ2} established global well-posedness of smooth solutions with large spherically symmetric data; see also Huang--Li \cite{HuangLi} for the 3-D  spherical symmetric flow when  $\delta>1$. Furthermore, for the case $\delta=1$, even when $\rho_0$ is compactly supported, under the setting of the vacuum free boundary problem, it is proved in  Chen--Zhang--Zhu \cite{CZZ3} that the solutions with large data of spherical symmetry remain globally regular and unique in two and three spatial dimensions.  When there is no symmetry imposed on the initial data, by fully exploiting the ``quasi-symmetric hyperbolic''--``degenerate elliptic'' coupled structure to control the behavior of the fluid velocity, Xin--Zhu \cite{XinZhu} established the global well-posedness for 3-D regular solutions of \eqref{eq:1.1} with vacuum for $(\mu,\lambda)$ satisfying \eqref{eq:1.3} with $\delta>1$, small initial density, and possibly large expanding initial velocities. In the presence of quantum capillarity, Haspot \cite{Has-MA} first established the global strong solution with large data away from the vacuum for $n\geq 2$, $\gamma=1$, and $(\mu,\lambda)=(\alpha\rho^\nu,0)$; see also \cite{CJZ,GuHuangLei} for  the global existence of  large-data regular  solution of this model with far-field vacuum and  $\gamma>1$ in $\mathbb{R}^2$ and $\mathbb{R}^3$.

A further question is whether one can establish global-in-time
 estimates, uniform in $\nu$, for solutions of
\eqref{eq:1.1}--\eqref{eq:1.3}, thereby obtaining a global regular solution of the following compressible Euler equations (\textbf{CE}) with initial data $(\rho,u)|_{t=0}=(\rho_0,u_0)$ and far-field vacuum:
\begin{equation}\label{eq:2.15}
\begin{cases}
\partial_t\rho+\Div_x(\rho u)=0,\\[4pt]
\partial_t(\rho u)+\Div_x(\rho u\otimes u)+K\nabla_x\rho^\gamma=0.
\end{cases}
\end{equation}

An important idea for solving this question is to regard inviscid flow as viscous flow with vanishing physical viscosity, which can date back to \cite{guy,H1,R1,R2,stoke}. Serre \cite{Serre} and Grassin \cite{Grassin} proved the global well-posedness for smooth solutions of \eqref{eq:2.15} with vacuum if the initial sound speed $\rho_0^{(\gamma-1)/2}$ is sufficiently small in $H^k$ ($k>\frac{n}{2}+1$). For regular solutions with vacuum, the local-in-time inviscid limit from \textbf{CNS} \eqref{eq:1.1} with degenerate viscosities \eqref{eq:1.3} to \textbf{CE} \eqref{eq:2.15} has been rigorously justified in \cite{ChenChenZhu2022,Ding,Geng} in two and three spatial dimensions. Later, for the case  $\delta>1$,  under suitable smallness conditions on $\rho_0^\nu$ and an expansion condition on $u_0^\nu$, Geng--Li--Zhu \cite{GengLiZhu2023} established the global inviscid limit of regular solutions with vacuum from the degenerate \textbf{CNS} \eqref{eq:1.1}  to \textbf{CE} \eqref{eq:2.15} in $\mathbb{R}^3$ by reformulating \eqref{eq:1.1} into a “quasi-symmetric hyperbolic"--“degenerate elliptic" coupled system, which connects the inviscid limit with the theory of \textbf{CE} developed by Grassin and Serre \cite{Grassin,Serre}.

\subsection{The problem and main difficulties of the paper}

Despite these advances, few global regularity and inviscid-limit results exist for degenerate \textbf{CNS} in $\mathbb{R}^n$ with vacuum, without symmetry or capillarity. The results established in \cite{GengLiZhu2023,XinZhu} apply to the case $\delta>1$, however, leaving out the regime $0<\delta\leq 1$, which includes the case of shallow water equations. Therefore, our objective is to prove the global well-posedness of regular solutions with far-field vacuum to the Cauchy problem of  \eqref{eq:1.1} with $\delta=1$ (in \eqref{eq:1.3})  in two and three spatial dimensions, and then establish the global-in-time vanishing viscosity limit from the M-D degenerate \textbf{CNS} to the M-D \textbf{CE}.

To deal with the degeneracies, when $\rho^\nu$ approaches zero, of both time evolution and spatial dissipation in the momentum equations $\eqref{eq:1.1}_2$ with $\delta=1$ in \eqref{eq:1.3}, we divide $\eqref{eq:1.1}_2$ by the positive density $\rho^\nu$, such  that these degeneracies  can be transferred to the possible singularity of a source term in the following  parabolic system of $u^\nu$:
\begin{equation}\label{chuyi}
\underbrace{\partial_t u^\nu+u^\nu\cdot\nabla_xu^\nu +\nu Lu^\nu}_{\text{parabolic principal part}}+\underbrace{K\gamma(\rho^\nu)^{\gamma-1}\Psi^\nu}_{\text{pressure term}}=\underbrace{\nu\Psi^\nu\cdot Q(u^\nu)}_{\text{source term}},
\end{equation}
where $\Psi^\nu:=\nabla_x\log\rho^\nu$ and
\begin{equation}\label{LQ}  
Lu^\nu:=-\alpha \Delta_x u^\nu-(\alpha+\beta)\nabla_x\Div_x u^\nu,\qquad Q(u^\nu):= 2\alpha D(u^\nu)+\beta(\Div_x u^\nu)\mathbb{I}_n.
\end{equation}
In this case, $\Psi^\nu$ becomes an important quantity describing the density's singular behavior toward the far-field vacuum. Nevertheless, we still need to address two major obstacles, which will be shown in the following \S 1.2.1--\S1.2.2.

\subsubsection{Identify the appropriate background equations}

The structure revealed by equation \eqref{chuyi} motivates us to construct a density with far-field vacuum whose amplitude and logarithmic gradient are arbitrarily small so that both the pressure term and the source term are perturbative. At first sight, the parabolic principal part should be the leading term of equation \eqref{chuyi}. However, this observation does not yet account for the spatial scale associated with the smallness of $\Psi^\nu$. To see this, fix $\varepsilon>0$ and let $g(y)$ be a positive function with $\|\nabla_y\log g\|_{L^\infty_y}\leq 1$. Then $\varepsilon^k g^\varepsilon(\varepsilon x)$ with $k\in \R$ has an amplitude $\varepsilon^k$ and a logarithmic gradient bounded by $\varepsilon$ in the variable $x$ independent of $k$. This motivates the following concept called long-wave scaling.

\begin{definition}\label{def:long-wave-transformation}
Let $0<\varepsilon\leq1$ and $k\in\mathbb R$. The long-wave scaling with parameter $\varepsilon$
and amplitude exponent $k$ is the change of variables
\begin{equation*}
y=\varepsilon x, \qquad g^\varepsilon(y):=\varepsilon^{-k}f(\varepsilon^{-1}y).
\end{equation*}
Here $x$ is the physical spatial variable, $y$ is the
scaled spatial variable, and $g^\varepsilon$ is the
scaled profile associated with $f$.
The inverse transformation is $f(x)=\varepsilon^k g^\varepsilon(\varepsilon x)$. 
\end{definition}

Now, we introduce an auxiliary scale
$0<\varepsilon\leq1$ and the following long-wave scaling:
\begin{equation}\label{eq:1.9}
y=\varepsilon x, \qquad \rho^\nu(t,x)=\varepsilon^n\varrho^{\nu,\varepsilon}(t,y), \qquad  u^\nu(t,x)=\varepsilon^{-1} v^{\nu,\varepsilon}(t,y).
\end{equation}

Here, $\varrho^{\nu,\varepsilon} (t,y)$ and $v^{\nu,\varepsilon}(t,y)$ are scaled profiles. The amplitude $\varepsilon^{-1}$ of $u^\nu(t,x)$ has a direct kinematic interpretation: since velocity has the dimension of length per unit time, the spatial dilation $x=\varepsilon^{-1}y$, with time $t$ unchanged, naturally induces $u^\nu(t,x)=\varepsilon^{-1}v^{\nu,\varepsilon}(t,y)$, so that the particle trajectories, generated by $u^\nu(t,x)$ and $v^{\nu,\varepsilon}(t,y)$ respectively, transform consistently.  The density factor $\varepsilon^n$ makes density $\rho^\nu$ small in amplitude when the scaled density $\varrho^{\nu,\varepsilon}$ is bounded independently of $\varepsilon$. More precisely, at the initial time, the long-wave scaling gives
\begin{equation*}
\|\rho_0^\nu\|_{L^\infty_x}=\varepsilon^n \|\varrho_0^{\nu,\varepsilon}\|_{L^\infty_y},\qquad
\|\Psi_0^\nu\|_{L^\infty_x}=\varepsilon \|\psi_0^{\nu,\varepsilon}\|_{L^\infty_y},
\end{equation*}
where
$\Psi_0^\nu:=\nabla_x\log\rho_0^\nu$ and $\psi_0^{\nu,\varepsilon} :=\nabla_y\log\varrho_0^{\nu,\varepsilon}$. Thus, uniform bounds on the amplitude and logarithmic gradient of the scaled initial density $\varrho_0^{\nu,\varepsilon}$ imply that both quantities are small in the physical variable $x$. Moreover, the particular choice of the exponent $n$ is also physically important since it preserves the total mass under this change of variables:
\begin{equation*}
\int_{\mathbb R^n}\rho^\nu(t,x)\,\mathrm dx=\int_{\mathbb R^n} \varrho^{\nu,\varepsilon}(t,y)\,\mathrm dy \quad \text{for every $t\geq 0$ and $0<\varepsilon\leq 1$},
\end{equation*}
for which the density is integrable. This scaling therefore allows a small density amplitude
without requiring the total mass to be small. The precise smallness assumptions are formulated in terms
of the physical initial data $(\rho_0^\nu,u_0^\nu)$ in our  main result: Theorem \ref{thm:2.2}.

In the scaled analysis below, we suppress the superscript
$\varepsilon$ and write $(\varrho^\nu,v^\nu)$. Dividing $\eqref{eq:1.1}_2$ by $\rho^\nu$ and applying \eqref{eq:1.9} yield an enlarged system for $(\varrho^\nu,v^\nu)$ and $\psi^\nu:=\nabla_y\log\varrho^\nu$:
\begin{equation}\label{eq:1.12}
\begin{cases}
\partial_t\varrho^\nu+v^\nu\cdot\nabla_y\varrho^\nu+\varrho^\nu\Div_yv^\nu=0,\\[4pt]
\partial_t v^\nu+v^\nu\cdot\nabla_yv^\nu+\nu\varepsilon^2Lv^\nu+K\gamma\varepsilon^{2+n(\gamma-1)}(\varrho^\nu)^{\gamma-1}\psi^\nu=\nu\varepsilon^2\psi^\nu\cdot Q(v^\nu),\\[4pt]
\partial_t\psi^\nu+v^\nu\cdot\nabla_y\psi^\nu+(\nabla_yv^\nu)^\top\psi^\nu+\nabla_y\Div_yv^\nu=0.
\end{cases}   
\end{equation}
Thus, at the formal level, when the relevant scaled quantities remain bounded as $\varepsilon\to0$, the factors $(\varepsilon^2,\varepsilon^{2+n(\gamma-1)})$ suggest that the leading-order dynamics of velocity $v^\nu$ in $\eqref{eq:1.12}_2$ is governed by an inviscid Burgers equation in $\R^n$:
\begin{equation}\label{eq:1.15}
\partial_t v^\nu+v^\nu\cdot\nabla_yv^\nu=0,
\end{equation}
and the density equation $\eqref{eq:1.12}_1$ is then transported by this leading-order flow.

Consequently, we first establish the estimates in the variables $(t,y)$ and then return to the physical variables $(t,x)$ through \eqref{eq:1.9}. In \S\ref{sec:theorem}, we will choose solutions of \eqref{eq:1.15} from the class of expanding solutions as in \cite{Grassin}; see Proposition \ref{ass:bg}. Such an expansion mechanism will play an important role in our global analysis.

\subsubsection{Partial dissipation of the effective velocity and main ingredients for the large time existence result}
To explain the second difficulty more concisely, we take $\varepsilon=\nu=1$ and suppress the superscript $\nu$ of unknowns in \eqref{eq:1.12}.

Generally, estimating $\eqref{eq:1.12}_3$ in isolation at the highest derivative level will lead to a loss of derivatives due to the source term $\nabla_y\Div_y v$. To fully incorporate the quantity $\psi$ into the analysis, we introduce the effective velocity:
\begin{equation*} 
v_{\rm e}:=v+ (2\alpha+\beta)\psi.
\end{equation*}
With the coefficient $(2\alpha+\beta)$, the Lam\'e diffusion in $\eqref{eq:1.12}_2$ and the high-order source term $\nabla_y\Div_yv$ in $\eqref{eq:1.12}_3$ are transferred to a rotational
dissipation in the combined equation:
\begin{equation}\label{eq:intro-effective-ns}
\partial_t v_{\rm e} +v\cdot\nabla_y v_{\rm e} +\frac{1}{\varrho}\nabla_yP(\varrho) = \underbrace{\frac{\alpha}{\varrho}\Div_y\big(\varrho (\nabla_yv_{\rm e}-(\nabla_yv_{\rm e})^\top )\big)}_{\text{rotational
dissipation } (\mathcal{R})}+\underbrace{\beta\big(\Div v\mathbb{I}_n-(\nabla v)^\top\big)\psi}_{\text{source term } (\mathcal{S})}.
\end{equation}
It is worth emphasizing that the principal part of $\mathcal{R}$ is $-\alpha\curl_y(\curl_y v_{\rm e})$, which does not provide the full dissipation for $v_{\rm e}$ and is distinct from the spherically symmetric \textbf{CNS} in \cite{CZZ1} and the M-D \textbf{CNS} with quantum capillary in \cite{CJZ,GuHuangLei,Has-MA}. In fact,
\begin{itemize}
\item for spherically symmetric \textbf{CNS} in \cite{CZZ1}, $\mathcal{R}= \mathcal{S}=0$, equation \eqref{eq:intro-effective-ns} reduces to a transport equation:
\begin{equation*} 
\varrho(\partial_t v_{\rm e} +v\cdot\nabla_y v_{\rm e}) + \nabla_yP(\varrho) = 0,
\end{equation*}
which allows one to obtain the $L^\infty$-estimate of $v_{\rm e}$ by the characteristic method.
\smallskip
\item for the \textbf{CNS} with quantum capillary in \cite{CJZ,GuHuangLei,Has-MA}, the right-hand side of $\eqref{eq:1.12}_2$ adds with a capillary force $\alpha^2\varrho^{-1}\Div_y(\varrho\nabla_y^2\log\varrho)$. The time evolution equation of $\tilde v_{\rm e}:=v+\alpha\psi_{\rm e}$ then becomes a parabolic system:
\begin{equation*} 
\varrho (\partial_t \tilde v_{\rm e} +u\cdot\nabla_y \tilde v_{\rm e})
+\nabla_yP(\varrho)=\alpha\Div_y(\varrho\nabla_y \tilde v_{\rm e}).
\end{equation*}
which allows one to obtain the $L^\infty$-estimates of $\tilde v_{\rm e}$ by the De Giorgi--Moser iteration.
\end{itemize}
Moreover, \cite{CZZ1,CJZ,GuHuangLei,Has-MA} required $\beta=0$, so that the viscosity coefficients $(\mu,\lambda)$ satisfy the constraint \eqref{bd-relation}, which makes the BD entropy estimates available in their analysis. Such an estimate fails in the problem considered in this paper, since we do not require that $\beta=0$.

To deal with this ``partial dissipation'', we use a div-curl formulation for the perturbations of the velocity and the effective velocity around the Burgers solutions $\ol v$. Under the proper spectrum condition, Proposition \ref{ass:bg} gives a class of $\ol v$ with the expanding property $\nabla_y \ol v\sim \frac{1}{1+t}\mathbb{I}_n$. Based on this, we find that the viscosity coefficients $(\alpha,\beta)$ enter the damping terms in the equations for $F=\Div_y (v-\ol v)$ and $G=\Div_y (v_{\mathrm e}-\ol v)$ through the damping matrix
\begin{equation*}
\partial_t\begin{pmatrix}
F\\
G
\end{pmatrix}+ \frac{1}{1+t}
\begin{pmatrix}
2+\chi&-\chi\\
\chi&2-\chi
\end{pmatrix}\begin{pmatrix}
F\\
G
\end{pmatrix}=(\text{Remainder}),
 \quad \chi:=\frac{2\alpha+n\beta}{2\alpha+\beta}.
\end{equation*}
Since the off-diagonal entries have opposite signs, the mixed terms cancel when we add the two \(L^2\)-energy identities for $(F,G)$. As $\chi\geq0$, the smaller diagonal coefficient $\frac{2-\chi}{1+t}$ limits their common time weight. In closing the global energy estimates for the perturbed solutions, we find that a key ingredient is to ensure $\nabla_y(v-\ol v)\in L^1([0,\infty);L^\infty)$. So, if we assume the total energy $\mathcal E(t)$ (see \S\ref{sec:dingyi} for the definition) is uniformly bounded, the interpolation between the lowest-order estimate for $v-\ol v$ and the highest-order estimates for $(F,G)$ and $\Omega=\curl_y(v-\ol v)$ will lead to $\|\nabla_y(v-\ol v)(t)\|_{L^\infty}
\leq C(1+t)^{-1-\eta_\chi}$ with $\eta_\chi:=\min\{
\frac{6-n}{12},\,2-\chi-\frac n4 \}$. Thus, the time function is integrable when $\eta_\chi>0$, which gives precisely the upper bound on $\beta$ in \eqref{eq:2.4}. This argument thus allows $\beta\neq0$, for which the relation \eqref{bd-relation} does not hold for $(\mu,\lambda)$ when $\delta=1$. See \S\ref{sec:strategy} for the detailed reformulation and energy estimates.

\subsection{Plan of the paper}  The main new ingredients of our analysis are presented in \S\ref{sec:theorem}--\S\ref{sec:theorem2.3}. In \S\ref{sec:theorem}, we state our main results on the global well-posedness in Theorems \ref{thm:2.1}--\ref{thm:2.2} and the inviscid limit in Theorem \ref{thm:2.3}. In \S\ref{sec:strategy}, we first introduce new unknowns to enlarge the system, and then we introduce a div-curl reformulation and outline the main ideas for establishing the global energy estimates. These estimates are uniform in $\nu$ and are derived in \S\ref{sec:uniform}, which form the basis for both the global well-posedness in \S\ref{sec:theorem2.1} and the inviscid limit in \S\ref{sec:theorem2.3}. For the convenience of readers, we state the local well-posedness result (Theorem \ref{thm:local-regular}) at the beginning of \S\ref{sec:uniform} and present its proof in \S\ref{sec:loc}. As the proof follows a more standard approach, readers can leave it to a second reading. In Appendix \ref{sec:auxiliary-estimates}, we collect some auxiliary lemmas. In Appendix \ref{AppendixB}, we construct a sequence of smooth approximate initial data that will be used in \S\ref{sec:theorem2.3}.

\section{Main Theorems}\label{sec:theorem}
This section is devoted to stating the main results on the global well-posedness of regular solutions and the inviscid limit. Throughout the paper, we write $\hat t:=1+t$. For any function space $Y$ on $\mathbb{R}^n$, we use the abbreviation $Y=Y(\mathbb{R}^n)$ and the conventions
\begin{align*}
&D^{k,p}:=\big\{f\in L^1_{\mathrm{loc}}:\nabla^k f\in L^p\big\},
\qquad
D^k :=D^{k,2},\qquad \int_{\R^n} f\,\dd y=\int f,\\
&\|f\|_{Y_1\cap Y_2}:=\|f\|_{Y_1}+\|f\|_{Y_2},\qquad \|(f,g)\|_{Y}:=\|f\|_{Y}+\|g\|_{Y}.
\end{align*}
When derivatives are taken with respect to the original spatial variable $x$, we add a subscript $x$, for instance, $\nabla_x$. We denote by $[\mathcal{L}_1,\mathcal{L}_2]:=\mathcal{L}_1\mathcal{L}_2-\mathcal{L}_2\mathcal{L}_1$ the Lie bracket for operators $(\cL_1,\cL_2)$, by $B_R$ the open ball centered at the origin with radius $R$, and by $\delta_{ij}$ the Kronecker symbol: $\delta_{ij}=1$ if $i=j$ and $\delta_{ij}=0$ otherwise.   $\sum_{|\sigma|=k}$ denotes the full tensor contraction; equivalently, in a sum over standard multi-indices, the term indexed by $\sigma$ has multiplicity $k!/\sigma!$, that is, $\sum_{|\sigma|=k}|\partial^\sigma f|^2=|\nabla^k f|^2$.

\subsection{Expanding Burgers backgrounds}
The global construction is carried out around an expanding solution to the Cauchy 
problem of the inviscid Burgers equation in $[0, T]\times \mathbb{R}^n$:
\begin{equation}\label{eq:1.15'} 
v_t+v\cdot\nabla v=0,\qquad v|_{t=0}=v_0.
\end{equation}
The existence and regularity properties of the solution of \eqref{eq:1.15'} are summarized as follows.
\begin{proposition}[\cite{Grassin}]\label{ass:bg}
Let $N\geq 3$. Assume that $v_0(y)$ satisfies
\begin{equation*}
\nabla v_0\in L^\infty,
\qquad
\nabla^2v_0\in H^{N-1},\qquad\mathrm{dist}(\mathrm{Sp}(\nabla v_0(y)),\R^-)\geq \kappa>0\quad \text{for all $y\in \R^n$,}
\end{equation*}
where $\mathrm{Sp}(\mathcal{B})$ denotes the spectrum of the matrix $\mathcal{B}$ and $\R^-=(-\infty,0]$. Then problem \eqref{eq:1.15'} admits a unique global classical solution $v=\ol v$ of the form 
\begin{equation*}
\nabla\ol v(t,y) =\hat t^{-1}\mathbb I_n+\hat t^{-2}\ol\cK(t,y),
\end{equation*} 
where $\ol\cK=\ol\cK(t,y)$ is a $n\times n$ matrix. Moreover, there exists a $C_*>0$ depending only on $(n,N,v_0,\kappa)$ such that, for all $t\geq 0$, 
\begin{equation*}
\|\ol\cK(t)\|_{L^\infty}+\hat t^3\|\nabla^2 \ol v\|_{L^\infty}+\sum_{2\leq j\leq N+1} \hat t^{j+1-\frac n2}\|\nabla^j\ol v(t)\|_{L^2}\leq C_*.
\end{equation*}
\end{proposition}
\begin{remark}
{\rm Proposition \ref{ass:bg}} contains a rich class of admissible flows, such as the affine motion $\ol v(t,y)=A(t)y$ with matrix $A(t)$ solving $A'(t)+A(t)^2=0$.  The spectrum condition $\mathrm{dist}(\mathrm{Sp}(\nabla v_0(y)),\R^-)\geq \kappa>0$ is motivated by the choice of an initial velocity field that makes particles spread out. Indeed, let $Y(t;z)=z+t v_0(z)$ be the characteristic line of the Burgers equations, where $z$ is the initial particle position. The spectral condition gives $|(\nabla_{z} Y)^{-1}|\leq C_*\hat t^{-1}$ uniformly in $z$, where as a negative spectrum $\sigma$ of $\nabla_{z} v_0(z)$ would make $\nabla_{z} Y(t;z)$ singular at $t=-\sigma^{-1}$ leading to the formation of a shock; see \cite[Proposition 2]{Grassin}. The long-time expansion of $\ol v$ is described by the leading term $\hat t^{-1}\mathbb{I}_n$ in $\nabla \ol v$.    
\end{remark}

\subsection{The scaled perturbation problem}
Consider $v^\nu|_{t=0}=v_0$ and set $w^\nu=v^\nu-\ol v$. In view of \eqref{eq:1.12}, the equations for the perturbation $(\varrho^\nu,w^\nu,\psi^\nu)$ take the following form:
\begin{equation}\label{eq:2.3}
\begin{cases}
\partial_t\varrho^\nu+(w^\nu+\ol v)\cdot\nabla\varrho^\nu
+\varrho^\nu\Div(w^\nu+\ol v)=0,\\[4pt]
\partial_t w^\nu+\ol v\cdot\nabla w^\nu+w^\nu\cdot\nabla\ol v+w^\nu\cdot\nabla w^\nu\\ 
\quad =-\nu\varepsilon^2Lw^\nu+\nu\varepsilon^2\psi^\nu\cdot Q(w^\nu)
-\nu\varepsilon^2L\ol v+\nu\varepsilon^2\psi^\nu\cdot Q(\ol v)
-\varepsilon^{2+n(\gamma-1)}K\gamma (\varrho^\nu)^{\gamma-1}\psi^\nu,\hspace{-6mm} \\[4pt] 
\partial_t\psi^\nu+\ol v\cdot\nabla\psi^\nu+(\nabla\ol v)^\top\psi^\nu
+w^\nu\cdot\nabla\psi^\nu+(\nabla w^\nu)^\top\psi^\nu+\nabla\Div w^\nu =-\nabla\Div\ol v,\\[4pt] 
(\varrho^\nu,w^\nu,\psi^\nu)|_{t=0}=(\varrho_0^\nu,0,\psi_0^\nu:=\nabla\log\varrho_0^\nu).
\end{cases}
\end{equation}

Now we introduce the definition of regular solutions of the Cauchy problem  \eqref{eq:2.3}.
\begin{definition}\label{def:2.1}
Let $T>0$, $0<\varepsilon\leq1$, and $0<\nu\leq1$. A triple $(\varrho^\nu,w^\nu,\psi^\nu)$ is called a regular solution of \eqref{eq:2.3} on $[0,T]\times\mathbb R^n$ if the following properties hold:
\begin{enumerate}[label=(\roman*)]
\item $\varrho^\nu(t,y)>0$, $\psi^\nu=\nabla\log\varrho^\nu$, and \eqref{eq:2.3} holds in the sense of distributions;
\item $(\varrho^\nu,w^\nu,\psi^\nu)$ has the regularities:
\begin{align*}
&\varrho^\nu\in C([0,T];L^1), \qquad(w^\nu,\psi^\nu) \in C([0,T];L^6),\\
&(\nabla w^\nu,\nabla\psi^\nu)\in C([0,T];H^2), \quad (\varrho^\nu)^{\frac{\gamma-1}{2}}\nabla^2\psi^\nu \in C([0,T];L^2).
\end{align*}
\end{enumerate}
A solution is called global if its restriction to $[0,T]$ is a regular solution for every $T>0$.
\end{definition}

We now state the main theorem in the scaled variables $(t,y)$. 
\begin{theorem}\label{thm:2.1}
Let $n=2$ or $3$. Let $\gamma>1+\frac1n$ and $(\alpha,\beta)$ satisfy
\begin{equation}\label{eq:2.4}
\alpha>0, \qquad -\frac{2}{n}\alpha\leq\beta< \frac{8-2n}{5n-8}\alpha.
\end{equation}
Let the background $\ol v$ satisfy {\rm Proposition \ref{ass:bg}}. Assume that
\begin{equation}\label{eq:2.5}
\varrho_0^\nu>0,\qquad  \varrho_0^\nu\in L^1 , \qquad \psi_0^\nu\in L^6,\qquad \nabla\psi_0^\nu\in H^2,
\end{equation}
satisfying, for any $\nu\in (0,1]$,
\begin{equation}\label{MM}
\|\varrho_0^\nu\|_{L^1}+\|\psi_0^\nu\|_{L^6}+\big\|(\varrho_0^\nu)^\frac{\gamma-1}{2}\nabla^2\psi_0^\nu\big\|_{L^2}
+\nu \|\nabla\psi_0^\nu \|_{H^2}\leq \mathfrak{M}_0,
\end{equation}
for some constant $\mathfrak{M}_0>0$ independent of $\nu$. Then there exists $\varepsilon_0>0$, depending only on $(\alpha,\beta,\gamma,K,n,\mathfrak{M}_0,C_*)$, such that, for every $\varepsilon\in (0,\varepsilon_0]$ and $\nu\in (0,1]$, problem \eqref{eq:2.3} admits a unique global regular solution $(\varrho^\nu,w^\nu,\psi^\nu)$ in the sense of {\rm Definition \ref{def:2.1}}. Moreover, set $\chi:=\frac{2\alpha+n\beta}{2\alpha+\beta}$ and $\theta:=(\chi-1)_+$. Then for all $0<\varepsilon\leq\varepsilon_0$, $t\geq0$, and $k=1,2,3$,
\begin{equation}\label{eq:2.6}
\begin{aligned}
\varepsilon^{\frac18}\|\varrho^\nu(t)\|_{L^\infty}&\leq C\hat t^{-n+C\varepsilon^{\frac14}},\\
\|w^\nu(t)\|_{L^6}+\varepsilon^\frac{1}{4}\|\psi^\nu(t)\|_{L^6}&\leq C\hat t^{-1+\frac n6+(\theta+\frac{n-3}{6})_++C\varepsilon^\frac{1}{4}},\\
\varepsilon^{\frac{2+n(\gamma-1)}2}\big\|(\varrho^\nu)^{\frac{\gamma-1}{2}}\nabla^2\psi^\nu(t)\big\|_{L^2}
&\leq C\hat t^{\frac n2-3+\theta+C\varepsilon^\frac{1}{4}},\\ 
\|\nabla^kw^\nu(t)\|_{L^2}+\nu\varepsilon^2\|\nabla^k\psi^\nu(t)\|_{L^2} &\leq C\hat t^{\frac n2-k +\theta+C\varepsilon^\frac{1}{4}}.
\end{aligned}
\end{equation}
Here $C>0$ depends only on $(\alpha,\beta,\gamma,K,n,\mathfrak{M}_0,C_*)$ and is independent of $(\varepsilon,\nu)$. In addition, the total mass is conserved: $\|\varrho^\nu(t)\|_{L^1}=\|\varrho_0^\nu\|_{L^1}$ for all $t\geq0$.
\end{theorem}

We give some comments on Theorem \ref{thm:2.1}. 
\begin{remark}
The assumption $\varrho_0^\nu>0$ is tied to the logarithmic density formulation $\psi^\nu=\nabla\log\varrho^\nu$. The density is required to remain positive throughout $\mathbb R^n$, which excludes interior vacuum and compactly supported densities, but still allows vacuum at spatial infinity. This is consistent with the fact that {\rm\bf CNS} is a model of non-dilute fluids. Moreover, the admissible density class is nonempty and contains profiles with any prescribed positive mass. For example, each of the following positive profiles on $\R^n$ is admissible:
\begin{equation*}
\varrho_0^\nu(y)=C_0\langle y\rangle^{-p_1},\quad \varrho_0^\nu(y)=C_0e^{-\langle y\rangle^{p_2}},\quad \text{or}\quad \varrho_0^\nu(y) =C_0\langle y\rangle^{-\langle y\rangle^{p_2}}, 
\end{equation*}
where $\langle y\rangle:=(1+|y|^2)^\frac{1}{2}$, $p_1>n$, $0<p_2<1-\frac{n}{6}$, and $C_0>0$. In this case, we can choose $\mathfrak{M}_0$ sufficiently large, depending only on $(n,C_0)$ and $p_1$ or $p_2$, so that \eqref{MM} holds. 
\end{remark}

\begin{remark}
The range in \eqref{eq:2.4} contains both the Saint--Venant case $n=\gamma=2$ and $\beta=0$ and the elliptic endpoint $2\alpha+n\beta=0$.  One can check that \eqref{eq:2.4} is equivalent to
\begin{equation*}
0\leq\chi=\frac{2\alpha+n\beta}{2\alpha+\beta}<\frac{8-n}{4}.
\end{equation*}
This quantity enters the coupled equations for the divergences of the velocity and the effective velocity whose coupling matrix carries the damping generated by the background $\ol v$; see \S\ref{subsec:div-curl}. Here, the upper bound on $\chi$ ensures that $\nabla w\in L^1([0,\infty); L^\infty)$, providing sufficient damping to close the global estimates. This can be verified by the calculation \eqref{relat} in \S \ref{sec:uniform}.
\end{remark}

\begin{remark}
The restriction $\gamma>1+\frac{1}{n}$ comes from the pressure term in the global energy estimates. Expansion of the background $\ol v$ makes the density decay essentially like $\hat t^{-n}$;  the coefficient $(\varrho^\nu)^{\gamma-1}$ in the pressure term thus supplies a factor $\hat t^{-n(\gamma-1)}$. After the natural time weights are included, controlling the accumulated pressure contribution requires the factor $\hat t^{-n(\gamma-1)}$ to be integrable in time, which gives precisely the stated condition on $\gamma$.  
\end{remark}

\subsection{The result in the original variables}
\subsubsection{An interpretation based on the long-wave scale $\varepsilon$}\label{subsub-inter}
To interpret our main theorem in the original variables, we relate $(\rho_0^\nu,u_0^\nu=u_0)$ to $(\varrho_0^\nu,v_0^\nu=v_0)$ through the long-wave scaling in Definition \ref{def:long-wave-transformation}. For $0<\varepsilon\leq1$, we consider initial data satisfying
\begin{equation}\label{eq:2.9}
\rho_0^\nu(x)=\varepsilon^n\varrho_0^\nu(\varepsilon x),
\qquad
u_0(x)=\varepsilon^{-1}v_0(\varepsilon x).
\end{equation}
Then, with $\Psi_0^\nu:=\nabla_x\log\rho_0^\nu$, a direct calculation shows that $(\rho_0^\nu,\Psi_0^\nu)$ and $u_0$ have the same regularity properties as $(\varrho_0^\nu,\psi_0^\nu)$ and $v_0$ in Theorem \ref{thm:2.1} and Proposition \ref{ass:bg}, respectively. Moreover, data of the form \eqref{eq:2.9} satisfy the following scaling identities
\begin{equation}\label{eq:2.9''}
\begin{aligned}
&\|\rho_0^\nu\|_{L^1}=\|\varrho_0^\nu\|_{L^1},\qquad \|(\rho_0^\nu)^\frac{\gamma-1}{2}\nabla_x^2\Psi_0^\nu\|_{L^2}=\varepsilon^{\frac{n(\gamma-2)+6}{2}}\|(\varrho_0^\nu)^\frac{\gamma-1}{2}\nabla^2\psi_0^\nu\|_{L^2},\\[2pt]
&\|\Psi_0^\nu\|_{L^6}=\varepsilon^{1-\frac n6}\|\psi_0^\nu\|_{L^6},\quad \,  \|\nabla_x^k\Psi_0^\nu\|_{L^2} =\varepsilon^{k+1-\frac{n}{2}}\|\nabla^k\psi_0^\nu\|_{L^2}\quad \!\text{for $k=1,2,3$},\\[2pt]
&\|\nabla_x u_0\|_{L^\infty}=\|\nabla v_0\|_{L^\infty},\quad \|\nabla_x^k u_0\|_{L^2}=\varepsilon^{k-1-\frac{n}{2}}\|\nabla^k v_0\|_{L^2}\quad \text{for $2\leq k\leq N+1$},\\[2pt]
&\mathrm{dist}(\mathrm{Sp}(\nabla u_0(x)),\R^-)\geq \kappa>0\quad \text{for all $x\in \R^n$.}
\end{aligned}
\end{equation}

Let $\ol u=\ol u(t,x)$ denote the smooth solution of the Burgers equation
\begin{equation}\label{bg''}
\ol u_t+\ol u\cdot\nabla_x \ol u=0\qquad\text{with }\ol u|_{t=0}=u_0.
\end{equation}
The uniqueness in Proposition \ref{ass:bg} then identifies this solution as $\ol u(t,x):=\varepsilon^{-1}\ol v(t,\varepsilon x)$.

\subsubsection{Main theorem in $x$-coordinates} Set
\begin{equation}\label{2828}
U^\nu:=u^\nu-\ol u,\qquad \Psi^\nu:=\nabla_x\log\rho^\nu,\qquad \Psi^\nu|_{t=0}:=\Psi^\nu_0 .
\end{equation}
The following definition is the original-variable counterpart of Definition \ref{def:2.1}.
\begin{definition}\label{def:2.2}
Let $T>0$ and $0<\nu\leq1$. A pair $(\rho^\nu,u^\nu)$ is called a regular solution of \eqref{eq:1.1} on $[0,T]\times\mathbb R^n$, associated with $\nu$ and the background $\ol u$ of problem \eqref{bg''}, if
\begin{enumerate}[label=(\roman*)]
\item $\rho^\nu(t,x)>0$ and \eqref{eq:1.1} holds in the sense of distributions;
\item $(\rho^\nu,u^\nu)$ has the regularities:
\begin{align*}
&\rho^\nu \in C([0,T];L^1), \qquad(U^\nu,\Psi^\nu) \in C([0,T];L^6),\\
&(\nabla_xU^\nu,\nabla_x\Psi^\nu) \in C([0,T];H^2),\qquad (\rho^\nu)^{\frac{\gamma-1}{2}}\nabla_x^2\Psi^\nu \in C([0,T];L^2).
\end{align*}
\end{enumerate}
A solution is called global if its restriction to $[0,T]$ is a regular solution for every $T>0$.
\end{definition}

We next define the partial initial energy by
\begin{equation}\label{def-e}
\begin{aligned}
\mathfrak{e}^\nu&:=\|\Psi_0^\nu\|_{L^6}^{\frac{6}{6-n}}
+\big\|(\rho_0^\nu)^\frac{\gamma-1}{2}\nabla_x^2\Psi_0^\nu\big\|_{L^2}^\frac{2}{n(\gamma-2)+6} \\
&\qquad +\sum_{3\leq j\leq 4} \|\nabla_x^{j}u_0\|_{L^2}^\frac{2}{2j-2-n}+\sum_{1\leq j\leq 3} \nu^\frac{2}{2j+2-n}\|\nabla_x^{j}\Psi_0^\nu\|_{L^2}^\frac{2}{2j+2-n} .
\end{aligned}
\end{equation}
Then the global result for the original Cauchy problem is stated as follows.
\begin{theorem}\label{thm:2.2}
Let $n=2$ or $3$, $\gamma>1+\frac1n$, and \eqref{eq:2.4} hold. Let $(\rho_0^\nu,u_0^\nu=u_0)$ satisfy
\begin{align*}
&0<\rho_0^\nu\in L^1,\quad \Psi_0^\nu\in L^6,\quad \nabla_x\Psi_0^\nu\in H^2,\quad \nabla_xu_0 \in L^\infty,\quad \nabla_x^2u_0\in H^{2},\\[3pt]
&\mathrm{dist}(\mathrm{Sp}(\nabla_x u_0(x)),\R^-)\geq \kappa \quad \text{for some $\kappa>0$ and for all $x\in \R^n$}.
\end{align*}
Suppose that, for any $\nu\in (0,1]$, $(\rho_0^\nu,u_0,\kappa)$ satisfy 
\begin{equation}\label{M*}
\|\rho_0^\nu\|_{L^1}+\|\nabla_xu_0 \|_{L^\infty}+\delta_{2n}\|\nabla^2_xu_0\|_{L^2}+\kappa^{-1}\leq M_{\rm in},
\end{equation}
for some constant $M_{\rm in}>0$ independent of $\nu$. Then there exists $\delta_0>0$, depending only on $(\alpha,\beta,\gamma,K,n,M_{\rm in})$, such that, for every $0<\nu\leq1$, the Cauchy problem \eqref{eq:1.1}--\eqref{eq:1.3} admits a unique global regular solution $(\rho^\nu,u^\nu)$ in the sense of {\rm Definition \ref{def:2.2}} provided that
\begin{equation}\label{xiaoxing}
\mathfrak{e}^\nu\leq \delta_0\quad\text{if }n=2;\quad \qquad\mathfrak{e}^\nu\leq \delta_0 \ \ \text{and } \ (\mathfrak{e}^\nu)^\frac{1}{2}\|\nabla_x^2 u_0\|_{L^2}\leq M_{\rm in}\quad\text{if }n=3.
\end{equation}
Moreover, $\|\rho^\nu(t)\|_{L^1}=\|\rho_0^\nu\|_{L^1}$ for all $t\geq 0$, and there exists a constant $C>0$ depending only on $(\alpha,\beta,\gamma,K,n,M_{\rm in})$  and independent of $(\mathfrak{e}^\nu,\nu)$ such that, for all $t\geq0$ and $k=1,2,3$,
\begin{equation}\label{eq:2.14}
\begin{aligned}
(\mathfrak{e}^\nu)^{\frac18-n}\|\rho^\nu(t)\|_{L^\infty}
&\leq C\hat t^{-n+C(\mathfrak{e}^\nu)^{\frac14}},\\
(\mathfrak{e}^\nu)^{1+\frac n6}\|U^\nu(t)\|_{L^6}
+(\mathfrak{e}^\nu)^{\frac n6-\frac34}\|\Psi^\nu(t)\|_{L^6}
&\leq C\hat t^{-1+\frac n6+
(\theta+\frac{n-3}{6})_++C(\mathfrak{e}^\nu)^\frac{1}{4}},\\
(\mathfrak{e}^\nu)^{\frac{n}{2}-2}
\big\|(\rho^\nu)^{\frac{\gamma-1}{2}}\nabla_x^2\Psi^\nu(t)\big\|_{L^2}
&\leq C\hat t^{\frac n2-3+\theta+C(\mathfrak{e}^\nu)^\frac{1}{4}},\\
(\mathfrak{e}^\nu)^{\frac n2-k+1}\big(\|\nabla_x^kU^\nu \|_{L^2}
+\nu \|\nabla_x^{k} \Psi^\nu\|_{L^2}\big)(t)
&\leq C\hat t^{\frac n2-k+\theta+C(\mathfrak{e}^\nu)^\frac{1}{4}}.
\end{aligned}
\end{equation}
\end{theorem}

\begin{remark}
{\rm Theorem \ref{thm:2.2}} allows large initial mass $\|\rho_0^\nu\|_{L^1}$ and oscillation $\|\nabla_xu_0\|_{L^\infty}$.  These quantities are included only through the fixed bound $M_{\rm in}$, which determines the admissible threshold $\delta_0$. The admissible smallness threshold is allowed to depend on the prescribed mass $\|\rho_0^\nu\|_{L^1}$ and initial velocity gradient $\|\nabla_xu_0\|_{L^\infty}$, but the solution estimates are uniform with respect to the viscosity strength $\nu\in(0,1]$.
\end{remark}

\subsection{The global inviscid limit}

The uniform estimates in Theorem \ref{thm:2.2} allow us to construct the solution of \textbf{CE} and to identify it as the unique limit of the viscous solutions.  In analogy with \eqref{2828}--\eqref{def-e}, define 
\begin{align*}
&U:=u-\ol u,\qquad \Psi:=\nabla_x\log\rho,\qquad \Psi|_{t=0}:=\Psi_0=\nabla_x\log\rho_0,\\
&\mathfrak{e}_{\star}:=\|\nabla_x\log\rho_0\|_{L^6}^{\frac{6}{6-n}}
 +\big\|\rho_0^\frac{\gamma-1}{2}\nabla_x^3\log\rho_0\big\|_{L^2}^\frac{2}{n(\gamma-2)+6}
+\sum_{3\leq j\leq4}\|\nabla_x^ju_0\|_{L^2}^\frac{2}{2j-2-n}.
\end{align*}
We also define regular solutions of the Cauchy problem of \textbf{CE} \eqref{eq:2.15}.
\begin{definition}\label{def:2.3}
Let $T>0$. A pair $(\rho,u)$ is called a regular solution of \eqref{eq:2.15} on $[0,T]\times\mathbb R^n$, associated with the background $\ol u$ of problem \eqref{bg''}, if the following properties hold:
\begin{enumerate}[label=(\roman*)]
\item $\rho(t,x)>0$ and \eqref{eq:2.15} holds in the sense of distributions;
\item $(\rho,u)$ has the regularity
\begin{align*}
&\rho\in C([0,T];L^1), \qquad(U,\Psi) \in C([0,T];L^6),\\
&\nabla_xU \in C([0,T];H^2),\qquad \rho^{\frac{\gamma-1}{2}}\nabla_x^2\Psi \in C([0,T];L^2).
\end{align*}
\end{enumerate}
A solution is called global if its restriction to $[0,T]$ is a regular solution for every $T>0$.
\end{definition}

The global well-posedness and inviscid limit for \eqref{eq:2.15} are stated as follows.

\begin{theorem} \label{thm:2.3}
Let $n=2$ or $3$, and $\gamma>1+\frac1n$. Let $(\rho_0,u_0)$ satisfy 
\begin{equation}\label{jiashe-euler}
\begin{aligned}
&0<\rho_0\in L^1,\quad \Psi_0\in L^6,\quad \rho_0^\frac{\gamma-1}{2}\nabla_x^2\Psi_0\in L^2,\quad
\nabla_xu_0\in L^\infty,\quad \nabla_x^2u_0\in H^2,\\[3pt]
&\mathrm{dist}(\mathrm{Sp}(\nabla_x u_0(x)),\R^-)\geq \kappa \quad \text{for some $\kappa>0$ and for all $x\in \R^n$}.
\end{aligned}
\end{equation}
Choose $M_{\rm in}>0$ so that \eqref{M*} holds with $\rho_0$ in place of $\rho_0^\nu$. Then there exists $\delta_0>0$, depending only on $(\gamma,K,n,M_{\rm in})$, such that the following conclusions hold whenever $\mathfrak{e}_\star$ satisfies
\begin{equation}\label{xiaoxing2}
\mathfrak{e}_{\star}\leq \delta_0\quad\text{if }n=2;\quad \qquad\mathfrak{e}_{\star}\leq \delta_0 \ \ \text{and } \ \mathfrak{e}_{\star}^\frac{1}{2}\|\nabla_x^2 u_0\|_{L^2}\leq M_{\rm in}\quad\text{if }n=3.
\end{equation}
\begin{enumerate}[label={\rm(\roman*)}]
\item The Cauchy problem of {\rm\textbf{CE}} \eqref{eq:2.15} admits a unique global regular solution $(\rho,u)$  in the sense of {\rm Definition \ref{def:2.3}}, and there exists a constant $C>0$ depending only on $(\gamma,K,n,M_{\rm in})$ and independent of $\mathfrak{e}_{\star}$ such that, for all $t\geq0$ and $ k=1,2,3$,
\begin{equation}\label{eq:2.14'}
\begin{aligned}
\mathfrak{e}_{\star}^{\frac18-n}\|\rho(t)\|_{L^\infty}&\leq C\hat t^{-n+C\mathfrak{e}_{\star}^{\frac14}},\\
\mathfrak{e}_{\star}^{1+\frac n6}\|U(t)\|_{L^6}+\mathfrak{e}_{\star}^{\frac n6-\frac34}\|\Psi(t)\|_{L^6}
&\leq C\hat t^{-1+\frac n6+C\mathfrak{e}_{\star}^\frac{1}{4}},\\
\mathfrak{e}_{\star}^{\frac{n}{2}-2}
\big\|\rho^{\frac{\gamma-1}{2}}\nabla_x^2\Psi(t)\big\|_{L^2}&\leq C\hat t^{\frac n2-3+C\mathfrak{e}_{\star}^\frac{1}{4}},\\[2pt]
\mathfrak{e}_{\star}^{\frac n2-k+1}\|\nabla_x^kU(t)\|_{L^2}&\leq C\hat t^{\frac n2-k+C\mathfrak{e}_{\star}^\frac{1}{4}}.
\end{aligned}
\end{equation}

\item Let $\{\rho_{0}^{\nu}\}_{0<\nu\leq1}$ be any family of positive profiles such that  
\begin{equation}\label{eq:2.17}
\qquad\ \  \begin{aligned}
&\rho_0^\nu\in L^1,\quad  \rho_{0}^{\nu}\to\rho_0 \ \ \text{in }L^1,\quad \Psi_0^\nu\in L^6, \quad  \Psi_0^\nu\to \Psi_0  \ \ \text{in }L^6,\\
&\nabla_x\Psi_0^\nu\in H^2,\quad (\rho_{0}^{\nu})^{\frac{\gamma-1}{2}}\nabla_x^2 \Psi_0^\nu \to\rho_0^{\frac{\gamma-1}{2}}\nabla_x^2 \Psi_0 \ \ \text{in }L^2,\quad \nu \|\nabla_x\Psi_0^\nu\|_{H^2}\to0 .
\end{aligned}
\end{equation}
Fix a pair $(\alpha,\beta)$ satisfying \eqref{eq:2.4}. Suppose that for all sufficiently small $\nu$ the data $(\rho_0^\nu,u_0^\nu=u_0)$ satisfy the hypotheses of {\rm Theorem \ref{thm:2.2}} for this pair with a common $M_{\rm in}$, and let $(\rho^\nu,u^\nu)$ be the resulting solutions. Then for every $T>0$ and $R>0$, as $\nu\to0$,
\begin{equation*}
\begin{aligned}
&\rho^\nu\to\rho\quad\text{in }C([0,T];L^1),\qquad
\Psi^\nu\to \Psi\quad\text{in }C([0,T];H^1(B_R)),\\
&U^\nu \to U\quad\text{in }C([0,T];H^2(B_R)),\qquad
\Psi^\nu\to\Psi \quad\text{weakly* in }L^\infty([0,T];L^6),\\ 
&((\rho^\nu)^{\frac{\gamma-1}{2}}\nabla_x^2\Psi^\nu,\nabla_x^3 U^\nu)\to (\rho^{\frac{\gamma-1}{2}}\nabla_x^2\Psi,\nabla_x^3U)\quad\text{weakly* in }L^\infty([0,T];L^2).
\end{aligned}
\end{equation*}
\end{enumerate}
\end{theorem}

\begin{remark}
It is worth noting that the regular solutions $(\rho,u)$ of \eqref{eq:2.15} obtained in {\rm Theorem \ref{thm:2.3}} include flows of any prescribed finite mass whose sound speed $c_{\rm s}:=\sqrt{K\gamma}\rho^\frac{\gamma-1}{2}\notin L^2$ at any $t\geq 0$. To see this, let $1+\frac1n<\gamma<2$ and $n<p\leq \frac{n}{\gamma-1}$. Take $u_0(x)=x$ and $\rho_0(x)=\varepsilon^n (1+|\varepsilon x|^2)^{-\frac{p}{2}}$. The scaling relations in \eqref{eq:2.9''} give $\mathfrak e_\star=O(\varepsilon)$, so $(\rho_0,u_0)$ satisfy the hypotheses of {\rm Theorem \ref{thm:2.3}}for all sufficiently small $\varepsilon>0$, where as $\|c_{\rm s}(0)\|_{L^2}=\infty$ due to $p(\gamma-1)\leq n$. Moreover, let $X(t;\hat x)$ denote the flow map generated by $u$. For each $t\geq 0$, $\det\nabla_{\hat x}X$ is bounded above and below by positive constants. Equation $\eqref{eq:2.15}_1$ then gives
\begin{equation*}
\|c_{\rm s}(t)\|_{L^2}^2=K\gamma\int_{\R^n}\rho(t,x)^{\gamma-1}\,\dd x =K\gamma\int_{\R^n}\rho_0(\hat x)^{\gamma-1}(\det\nabla_{\hat x}X)^{2-\gamma}\,\dd \hat x =\infty.
\end{equation*}
This indicates that global regular solutions described by {\rm Definition \ref{def:2.3}} lie outside the class considered by Grassin \cite{Grassin}, where $c_{\rm s}\in H^k$ with $k>1+\frac{n}{2}$ in any finite time.
\end{remark}

\begin{remark}
The initial regularity assumed for the regular solutions of {\rm\textbf{CE}} is weaker than that in \eqref{eq:2.5} required for viscous regular solutions. The highest-order assumption for the density of {\rm\textbf{CE}} is $\rho_0^{(\gamma-1)/2}\nabla_x^2\Psi_0\in L^2$, whereas \eqref{eq:2.5} requires $\nabla_x\Psi_0^\nu\in H^2$. Therefore, in part {\rm (i)}, we approximate $\rho_0$ by {\rm\textbf{CNS}} initial data $\{\rho_0^\nu\}_{0<\nu\leq1}$ satisfying \eqref{eq:2.5}--\eqref{MM} and then pass to the vanishing-viscosity limit. The required approximation is constructed in {\rm Appendix \ref{AppendixB}}.

In part {\rm(ii)}, the family $\{\rho_0^\nu\}_{0<\nu\leq1}$ is assumed to approach $\rho_0$ in the norms compatible with the stability estimates.  The last condition $\nu \|\nabla \Psi_0^\nu\|_{H^2}\to0$ in \eqref{eq:2.17} controls the additional higher-order regularity of the viscous initial data uniformly in the vanishing-viscosity limit.
\end{remark}

\begin{remark}
On each finite time interval $[0,T]$, one can also derive quantitative error estimates for the differences between the viscous solution $(\rho^\nu,u^\nu)$ and the Euler solution $(\rho,u)$ in terms of $\nu$ and the initial approximation errors in \eqref{eq:2.17}. Since our main purpose is to establish global well-posedness and justify the inviscid limit for data with large initial mass, we restrict ourselves here to the convergence statements in {\rm Theorem \ref{thm:2.3}} {\rm (ii)}.
\end{remark}

\section{Reformulations and Main Ideas}\label{sec:strategy}

The purpose of this section is to identify the mechanism that yields the $\nu$-uniform estimate required in Theorem \ref{thm:2.1}. In \S\ref{subsec:3.1}, we derive the equations for the velocity perturbation and the corresponding perturbation of the effective velocity, and identify the damping generated by the expanding Burgers solution. In \S\ref{subsec:div-curl}, we introduce a div-curl reformulation. Finally, in \S\ref{subsec:3.3}, we explain how to obtain the global energy estimates uniformly in $\nu$. In \S\ref{sec:strategy}--\S\ref{sec:theorem2.1} and \S\ref{sec:loc}, unless otherwise specified, we omit the superscript $\nu$ of $(\mathfrak{e}^\nu,\varrho^\nu,\psi^\nu,w^\nu,\rho^\nu,u^\nu,\varrho_0^\nu,\psi_0^\nu,\rho_0^\nu)$. 

\subsection{Burgers damping and the effective velocity}\label{subsec:3.1}
We define the following algebraic operation on a
matrices $(\cA,\cB)$:
\begin{equation*}
\begin{aligned}
\mathscr{Q}(\cA)&=\alpha(\cA+\cA^\top)+\beta\tr \cA\mathbb{I}_n,\qquad &Q(f)&:=\mathscr{Q}(\nabla f),\\
\mathscr S(\cA)&:=\alpha(\cA-\cA^\top)+\beta\big((\tr \cA)\mathbb I_n-\cA^\top\big),
\qquad
&S(f)&:=\mathscr S(\nabla f),\\
\mathscr C(\cA)&:=\cA-\cA^\top,
\qquad
\cA:\cB:=\tr(\cA\cB^\top).
\end{aligned}
\end{equation*}
With the standard identification of skew-symmetric matrices with their Hodge representatives, the Lam\'e operator decomposes as $Lf=-(2\alpha+\beta)\nabla\Div f+\alpha\curl\curl f$. 

According to Proposition \ref{ass:bg}, $\nabla\ol v=\hat t^{-1}\mathbb I_n+\hat t^{-2}\ol\cK$ with $\hat t=1+t$. Then   we can write the equations for $(w,\psi)$ in \eqref{eq:2.3} as
\begin{equation}\label{system:w-psi}
\begin{cases}
\partial_t w+\ol v\cdot\nabla w+\hat t^{-1}w+\nu\varepsilon^2Lw
+\varepsilon^{2+n(\gamma-1)}K\gamma \varrho^{\gamma-1}\psi\\
\qquad=(2\alpha+n\beta)\nu\varepsilon^2\hat t^{-1}\psi
+N_w+\overline R_w,\\[6pt]
\partial_t\psi+\ol v\cdot\nabla\psi+\hat t^{-1}\psi
+\nabla\Div w=N_\psi+\overline R_\psi,
\end{cases}
\end{equation}
where 
\begin{equation*}
\begin{aligned}
N_w&:=\nu\varepsilon^2\psi\cdot Q(w)-w\cdot\nabla w,
&\qquad
N_\psi&:=-w\cdot\nabla\psi-(\nabla w)^\top\psi,\\
\overline R_w&:=-\nu\varepsilon^2L\ol v
+\hat t^{-2}\big(\nu\varepsilon^2\mathscr Q(\ol\cK)\psi-\ol\cK w\big),
&\qquad
\overline R_\psi&:=-\nabla\Div\ol v-\hat t^{-2}\ol\cK^\top\psi .
\end{aligned}
\end{equation*}
The terms $(\hat t^{-1}w,\hat t^{-1}\psi)$ in \eqref{system:w-psi} provide the leading-order damping, and the remainders $(\overline R_w,\overline R_\psi)$ contain either higher derivatives of $\ol v$ or the time-integrable factor $\hat t^{-2}$.

If the two equations in \eqref{system:w-psi} are estimated separately at the highest derivative level, the term $(2\alpha+n\beta)\nu\varepsilon^2\hat t^{-1}\psi$ in $\eqref{system:w-psi}_1$ cannot be absorbed in a $\nu$-uniform estimate, and $\nabla\Div w$ in $\eqref{system:w-psi}_2$ causes a loss of one derivative. To remove these two obstructions, we add $\eqref{system:w-psi}_1$ to $(2\alpha+\beta)\nu\varepsilon^2\times\eqref{system:w-psi}_2$. Specifically, define the perturbation of the scaled effective velocity by
\begin{equation}\label{eq:3.3}
w_{\rm e}:=w+(2\alpha+\beta)\nu\varepsilon^2\psi.
\end{equation}
Since $\curl w_{\rm e}=\curl w$, \eqref{system:w-psi}--\eqref{eq:3.3} then give
\begin{equation}\label{eq:3.4}
\begin{cases}
\partial_t w+\ol v\cdot\nabla w
+(1+\chi)\hat t^{-1}w-\chi\hat t^{-1}w_{\rm e}\!+\nu\varepsilon^2Lw+\varepsilon^{2+n(\gamma-1)}K\gamma \varrho^{\gamma-1}\psi=N_w\!+\overline R_w,\hspace{-5mm}\\[6pt]
\partial_t w_{\rm e}+\ol v\cdot\nabla w_{\rm e}
+\chi\hat t^{-1}w+(1-\chi)\hat t^{-1}w_{\rm e}
+\nu\varepsilon^2\alpha\curl\curl w_{\rm e}
+\varepsilon^{2+n(\gamma-1)}K\gamma \varrho^{\gamma-1}\psi\hspace{-5mm}\\
\qquad=\nu\varepsilon^2S(w)\psi-w\cdot\nabla w_{\rm e}
+\overline R_w+\nu\varepsilon^2(2\alpha+\beta)\overline R_\psi,
\end{cases}
\end{equation}
where $\chi:=\frac{2\alpha+n\beta}{2\alpha+\beta}\in [0,\frac{8-n}{4})$ due to \eqref{eq:2.4}. It is worth noting that the effective velocity $w_{\rm e}$ has the same form as the mixed velocity used in the $\kappa$-entropy of Bresch--Desjardins--Zatorska \cite{BDZ2015}. The coefficient $(2\alpha+\beta)\nu\varepsilon^2$ is fixed by the cancellation of $\nabla\Div w$ in the combined equation, where the small parameter $\varepsilon$ plays a similar role to the $\kappa$ used in \cite{BDZ2015}. 

\subsection{The div-curl structure}\label{subsec:div-curl}
Since the equation for $w_{\rm e}$ contains only the rotational dissipation $\nu\varepsilon^2\alpha\curl\curl w_{\rm e}$, it does not directly control the divergence of the effective velocity. Thus, we separate $w$ and $w_{\rm e}$ into their divergence and curl components. Set
\begin{equation}\label{eq:3.6}
F:=\Div w,\qquad G:=\Div w_{\rm e},\qquad \Omega:=\curl w .
\end{equation}
By Lemma \ref{lem:div-curl} in Appendix \ref{sec:auxiliary-estimates}, the higher-order estimates for $(w,w_{\rm e})$ reduce to those for $(F,G,\Omega)$. Moreover, since $\curl\psi=0$, the identity
$$G-F=(2\alpha+\beta)\nu\varepsilon^2\Div\psi$$ provides the corresponding derivative bounds for $\nu\varepsilon^2\psi$.

Taking curl and divergence in \eqref{eq:3.4}, respectively, we obtain the system for $(\Omega,F,G)$:
\begin{equation}\label{eq:3.9}
\begin{cases}
\partial_t\Omega+\ol v\cdot\nabla\Omega+2\hat t^{-1}\Omega =\nu\varepsilon^2\alpha\Delta\Omega+N_\Omega+\overline R_\Omega,\\[6pt]
\partial_tF+\ol v\cdot\nabla F+(2+\chi)\hat t^{-1}F-\chi\hat t^{-1}G+K\gamma\varepsilon^{2+n(\gamma-1)}\Div(\varrho^{\gamma-1}\psi)\\
\qquad=\nu\varepsilon^2(2\alpha+\beta)\Delta F+N_F+\overline R_F,\\[6pt]
\partial_tG+\ol v\cdot\nabla G +\chi\hat t^{-1}F+(2-\chi)\hat t^{-1}G +K\gamma\varepsilon^{2+n(\gamma-1)}\Div(\varrho^{\gamma-1}\psi) =N_G+\overline R_G,
\end{cases}
\end{equation}
where $N_X$ and $\ol R_X$ with $X=\Omega$, $F$, or $G$ denote the nonlinear and linear terms, respectively:
\begin{align*}
&\begin{aligned}
N_\Omega&:=\nu\varepsilon^2\curl\big(\psi\cdot Q(w)\big)
-w\cdot\nabla\Omega-\mathscr C\big((\nabla w)^2\big),\\
N_F&:=\nu\varepsilon^2\Div\big(\psi\cdot Q(w)\big)
-w\cdot\nabla F-\nabla w:(\nabla w)^\top,\\
N_G&:=\nu\varepsilon^2\Div\big(S(w)\psi\big)
-w\cdot\nabla G-\nabla w:(\nabla w_{\rm e})^\top,
\end{aligned}\\
&\begin{aligned}
\overline R_\Omega&:=\nu\varepsilon^2\alpha\Delta\curl\ol v
+\hat t^{-2}\curl\big(\nu\varepsilon^2\mathscr Q(\ol\cK)\psi-\ol\cK w\big)
-\hat t^{-2}\mathscr C((\nabla w)\ol\cK),\\
\overline R_F&:=\nu\varepsilon^2(2\alpha+\beta)\Delta\Div\ol v
+\hat t^{-2}\Div\big(\nu\varepsilon^2\mathscr Q(\ol\cK)\psi-\ol\cK w\big)
-\hat t^{-2}\ol\cK:(\nabla w)^\top,\\
\overline R_G&:=\hat t^{-2}\Div\big(\nu\varepsilon^2\mathscr S(\ol\cK)\psi-\ol\cK w\big)
-\hat t^{-2}\ol\cK:(\nabla w_{\rm e})^\top .
\end{aligned}
\end{align*}

Notice that $(\Omega,F)$ carry the scalar viscous dissipation and $G$ carries the scalar transport structure. The corresponding damping matrix is
\begin{equation}\label{AX}
A_\chi=
\begin{pmatrix}
2+\chi&-\chi\\
\chi&2-\chi
\end{pmatrix}.
\end{equation}
The off-diagonal terms cancel in the joint $L^2$-energy of $(\nabla^k F,\nabla^k G)$ for $k\geq 0$, which is not influenced by the choice of $\beta$. The parameter $\beta$ plays a role in adjusting the principal damping $(\hat t^{-1}F,\hat t^{-1}G)$ in $\eqref{eq:3.9}_2$--$\eqref{eq:3.9}_3$. These are the basic dissipation mechanisms behind the uniform higher-order estimates that extend $(\alpha,\beta)$ beyond the constraint \eqref{bd-relation}.

\subsection{Global energy estimates independent of $\nu$}\label{subsec:3.3}
The global a priori estimates are based on a time-weighted energy built from
the lower-order norms of $(\varrho,w,\psi)$, the div-curl variables $(F,G,\Omega)$, and
the weighted quantity $\varrho^{\frac{\gamma-1}{2}}\nabla\Div\psi$.  More
precisely, in \S\ref{sec:uniform} we use the total energy and dissipation of the form:
\begin{align*}
\cE(t)&:=\hat t^{2c}\norm{w}_{L^6}^2+\varepsilon^{\frac12}\hat t^{2c}\norm{\psi}_{L^6}^2+\varepsilon^{\frac14}\hat t^{2n}\norm{\varrho}_{L^\infty}^2+2K\gamma\varepsilon^{2+n(\gamma-1)}\hat t^{6-n-2\theta}
\norm{\varrho^{\frac{\gamma-1}{2}}\nabla\Div\psi}_{L^2}^2\\
&\quad+\sum_{0\leq k\leq2}\hat t^{2k+2-n-2\theta}\big(\norm{\nabla^k\Omega}_{L^2}^2+\norm{\nabla^kF}_{L^2}^2+\norm{\nabla^kG}_{L^2}^2\big),\\
\cD(t)&:=2\nu\varepsilon^2\alpha\hat t^{6-n-2\theta}\norm{\nabla^3\Omega}_{L^2}^2+2\nu\varepsilon^2(2\alpha+\beta)\hat t^{6-n-2\theta}\norm{\nabla^3F}_{L^2}^2,
\end{align*}
where $c:=\min\{1-\frac n6,\frac32-\frac n3-\theta\}$ is the lower-order decay exponent. The time weights in $\cE(t)$ are chosen to cancel the damping coefficients produced by the expanding background $\ol v$.  Indeed, take the $L^2$-estimate as an example. If a tensor $\mathcal{T}$ satisfies
\begin{equation*}
\partial_t \mathcal{T}+\ol v\cdot\nabla \mathcal{T}+q_0\hat t^{-1}\mathcal{T}=\text{(remainders)},
\end{equation*}
with some constant $q_0$, then applying $\nabla^k$ and using $\nabla\ol v=\hat t^{-1}\mathbb I_n+O(\hat t^{-2})$ produces the leading contribution $(2q_0+2k-n)\hat t^{-1}\|\nabla^k\mathcal{T}\|_{L^2}^2$. Multiplication by $\hat t^{2k-n+2q_0}$ reduces the common lower bound of the damping coefficients of $\hat t^{-1}\|\nabla^k\mathcal{T}\|_{L^2}^2$ to zero.

The energy is estimated in the following order.  First, the $L^6$-bounds for $(w,\psi)$ are obtained directly from \eqref{system:w-psi}. These bounds are essential for controlling coefficients in the product and commutator estimates. Next, the curl equation $\eqref{eq:3.9}_1$ controls the rotational part of the velocity, whereas the coupled system $\eqref{eq:3.9}_2$--$\eqref{eq:3.9}_3$ controls the divergence part of $(w,w_{\rm e})$. Finally, the weighted estimate for $\nabla\Div\psi$ closes the top-order energy of $(F,G)$.

To obtain the $\nu$-uniform energy estimates, the first key point is to establish some weighted intermediate bounds for $\psi$ to close the pressure estimates. Combining the endpoint controls
\begin{equation*}
\begin{aligned}
&\norm{\varrho}_{L^\infty}\leq C\varepsilon^{-\frac18}\hat t^{-n}\cE^{\frac12},\quad
\|\psi\|_{L^6}\leq C\varepsilon^{-\frac14}\hat t^{-c}\cE^{\frac12},\quad
\|\varrho^{\frac{\gamma-1}{2}}\nabla\Div\psi\|_{L^2}\leq C\varepsilon^{-\frac{2+n(\gamma-1)}2}\hat t^{\frac n2-3+\theta}\cE^{\frac12}
\end{aligned}
\end{equation*}
with $\curl\psi=0$, $\nabla \varrho = \varrho \psi$, and the interpolation inequality, we derive weighted estimates for $\varrho^{\frac{\gamma-1}{2}}\nabla^2\psi$ in $L^2$, $\varrho^{\frac{\gamma-1}{2}}\psi$ in $L^\infty$, and $\varrho^{\frac{\gamma-1}{2}}\nabla\psi$ in $L^3$, which are used to control the higher-order estimates associated with the pressure term. These estimates are stated in Lemma \ref{lem:weighted-psi-second}.

The second key point is that the highest-order pressure terms are estimated jointly.  In the highest-order estimates of $(F,G)$, the principal pressure contribution, denoted by $\cP(t)$, is
\begin{equation*} 
\cP(t)=-2K\gamma\varepsilon^{2+n(\gamma-1)}\hat t^{6-n-2\theta}
\sum_{|\sigma|=2}\int  \varrho^{\gamma-1}(\partial^\sigma \Div\psi)
\partial^\sigma (F+G).
\end{equation*}
On the other hand, the source term $\nabla\Div w$ in the $L^2$-estimate for $\varrho^{\frac{\gamma-1}{2}}\nabla\Div\psi$ produces $-\cP(t)$. These two contributions cancel exactly. This also explains the choice of the factor $2K\gamma\varepsilon^{2+n(\gamma-1)}\hat t^{6-n-2\theta}$ in the energy of $\|\varrho^\frac{\gamma-1}{2}\nabla \Div \psi\|_{L^2}^2$.

After the cancellation of the highest-order pressure terms, we obtain a differential inequality for the total energy. With the weights specified in Proposition \ref{prop:energy-ode}, it takes the form
\begin{equation*}
\frac{\mathrm{d}\mathcal E}{\mathrm{d}t}+\frac12\mathcal D
\leq C\varepsilon^{\frac{1}{4}}\hat t^{-1}\mathcal E
+C\hat t^{-1-d}\big(\mathcal E+\mathcal E^{3+\frac{n(\gamma-1)}{2}}+\varepsilon^{\frac{1}{4}}\big),
\end{equation*}
where $d>0$ depends only on the fixed parameters $(\alpha,\beta,\gamma,n)$. The factor $\hat t^{-1-d}$ is integrable, whereas $\hat t^{-1}\mathcal E$ is multiplied by $C\varepsilon^{\frac{1}{4}}$. This allows us to close the global weighted energy and dissipation for sufficiently small $\varepsilon$ in \S \ref{subsec:solve-ODE}, and obtain the $\nu$-uniform estimates. Scaling back to the original variables $(t,x)$ then gives the decay estimates in Theorem \ref{thm:2.2}.

\section{Global-In-Time Uniform A Priori Estimates}\label{sec:uniform}

This section establishes global a priori estimates for the regular solutions $(\varrho,w,\psi)$ of the Cauchy problem \eqref{eq:2.3}.  First, we need the following local well-posedness of regular solutions of problem \eqref{eq:2.3}. To accommodate the global continuation of the regular solution in \S \ref{sec:theorem2.1}, we present a more general local well-posedness result here.
\begin{theorem} 
\label{thm:local-regular}
Let $n=2$ or $3$, and let $\gamma>1$ and 
\begin{equation}\label{al-be}
\alpha>0,\qquad 2\alpha+n\beta\geq 0.
\end{equation}
Let the expanding background $\ol v$ satisfy {\rm Proposition \ref{ass:bg}}.  Let $w_0:=w|_{t=0}$ and $\psi_0:=\nabla\log\varrho_0$. Assume that the initial data $(\varrho_0,w_0,\psi_0)$ satisfy
\begin{equation}\label{ass-loc}
\varrho_0>0,\qquad \varrho_0\in L^1,\qquad (w_0,\psi_0)\in L^6,\qquad (\nabla w_0,\nabla\psi_0)\in H^2,
\end{equation}
and there exists a finite constant $c_0>1$ such that
\begin{equation}\label{ass-loc2}
1+\|\varrho_0\|_{L^1}+\|(w_0,\psi_0)\|_{L^6}+\|(\nabla w_0,\nabla\psi_0)\|_{H^2}\leq c_0.
\end{equation}
Then, for any fixed $0<\varepsilon\leq 1$ and $0< \nu\leq 1$, there exists a $T_*>0$, depending only on $(\varepsilon,\nu,n,\alpha,\beta,K,\gamma,C_*,c_0,|v_0(0)|)$, such that the Cauchy problem $\eqref{eq:2.3}_1$--$\eqref{eq:2.3}_3$ with the initial data $(\varrho,w,\psi)|_{t=0}=(\varrho_0,w_0,\psi_0)$ admits a unique regular solution $(\varrho,w,\psi)$ on $[0,T_*]\times\R^n$. Moreover, $\|\varrho(t)\|_{L^1}=\|\varrho_0\|_{L^1}$ for all $0\leq t\leq T_*$.
\end{theorem}

The proof of Theorem \ref{thm:local-regular} is given in \S\ref{sec:loc}. For the rest of \S\ref{sec:uniform}, fix $T>0$ and assume that
\begin{itemize}
\item $\gamma>1+\frac1n$ and $(\alpha,\beta)$ satisfy \eqref{eq:2.4};
\item $(\varrho,w,\psi)$ is the unique regular solution of \eqref{eq:2.3} on $[0,T]\times \R^n$ ($n = 2,3$) with initial data $(\varrho,w,\psi)|_{t=0}=(\varrho_0,0,\psi_0)$, satisfying \eqref{eq:2.5}--\eqref{MM} with $\mathfrak{M}_0$ independent of $\nu$.
\end{itemize}

In \S\ref{sec:uniform}--\S\ref{sec:theorem2.1}, we use $C\in[1,\infty)$ to denote a generic constant depending only on the fixed parameters $(n,\alpha,\beta,K,\gamma,\mathfrak{M}_0,C_*)$; its value may change from line to line. We also assume $\varepsilon\in(0,1]$ and $\nu\in(0,1]$. Besides, set $A:=\gamma-1$ and $h:=\varrho^A$, and define
\begin{equation}\label{eq:theta-b-def}
c:=\min\Big\{1-\frac n6,\frac32-\frac n3-\theta\Big\},
\end{equation}
where $\theta$ is defined as in Theorem \ref{thm:2.1}, satisfying $0\leq\theta<\frac{4-n}{4}$ under the condition \eqref{eq:2.4}.

\subsection{Definitions of the energy functions}\label{sec:dingyi}
\begin{itemize}
\item Lower-order energy of $w$:
\begin{equation*}
E^w(t)=\hat t^{2c}\norm{w(t)}_{L^6}^2.
\end{equation*}
\item Energies of $(\Omega,F,G)$: for $0\leq k\leq 2$ and $X=\Omega$, $F$, or $G$,
\begin{equation*}
E_k^X(t)=\hat t^{2b_k}\norm{\nabla^kX(t)}_{L^2}^2\quad\text{with} \ \ b_k:=k+1-\frac{n}{2}-\theta,\qquad E^X(t)=\sum_{0\leq k\leq2}E_k^X(t).
\end{equation*}
\item Energies associated with density $\varrho$:
\begin{align*}
E^\varrho(t)&=\varepsilon^{\frac14}\hat t^{2n} \|\varrho(t)\|_{L^\infty}^2,\\
E^\psi(t)&=\varepsilon^{\frac12}\hat t^{2c}\norm{\psi(t)}_{L^6}^2,\qquad \wt E^\psi(t) =2K\gamma\eps^{2+nA}\hat t^{2b_2}\norm{h^{\frac12}\nabla\Div\psi(t)}_{L^2}^2.
\end{align*}
\item Total energy:
\begin{equation*} 
\cE(t)=\big(E^w+E^\Omega+E^F+E^G+E^\varrho+E^\psi
+\wt E^\psi\big)(t).
\end{equation*}
\item Dissipations:
\begin{align*}
\cD^\Omega(t)&=2\nu\eps^2\alpha\hat t^{2b_2}\norm{\nabla^3\Omega(t)}_{L^2}^2,\\[4pt]
\cD^F(t)&=2\nu\eps^2(2\alpha+\beta) \hat t^{2b_2}\norm{\nabla^3 F(t)}_{L^2}^2,\qquad \cD(t)=\cD^\Omega(t)+\cD^F(t).
\end{align*}
\end{itemize}

In \S\ref{subsec:fuzhu}--\S\ref{subsec:4.3}, we will prove the following energy inequality.
\begin{proposition}\label{prop:energy-ode}
For a.e. $t\in(0,T)$, the following differential energy inequality holds:
\begin{equation}\label{energy-ode}
\frac{\mathrm{d}\mathcal E}{\mathrm{d}t}+\frac12\mathcal D \leq C\varepsilon^{\frac{1}{4}}\hat t^{-1}\mathcal E+C\hat t^{-1-d}\big(\mathcal E+\mathcal E^{3+\frac{A}{2}}+\varepsilon^{\frac{1}{4}}\big),
\end{equation}
where $d>0$ is defined by
\begin{equation*}
d :=\min\Big\{nA-1, \frac{4-n}{4}-\theta,\frac{1}{3}\Big\}.
\end{equation*}
\end{proposition}

\begin{remark}
The constraints $\gamma>1+\frac{1}{n}$ and $\theta<\frac{4-n}{4}$ together give $d>0$ and contribute to a common integrable time weight $\hat t^{-1-d}$, which is necessary for closing the global uniform energy estimates. These two constraints will be exactly used in \eqref{exex} and \eqref{relat}, respectively.
\end{remark}

\subsection{Preliminary estimates}\label{subsec:fuzhu}
To simplify the calculation in \S\ref{subsec:fuzhu}--\S\ref{subsec:4.3},  the following abbreviations and relations will be frequently used: 
\begin{itemize}
\item We always let $d$ be defined as in Proposition \ref{prop:energy-ode}. Then, the following relation holds:
\begin{equation*}
d=\min\Big\{nA-1, c-\frac{6-n}{12}\Big\}\leq \frac{6-n}{12}\leq \frac{1}{3}<1.
\end{equation*}
\item The following two comparisons hold:
\begin{equation*}
\frac{9-n}{6}\leq b_2-c\leq 2-\frac{n}{3},\qquad
b_2-3c=\max\Big\{-\theta,\frac{n-3}{2}+2\theta\Big\}<\frac{1}{2}<\frac{nA}{2}.
\end{equation*}
\item  Define the function
\begin{equation*}
\Phi(z)=z^{\frac{1}{2}}+z^{\frac{5+A}{2}}\quad\text{for $z\ge0$}.
\end{equation*}
In particular, $\sqrt{z}\,\Phi(z)=z+z^{3+\frac{A}{2}}$ and
\begin{equation*}
z^q\leq \Phi(z)\qquad\text{for any $z\geq 0$ and $q\in \Big[\frac{1}{2},\frac{5+A}{2}\Big]$}.
\end{equation*}
\end{itemize}

We first collect the pointwise and interpolation estimates implied by the energy functionals. These bounds will be used repeatedly in \S\ref{subsec:4.3}.
\begin{lemma}\label{lem:pointwise-decay2}
Let $Z=w$, $w_{\rm e}$, or $\nu\varepsilon^2\psi$. Then, for $\ell=0,1,2$ and $k=1,2$, we have
\begin{equation*}
\begin{aligned}
\|\nabla^\ell Z\|_{L^6}&\leq C\hat t^{-c-\frac{3\ell}{9-n}(b_2-c)}\cE^{\frac12},\quad &\norm{\nabla^{\ell+1}Z}_{L^2}&\leq C\hat t^{-b_\ell}\cE^\frac12, \\
\norm{\nabla^k Z}_{L^4} &\leq C\hat t^{-c-\frac{12k-n}{4(9-n)}(b_2-c)} \cE^\frac12,\quad &\|\nabla^{k-1} Z\|_{L^\infty}&\leq C\hat t^{-c-\frac{n+6(k-1)}{2(9-n)}(b_2-c)}\cE^{\frac{1}{2}} .
\end{aligned}
\end{equation*}
\end{lemma}

\begin{proof}
Let $\vartheta_k=\frac{12k-n}{4(9-n)}$ and $Z=w$, $w_{\rm e}$, or $\nu\varepsilon^2\psi$. First,  the definitions of $E^w$ and $w_{\rm e}$ imply
\begin{equation}\label{x-w}
\|w_{\rm e}\|_{L^6}\leq \|w\|_{L^6}+(2\alpha+\beta)\nu\varepsilon^2\|\psi\|_{L^6}\leq C(1+\nu\varepsilon^\frac{7}{4})\hat t^{-c}\cE^\frac12\leq C\hat t^{-c}\cE^\frac12.
\end{equation}
Next, it follows from Lemma \ref{lem:div-curl} in Appendix \ref{sec:auxiliary-estimates} and the definitions of $(E^\Omega,E^F,E^G)$ that, for $\ell=0,1,2$,
\begin{equation}\label{4-w}
\begin{aligned}
\|\nabla^{\ell+1} w\|_{L^2}&\leq C\big(\|\nabla^\ell \Omega\|_{L^2}+\|\nabla^\ell F\|_{L^2}\big)\leq C\hat t^{-b_\ell}\cE^\frac12,\\
\|\nabla^{\ell+1} w_{\rm e}\|_{L^2}&\leq C\big(\|\nabla^\ell \Omega\|_{L^2}+\|\nabla^\ell G\|_{L^2}\big)\leq C\hat t^{-b_\ell}\cE^\frac12.
\end{aligned}
\end{equation}
Moreover, by Lemma \ref{lem:GN-appendix}, we have, for
$k=1,2$,
\begin{equation}\label{eq:GN-L2-section5}
\|\nabla^k Z\|_{L^4}\leq C\|Z\|_{L^6}^{1-\vartheta_k}\|\nabla^3Z\|_{L^2}^{\vartheta_k}.
\end{equation}
Substitute the relation $\nu\varepsilon^2\psi=(2\alpha+\beta)^{-1}(w_{\rm e}-w)$ and \eqref{x-w}--\eqref{4-w} into \eqref{eq:GN-L2-section5}. Then, since  
\begin{equation}\label{cal-1}
-(1-\vartheta_k)c-\vartheta_kb_2=-c-\vartheta_k(b_2-c),
\end{equation}
we obtain the $L^4$-estimates for $\nabla^k Z$ with $k=1,2$.

A further application of Lemma \ref{lem:GN-appendix} gives
\begin{equation*}
\begin{aligned}
\|\nabla^{k-1} Z\|_{L^\infty}&\leq C\|Z\|_{L^6}^{1-\frac{n+6(k-1)}{2(9-n)}}\|\nabla^3Z\|_{L^2}^{\frac{n+6(k-1)}{2(9-n)}}&&\text{for $k=1,2$},\\
\|\nabla^\ell Z\|_{L^6}&\leq C\|Z\|_{L^6}^{1-\frac{3\ell}{9-n}}\|\nabla^3Z\|_{L^2}^{\frac{3\ell}{9-n}}&&\text{for $\ell=1,2$}.
\end{aligned}
\end{equation*}
Using a similar calculation to that in \eqref{cal-1} with $\vartheta_k$ replaced by $\frac{n+6(k-1)}{2(9-n)}$ and $\frac{3\ell}{9-n}$, respectively, then reduces these bounds to the remaining estimates in Lemma \ref{lem:pointwise-decay2}.
\end{proof}

Next, we have the following $h$-weighted estimates of $\psi$.
\begin{lemma}\label{lem:weighted-psi-second}
For $0\leq t\leq T$, 
\begin{align*}
\big\|\big(\nabla^2(h^{\frac{1}{2}}\psi),h^{\frac{1}{2}}\nabla^2\psi\big)\big\|_{L^2} \leq C\mathcal{H}_h,\quad \ 
 \|h^{\frac{1}{2}}\psi\|_{L^\infty} \leq C \mathcal{H}_\ell^{1-r^*}\mathcal{H}_h^{r^*},\quad \ 
 \|h^{\frac{1}{2}}\nabla\psi\|_{L^3}  \leq C(\mathcal{H}_\ell\mathcal{H}_h)^{\frac{1}{2}},
\end{align*}
where \begin{equation*}
\mathcal{H}_\ell=\|h\|_{L^\infty}^{\frac{1}{2}}\|\psi\|_{L^6},\qquad \mathcal{H}_h=\|h^{\frac{1}{2}}\nabla\Div\psi\|_{L^2}+\|h\|_{L^\infty}^{\frac{1}{2}}\|\psi\|_{L^6}^3,\qquad r^*=\frac{n}{2(6-n)}.
\end{equation*}
In terms of the energy $\cE$, quantities $(\mathcal{H}_\ell,\mathcal{H}_h)$ satisfy
\begin{align*}
\mathcal{H}_\ell \leq C\varepsilon^{-\frac{A+4}{16}}\hat t^{-\frac{nA}{2}-c}\mathcal E^{\frac{1}{2}+\frac{A}{4}},\qquad \mathcal{H}_h \leq C\varepsilon^{-\frac{2+nA}{2}}\hat t^{-b_2}\big(\mathcal E^{\frac{1}{2}}+\mathcal E^{\frac{3}{2}+\frac{A}{4}}\big).
\end{align*}
\end{lemma}

\begin{proof}
We divide the proof into three steps.

\smallskip
\textbf{1. Time decay estimates for $(\mathcal{H}_\ell,\mathcal{H}_h)$.} First, the characteristic formula for the continuity equation $\eqref{eq:2.3}_1$ gives $\|\varrho(t)\|_{L^1}\leq \mathfrak{M}_0$. Since $A>\frac{1}{n}$, for $n\leq q\leq \infty$, the definition of $E^\varrho$ and the H\"older inequality give
\begin{equation}\label{eq:h-basic-decay2}
\|h\|_{L^q}\leq \|\varrho\|_{L^\infty}^{A-\frac{1}{q}}\|\varrho\|_{L^1}^\frac{1}{q}\leq C\varepsilon^{-\frac18(A-\frac1q)}\hat t^{-nA+\frac{n}{q}}\cE^{\frac12(A-\frac1q)}.
\end{equation}

Next, by the definitions of $(E^\psi,\wt E^\psi)$, we have
\begin{equation*}
\norm{\psi}_{L^6}\leq C\varepsilon^{-\frac14}\hat t^{-c}\cE^\frac{1}{2},\qquad \norm{h^{\frac12}\nabla\Div\psi}_{L^2}\leq C\eps^{-1-\frac{nA}{2}}\hat t^{-b_2}\cE^\frac{1}{2}.
\end{equation*} 
Hence, based on the above and \eqref{eq:h-basic-decay2} with $q=\infty$, we obtain the estimate for $\mathcal{H}_\ell$. For $\mathcal{H}_h$, we additionally use the facts that $\frac{A+12}{16}<1+\frac{nA}{2}$ and $\frac{nA}{2}+3c>b_2$ to get
\begin{equation*}
\mathcal{H}_h \leq C\varepsilon^{-1-\frac{nA}{2}}\hat t^{-b_2}\mathcal E^{\frac{1}{2}} +C\varepsilon^{-\frac{A+12}{16}}\hat t^{-\frac{nA}{2}-3c}\mathcal E^{\frac{3}{2}+\frac{A}{4}} \leq C\varepsilon^{-1-\frac{nA}{2}}\hat t^{-b_2}\big(\mathcal E^{\frac{1}{2}}+\mathcal E^{\frac{3}{2}+\frac{A}{4}}\big).
\end{equation*}

\smallskip
\textbf{2. The $L^2$-estimate for $ \nabla^2(h^{\frac{1}{2}}\psi)$ and $h^\frac{1}{2}\nabla^2\psi$.} Since
\begin{equation*}
h^{\frac12}\psi=\frac2A\nabla h^{\frac12},
\qquad \curl(h^{\frac12}\psi)=0,
\end{equation*}
we obtain from Lemmas \ref{lem:GN-appendix}--\ref{lem:div-curl} and the H\"older inequality that
\begin{equation}\label{argu}
\begin{aligned}
\|\nabla^2(h^{\frac12}\psi)\|_{L^2}&\leq C\|\nabla\Div(h^{\frac12}\psi)\|_{L^2} \leq C\big(\|\psi\|_{L^6}\|\nabla(h^{\frac12}\psi)\|_{L^3} + \mathcal{H}_h\big)\\
&\leq C\big( \|\psi\|_{L^6}\|h^{\frac12}\psi\|_{L^6}^\frac{1}{2}\|\nabla^2(h^{\frac12}\psi)\|_{L^2}^\frac{1}{2}+\mathcal{H}_h\big) \leq C \big(\mathcal{H}_h^\frac{1}{2}\|\nabla^2(h^{\frac12}\psi)\|_{L^2}^\frac{1}{2}+\mathcal{H}_h\big),
\end{aligned}
\end{equation}
which, along with the Young inequality, implies
\begin{equation}\label{eq:weighted-second-L20}
\|\nabla^2(h^{\frac12}\psi)\|_{L^2}\leq C\mathcal{H}_h.
\end{equation}
Expand $\nabla^2(h^{\frac12}\psi)$ via the Leibniz formula. Then it follows from \eqref{eq:weighted-second-L20} that
\begin{equation*} 
\begin{aligned}
\|h^{\frac12}\nabla^2\psi\|_{L^2}&\leq C\big(\|\psi\|_{L^6}\|\nabla(h^{\frac12}\psi)\|_{L^3} +\|\nabla^2(h^{\frac12}\psi)\|_{L^2}+\|h\|_{L^\infty}^\frac{1}{2}\|\psi\|_{L^6}^3 \big) \\
&\leq C\big(\|\psi\|_{L^6}\|\nabla(h^{\frac12}\psi)\|_{L^3} +\mathcal{H}_h\big),  
\end{aligned}
\end{equation*}
which, along with the argument in \eqref{argu}, leads  to
\begin{equation*} 
\|h^{\frac12}\nabla^2\psi\|_{L^2}\leq C\mathcal{H}_h.
\end{equation*}

\smallskip
\textbf{3. The $L^\infty$-estimate for $h^\frac{1}{2}\psi$ and the $L^3$-estimate for $h^\frac{1}{2}\nabla\psi$.} First, by Lemma \ref{lem:GN-appendix} and \eqref{eq:weighted-second-L20},
\begin{equation*} 
\|h^{\frac12}\psi\|_{L^\infty}\leq C \|h^{\frac12}\psi\|_{L^6}^{1-r^*} \|\nabla^2(h^{\frac12}\psi)\|_{L^2}^{r^*} \leq C\mathcal{H}_\ell^{1-r^*} \mathcal{H}_h^{r^*}.
\end{equation*}

Next, the $L^3$-estimate for $h^\frac{1}{2}\nabla\psi$ follows from the identity
\begin{equation*}
h^{\frac12}\nabla\psi=\nabla(h^{\frac12}\psi)-\frac A2h^{\frac12}\psi\otimes\psi,
\end{equation*}
Lemma \ref{lem:GN-appendix}, and \eqref{eq:weighted-second-L20}:
\begin{equation}\label{jiaquan-L3} 
\|h^{\frac12}\nabla\psi\|_{L^3}\leq C\|h^{\frac12} \psi\|_{L^6}^\frac{1}{2} \|\nabla^2(h^{\frac12} \psi)\|_{L^2}^{\frac12} +C\|h\|_{L^\infty}^\frac{1}{2}\|\psi\|_{L^6}^2 \leq C\mathcal{H}_\ell^\frac{1}{2}\mathcal{H}_h^{\frac12}.
\end{equation}
\end{proof}

The following lemma records the damping generated by the background solution $\ol v$.
\begin{lemma}\label{lem:burgers-damping}
Assume the hypotheses of Proposition \ref{ass:bg}. For every vector field $f\in C_{\mathrm c}^{\infty}(\mathbb R^n)$, $p\in[2,\infty)$ and $m\in\mathbb R$, we have
\begin{equation*}
p\int_{\mathbb R^n}(\overline v\cdot\nabla f+m\hat t^{-1}f)\cdot f|f|^{p-2}\,\mathrm{d}y
=(mp-n)\hat t^{-1}\|f\|_{L^p}^p-\mathfrak J^f_{0,p},
\end{equation*}
and, for $0\leq k\le2$, 
\begin{equation*}
2\sum_{|\sigma|=k}\int_{\mathbb R^n}\partial^\sigma(\overline v\cdot\nabla f+m\hat t^{-1}f)\cdot\partial^\sigma f\,\mathrm{d}y
=(2k+2m-n)\hat t^{-1}\|\nabla^k f\|_2^2-\mathfrak J^f_{k,2}.
\end{equation*}
The remainders $\mathfrak J^f_{0,p}$ and $\mathfrak J^f_{k,2}$ satisfy
\begin{align*}
|\mathfrak J^f_{0,p}|&\leq C\hat t^{-2}\|f\|_{L^p}^p,\\
|\mathfrak J^f_{k,2}|&\leq C\hat t^{-2}\|\nabla^kf\|_2^2+C\delta_{2k}\hat t^{-3}\|\nabla f\|_2\|\nabla^2 f\|_2 .
\end{align*}
\end{lemma}

\begin{proof}
The first identity follows from integration by parts, Proposition \ref{ass:bg}, and Lemma \ref{lem:cutoff-transport-ibp}. To prove the second $L^2$-identity, it suffices to consider the cases $k=1$ and $k=2$. Then,
\begin{equation}\label{tt1}
2\partial^\sigma(\ol v\cdot\nabla f+m\hat t^{-1}f) =2\ol v\cdot\nabla\partial^\sigma f+(2k+2m)\hat t^{-1}\partial^\sigma f +\mathfrak{I}_{\sigma,k},
\end{equation}
where $\mathfrak{I}_{\sigma,k}$ satisfies 
\begin{equation*}
|\mathfrak{I}_{\sigma,k}|\leq C\hat t^{-2}|\ol\cK||\nabla^k f|+C \delta_{2k} |\nabla^2\ol v||\nabla f|. 
\end{equation*}

For the first two terms in \eqref{tt1}, an application of Lemma \ref{lem:cutoff-transport-ibp} leads to
\begin{align*}
&\sum_{|\sigma|=k}\int \big(2\ol v\cdot\nabla\partial^\sigma f+(2k+2m)\hat t^{-1}\partial^\sigma f\big)\cdot\partial^\sigma f\\
&=(2k+2m-n)\hat t^{-1}\norm{\nabla^k f}_{L^2}^2-\hat t^{-2}\sum_{|\sigma|=k}\int(\tr\ol\cK)|\partial^\sigma f|^2.
\end{align*}
For $\mathfrak{I}_{\sigma,k}$ with $1\leq k\le2$, it follows from Proposition \ref{ass:bg} that
\begin{align*}
\|\mathfrak{I}_{\sigma,1}\|_{L^2}&\leq C\hat t^{-2}\|\nabla f\|_{L^2},\\
\|\mathfrak{I}_{\sigma,2}\|_{L^2}&\leq C\big(\hat t^{-2}\|\nabla^2 f\|_{L^2} +\|\nabla^2\ol v\|_{L^\infty}\|\nabla f\|_{L^2}\big)\\
&\leq C\big(\hat t^{-2}\|\nabla^2 f\|_{L^2} +\hat t^{-3}\|\nabla f\|_{L^2}\big).
\end{align*}

Define
\begin{equation*}
-\mathfrak{J}_{k,2}^f=-\hat t^{-2}\sum_{|\sigma|=k}\int(\tr\ol\cK)|\partial^\sigma f|^2+\sum_{|\sigma|=k}\int\mathfrak{I}_{\sigma,k}\cdot\partial^\sigma f.
\end{equation*}
Then we prove the desired estimates and complete the proof. 
\end{proof}

Next, we present the estimates that are associated with the pressure.
\begin{lemma}\label{cor:pressure-decay2}
For $0\leq t\leq T$, 
\begin{equation*}
\varepsilon^{2+nA}\big( \hat t^c\|h\psi\|_{L^6} +\hat t^{b_0}\|\Div(h\psi)\|_{L^2} +\hat t^{b_1}\|\nabla\Div(h\psi)\|_{L^2} +\hat t^{b_2}\|[\nabla^3,h]\psi\|_{L^2}\big) \leq C\hat t^{-1-d}\Phi(\mathcal E).
\end{equation*}
\end{lemma}

\begin{proof}
Let $(\mathcal{H}_\ell,\mathcal{H}_h,r^*)$ be defined as in Lemma \ref{lem:weighted-psi-second}. We divide the proof into four steps.

\smallskip
\textbf{1.} By \eqref{eq:h-basic-decay2} and Lemma
\ref{lem:pointwise-decay2},
\begin{equation*}
\varepsilon^{2+nA}\hat t^c\|h\psi\|_{L^6}\leq C\varepsilon^{2+nA}\hat t^c\|h\|_{L^\infty}\|\psi\|_{L^6} \leq C\varepsilon^{\frac74+(n-\frac{1}{8})A}\hat t^{-nA}\cE^{\frac{A+1}{2}}\leq C\hat t^{-1-d}\Phi(\mathcal E),
\end{equation*}
where we have used
\begin{equation}\label{exex}
nA\geq 1+d,\qquad \frac{A+1}{2}\in \Big[\frac{1}{2},\frac{5+A}{2}\Big].
\end{equation}
Here is exactly where we need to use $0<d\leq nA-1$.  

\smallskip
\textbf{2.} It follows from \eqref{eq:h-basic-decay2}, Lemma \ref{lem:weighted-psi-second}, and the H\"older inequality that
\begin{equation*}
\begin{aligned}
\varepsilon^{2+nA}\hat t^{b_0} \|\Div(h\psi)\|_{L^2}&\leq C\varepsilon^{2+nA}\hat t^{b_0} \|h\|_{L^3}^{\frac12} \big(\|h^{\frac12}\nabla\psi\|_{L^3} +\|h\|_{L^\infty}^\frac{1}{2} \|\psi\|_{L^6}^2\big)\\
&\leq C\varepsilon^{2+nA}\hat t^{b_0} \|h\|_{L^3}^{\frac12}(\mathcal{H}_\ell\mathcal{H}_h)^\frac{1}{2}\leq C\varepsilon^{\eta_1} \hat t^{q_1}(\cE^{p_1}+\cE^{p_2}).
\end{aligned}
\end{equation*}
where $(\eta_1,q_1,p_1,p_2)$ are given as follows and satisfy 
\begin{equation}\label{eta1-eta3}
\begin{aligned}
\eta_1&=\frac{67}{48}+\Big(\frac{3n}{4}-\frac{3}{32}\Big)A>0,\\
q_1&=b_0-\frac{3nA}{4}+\frac n6-\frac{b_2+c}{2}=-2-\frac{3nA}{4}+\frac n6+\frac{b_2-c}{2}\leq -1-\frac{3nA}{4}<-1-d,\\
p_1&=\frac{3A}{8}+\frac{5}{12},\quad \  p_2=\frac{A}{2}+\frac{11}{12},\qquad \ p_1,\ p_2\in \Big[\frac{1}{2},\frac{5+A}{2}\Big].
\end{aligned}
\end{equation}
Consequently, using \eqref{eta1-eta3} and $\varepsilon\in (0,1]$, we have
\begin{equation*}
\varepsilon^{2+nA}\hat t^{b_0} \|\Div(h\psi)\|_{L^2}\leq C\hat t^{-1-d}\Phi(\mathcal E).
\end{equation*}

\smallskip
\textbf{3.} By the Leibniz formula, Lemma \ref{lem:weighted-psi-second}, and \eqref{eq:h-basic-decay2}, we have
\begin{equation*}
\begin{aligned}
\varepsilon^{2+nA}\hat t^{b_1}\|\nabla\Div(h\psi)\|_{L^2}&\leq C\varepsilon^{2+nA}\hat t^{b_1}\big(\|h\|_{L^\infty}^{\frac12}\|h^{\frac12}\nabla\Div\psi\|_{L^2}+ \|h\|_{L^\infty}\|\psi\|_{L^6}^3\big)\\
&\quad + C\varepsilon^{2+nA}\hat t^{b_1}\|h\|_{L^\infty}^{\frac12}\|\psi\|_{L^6}\|h^{\frac12}\nabla\psi\|_{L^3} \\
&\leq C\varepsilon^{2+nA}\hat t^{b_1}\|h\|_{L^\infty}^{\frac12}\mathcal{H}_h + C\varepsilon^{2+nA}\hat t^{b_1}\mathcal{H}_\ell^\frac{3}{2}\mathcal{H}_h^\frac{1}{2}\\
&\leq C\varepsilon^{\eta_2}\hat t^{q_2}(\cE^{p_3}+\cE^{p_4}) +C\varepsilon^{\eta_3}\hat t^{q_3} (\cE^{p_4}+\cE^{p_5}) .
\end{aligned}
\end{equation*}
where $(\eta_i,q_i)$ ($i=2,3$) and $p_j$ ($3\leq j\leq 5$) are given as follows and satisfy  
\begin{align*}
\eta_2&=1+\Big(\frac{n}{2}-\frac{1}{16}\Big)A>0,\qquad \eta_3:=\frac{9}{8}+ \Big(\frac{3n}{4}-\frac{3}{32}\Big)A>0,\\
q_2&=b_1-b_2-\frac{nA}{2}=-1-\frac{nA}{2}<-1-d,\\
q_3&=b_1-\frac{b_2}{2}-\frac{3c}{2}-\frac{3nA}{4}=-1+ \frac{b_2-3c}{2} -\frac{3nA}{4}<-1 -\frac{nA}{2}<-1-d,\\
p_3&=\frac{A}{4}+\frac{1}{2},\quad \ p_4=\frac{A}{2}+\frac{3}{2},\quad \ p_5=\frac{3A}{8}+1,\qquad \  p_3,\ p_4,\ p_5\in \Big[\frac{1}{2},\frac{5+A}{2}\Big].
\end{align*}
Hence, it follows from the above and $\varepsilon\in (0,1]$ that
\begin{equation*}
\varepsilon^{2+nA}\hat t^{b_1}\|\nabla\Div(h\psi)\|_{L^2}\leq C\hat t^{-1-d}\Phi(\mathcal E).
\end{equation*}

\smallskip
\textbf{4.} First, by Lemmas \ref{lem:weighted-psi-second} and \ref{lem:GN-appendix} and the identity $\nabla h=Ah\psi$,
\begin{equation*} 
\begin{aligned}
\|h^{\frac12}\nabla\psi\|_{L^4}^2&\leq C\|h^{\frac12}\nabla\psi\|_{L^3}^{2-2r^*}
\big(\|\psi\|_{L^6}\|h^{\frac12}\nabla\psi\|_{L^3}
+\|h^{\frac12}\nabla^2\psi\|_{L^2}\big)^{2r^*}\\
&\leq C\|\psi\|_{L^6}^{2r^*}\mathcal{H}_\ell\mathcal{H}_h+C\mathcal{H}_\ell^{1-r^*}
\mathcal{H}_h^{1+r^*}.
\end{aligned}
\end{equation*}
Then, for the commutator estimate, the Leibniz formula, Lemma \ref{lem:weighted-psi-second}, and $\nabla h=Ah\psi$ give
\begin{equation*}
\begin{aligned}
\varepsilon^{2+nA}\hat t^{b_2}\|[\nabla^3,h]\psi\|_{L^2}
&\leq C\varepsilon^{2+nA}\hat t^{b_2}\big(\|h^{\frac12}\psi\|_{L^\infty}
\|h^{\frac12}\nabla^2\psi\|_{L^2}+\|h^{\frac12}\nabla\psi\|_{L^4}^2\big)\\
&\quad+C\varepsilon^{2+nA}\hat t^{b_2}\|h^{\frac12}\psi\|_{L^\infty}
\big(\|\psi\|_{L^6}\|h^{\frac12}\nabla\psi\|_{L^3}
+\|h\|_{L^\infty}^{\frac12}\|\psi\|_{L^6}^3\big)\\
&\leq C\varepsilon^{2+nA}\hat t^{b_2}\big(\mathcal{H}_\ell^{1-r^*}\mathcal{H}_h^{1+r^*}+ \|\psi\|_{L^6}^{2r^*}\mathcal{H}_\ell\mathcal{H}_h + \|\psi\|_{L^6}\mathcal{H}_\ell^{\frac{3}{2}-r^*}\mathcal{H}_h^{\frac{1}{2}+r^*}\big)\\
&:=\cC_1+\cC_2+\cC_3.
\end{aligned}
\end{equation*}

Applying the bounds for $(\mathcal{H}_\ell,\mathcal{H}_h)$ in Lemma \ref{lem:weighted-psi-second} and the estimate for $\|\psi\|_{L^6}$, we can write the estimates for $(\mathcal{C}_1,\mathcal{C}_2,\mathcal{C}_3)$ into the form
\begin{align*}
\mathcal{C}_1&\leq C\varepsilon^{\eta_4}\hat t^{q_4}(\cE^{p_6}+\cE^{p_7}),\\
\mathcal{C}_2&\leq C\varepsilon^{\eta_5}\hat t^{q_5}(\cE^{p_7}+\cE^{p_8}),\\
\mathcal{C}_3&\leq C\varepsilon^{\eta_6}\hat t^{q_6}(\cE^{p_9}+\cE^{p_{10}}).
\end{align*}
Then we calculate and estimate $(\eta_i,q_i)$ for $i=4,5,6$ and $p_j$ for $6\leq j\leq 10$.

First, writing $\kappa=\frac{3}{4}+(\frac{n}{2}-\frac{1}{16})A$, the powers of $\varepsilon$ are
\begin{equation*}
\eta_4=(1-r^*)\kappa,\qquad
\eta_5=\kappa-\frac {r^*}2,\qquad
\eta_6=\Big(\frac32-r^*\Big)\kappa-\frac14.
\end{equation*}
Since $\kappa>\frac34$ and $0<r^*\leq\frac12$, we have $\eta_i>0$ for $i=4,5,6$.

Next, the time exponents $(q_4,q_5,q_6)$ are
\begin{align*}
q_4&=-c-(1-r^*)\frac{nA}{2}-r^*(b_2-c),\\
q_5&=q_4-r^*\Big(\frac{nA}{2}+3c-b_2\Big),\qquad
q_6 =q_4-\frac12\Big(\frac{nA}{2}+3c-b_2\Big).
\end{align*}
Since $b_2-3c<\frac{nA}{2}$, it suffices to estimate $q_4$. Using
$\frac{nA}{2}>\frac12$, $b_2-c\geq\frac{9-n}{6}$, and
$d\leq c-\frac{6-n}{12}$, we obtain
\begin{equation*}
q_4<-c-\frac{1-r^*}{2}-\frac{r^*(9-n)}{6}=-c-\frac{6+n}{12}\leq -1-d.
\end{equation*}
Therefore, $q_i<-1-d$ for $i=4,5,6$. 

Finally, the powers of $\cE$ in the bounds for $(\mathcal{H}_\ell,\mathcal{H}_h)$ give
\begin{equation*}
\begin{aligned}
p_6&=1+(1-r^*)\frac A4, \qquad&p_7&=2+r^*+\frac A2,\\
p_8&=1+r^*+\frac A4, \qquad&p_9&=\frac32+\Big(\frac32-r^*\Big)\frac A4,\qquad p_{10}=p_7.
\end{aligned}
\end{equation*}
As $0<r^*\leq\frac12$, we have $\frac12\leq p_j\leq p_7\leq\frac{5+A}{2}$ for $6\leq j\leq10$.

To sum up, since $\varepsilon\in(0,1]$ and $\hat t\geq1$, summing the above three estimates gives
\begin{equation}
\varepsilon^{2+nA}\hat t^{b_2}\|[\nabla^3,h]\psi\|_{L^2}
\leq \cC_1+\cC_2+\cC_3\leq C\hat t^{-1-d}\Phi(\cE).
\end{equation}

\end{proof}

The next lemma concerns estimates for the nonlinear terms $(N_w,N_\psi)$ and $(N_\Omega,N_F,N_G)$. 
\begin{lemma}\label{lem:source-remainders}
For $0\leq t\leq T$,
\begin{equation*}
\hat t^c\|N_w+w\cdot\nabla w\|_{L^6}+\varepsilon^{\frac{1}{4}}\hat t^c\|N_\psi+w\cdot\nabla\psi\|_{L^6} \leq C\hat t^{-1-d}\mathcal E .
\end{equation*}
At the highest order,
\begin{equation*}
\varepsilon^{\frac{2+nA}{2}}\hat t^{b_2} \big\|h^{\frac{1}{2}}(\nabla\operatorname{div}N_\psi+w\cdot\nabla\nabla\operatorname{div}\psi)\big\|_{L^2}
\leq C\hat t^{-1-d}\Phi(\mathcal E).
\end{equation*}
Moreover, for a.e.\ $t\in(0,T)$ and $X\in\{\Omega,F,G\}$,
\begin{equation*}
\sum_{0\leq k\leq 2}\hat t^{b_k}\|\nabla^kN_X+w\cdot\nabla\nabla^kX\|_{L^2} \leq C\hat t^{-1-d}\mathcal E+C\hat t^{-\frac{1+d}{2}}\mathcal E^{\frac{1}{2}}\mathcal D^{\frac{1}{2}}.
\end{equation*}
\end{lemma}
\begin{proof}
Let $(\mathcal{H}_\ell,\mathcal{H}_h,r^*)$ be defined as in Lemma \ref{lem:weighted-psi-second}. We divide the proof into two steps.

\smallskip
\textbf{1. Estimates for $(N_w,N_\psi)$.} By the definitions of $N_w$ and $N_\psi$,
\begin{equation*}
N_w+w\cdot\nabla w=\nu\varepsilon^2\psi\cdot Q(w),\qquad N_\psi+w\cdot\nabla\psi=-(\nabla w)^\top\psi.
\end{equation*}
Hence, Lemma \ref{lem:pointwise-decay2}, together with $0<\nu,\varepsilon\leq1$, implies
\begin{align*}
\begin{aligned}
&\hat t^c\|N_w+w\cdot\nabla w\|_{L^6} +\varepsilon^\frac14\hat t^c\|N_\psi+w\cdot\nabla\psi\|_{L^6}\\
&\leq  C(\nu\varepsilon^2+\varepsilon^\frac14)\hat t^c\|\psi\|_{L^6}\|\nabla w\|_{L^\infty} \leq C\hat t^{-c-\frac{n+6}{2(9-n)}(b_2-c)}\cE\leq C\hat t^{-1-d}\mathcal E,
\end{aligned}
\end{align*}
where we have used the fact that
\begin{equation}\label{relat}
-c-\frac{n+6}{2(9-n)}(b_2-c)\leq -c-\frac{n+6}{12}\leq -1-d.
\end{equation}

Next, the Leibniz formula, Lemma \ref{lem:weighted-psi-second}, and the H\"older inequality lead to
\begin{equation}\label{dff}
\begin{aligned}
&\varepsilon^\frac{2+nA}{2}\hat t^{b_2}\big\|h^\frac12\big(\nabla\Div N_\psi +w\cdot\nabla\nabla\Div\psi\big)\big\|_{L^2}\\
&\leq C\varepsilon^\frac{2+nA}{2}\hat t^{b_2}\big(\|h^\frac12\psi\|_{L^\infty}\|\nabla^3w\|_{L^2} + \|\nabla^2w\|_{L^6}\|h^\frac12\nabla\psi\|_{L^3} + \|\nabla w\|_{L^\infty}\|h^\frac12\nabla^2\psi\|_{L^2}\big)\\
&\leq C\varepsilon^\frac{2+nA}{2}\hat t^{b_2}\big(\|\nabla^3w\|_{L^2}\mathcal{H}_\ell^{1-r^*}\mathcal{H}_h^{r^*}+ \|\nabla^2w\|_{L^6}(\mathcal{H}_\ell\mathcal{H}_h)^\frac{1}{2}+ \|\nabla w\|_{L^\infty}\mathcal{H}_h\big)\\
&:=\mathcal{I}_1+\mathcal{I}_2+\mathcal{I}_3.
\end{aligned}
\end{equation}

According to the estimates in Lemmas \ref{lem:pointwise-decay2}--\ref{lem:weighted-psi-second}, $(\mathcal{I}_1,\mathcal{I}_2,\mathcal{I}_3)$ can be controlled by
\begin{equation*}
\begin{aligned}
\mathcal{I}_1&\leq C\varepsilon^{\eta_7}\hat t^{q_7}(\cE^{p_{11}}+\cE^{p_{12}}),\\
\mathcal{I}_2&\leq C\varepsilon^{\eta_8}\hat t^{q_8}(\cE^{p_{13}}+\cE^{p_{14}}),\\
\mathcal{I}_3&\leq C\varepsilon^{\eta_9}\hat t^{q_9}(\cE^{p_{15}}+\cE^{p_{16}}).
\end{aligned}
\end{equation*}
We then calculate $(\eta_i,q_i)$ ($7\leq i\leq 9$) and $p_j$ ($11\leq j\leq 16$). 

For $\eta_i$ ($7\leq i\leq 9$), recall that
$\kappa=\frac{3}{4}+(\frac{n}{2}-\frac{1}{16})A>\frac{3}{4}$. The factors of $\varepsilon$ in $(\mathcal{H}_\ell,\mathcal{H}_h)$, together with the factor $\varepsilon^{\frac{2+nA}{2}}$ in \eqref{dff}, gives
\begin{equation*}
 \eta_7=(1-r^*)\kappa>0,\qquad \eta_8=\frac{\kappa}{2}>0,\qquad \eta_9=0.
\end{equation*}

For the time weights $q_i$ ($7\leq i\leq 9$), by Lemma \ref{lem:pointwise-decay2}, $\|\nabla^3w\|_{L^2}$, $\|\nabla^2w\|_{L^6}$, and $\|\nabla w\|_{L^\infty}$ are bounded by $C\mathcal E^{\frac{1}{2}}$ times $\hat t^{-b_2}$, $\hat t^{-c-\frac{6(b_2-c)}{9-n}}$, and $\hat t^{-c-\frac{n+6}{2(9-n)}(b_2-c)}$, respectively. Inserting the time weights $\hat t^{-\frac{nA}{2}-c}$ and $\hat t^{-b_2}$ for $\mathcal{H}_\ell$ and $\mathcal{H}_h$ yields
\begin{align*}
 q_7&=-c-(1-r^*)\frac{nA}{2}-r^*(b_2-c),\\
 q_8&=-c-\frac{nA}{4}-\big(\frac{6}{9-n}-\frac12\big)(b_2-c),\qquad
 q_9 =-c-\frac{n+6}{2(9-n)}(b_2-c) .
\end{align*}
Since $\frac{nA}{2}>\frac{1}{2}$, $b_2-c\geq \frac{9-n}{6}$, and $r^*=\frac{n}{2(6-n)}$, we obtain from \eqref{relat} that
\begin{align*}
q_7&<-c-\frac{1-r^*}{2}-\frac{r^*(9-n)}6=-c-\frac{6+n}{12}\leq-1-d,\\
q_8&<-c-\frac14-1+\frac{9-n}{12}=-c-\frac{6+n}{12}\leq-1-d,\qquad
q_9 \leq -c-\frac{6+n}{12}\leq-1-d.
\end{align*}

Finally, for $p_j$ ($11\leq j\leq 16$), the two energy powers in $\mathcal{H}_h$ give
\begin{align*}
 (p_{11},p_{12})&=(1+(1-r^*)\frac{A}{4},1+r^*+\frac{A}{4}),\\
 (p_{13},p_{14})&=(1+\frac{A}{8},\frac{3}{2}+\frac{A}{4}),\qquad
 (p_{15},p_{16}) =(1,2+\frac{A}{4}).
\end{align*}
All six exponents belong to $[1,\frac{5+A}{2}]$, since $0<r^*\leq \frac{1}{2}$. Thus $\mathcal E^{p_j}\leq\Phi(\mathcal E)$ for $11\leq j\le16$. As $0<\varepsilon\le1$ and $\hat t\ge1$, summing the three estimates in \eqref{dff} proves the second assertion.

\smallskip
\textbf{2. Estimates for $(N_\Omega,N_F,N_G)$.} By the definitions of $(N_\Omega,N_F,N_G)$, for $0\leq k\leq2$,
\begin{equation*}
\begin{aligned}
\nabla^kN_\Omega+w\cdot\nabla\nabla^k\Omega &=\nu\varepsilon^2\nabla^k\curl\big(\psi\cdot Q(w)\big) -\nabla^k\mathscr C\big((\nabla w)^2\big) -[\nabla^k,w]\cdot\nabla\Omega,\\
\nabla^kN_F+w\cdot\nabla\nabla^kF &=\nu\varepsilon^2\nabla^k\Div\big(\psi\cdot Q(w)\big) -\nabla^k\big(\nabla w:(\nabla w)^\top\big) -[\nabla^k,w]\cdot\nabla F,\\
\nabla^kN_G+w\cdot\nabla\nabla^kG &=\nu\varepsilon^2\nabla^k\Div\big(S(w)\psi\big) -\nabla^k\big(\nabla w:(\nabla w_{\rm e})^\top\big) -[\nabla^k,w]\cdot\nabla G.
\end{aligned}
\end{equation*}
Fix $X\in\{\Omega,F,G\}$. We write
\begin{equation*}
\nabla^kN_X+w\cdot\nabla\nabla^kX=I_k+J_k,
\end{equation*}
where $I_k$ contains the terms without the factor $\nu\varepsilon^2$ and $J_k$ contains the remaining term. Let $W=w$ for $X=\Omega$ or $F$, and let $W=w_{\rm e}$ for $X=G$. Then
\begin{equation*}
|I_k|\leq C\big|\nabla^k(\nabla w\nabla W)\big| +C\big|[\nabla^k,w]\cdot\nabla X\big|,\qquad |J_k|\leq C\nu\varepsilon^2\big|\nabla^{k+1}(\psi\nabla w)\big|.
\end{equation*}

We first estimate $I_k$. It follows from the Leibniz formula, Lemma \ref{lem:pointwise-decay2}, \eqref{relat}, and the H\"older inequality that, for $0\leq k\le2$,
\begin{equation}\label{ik}
\begin{aligned}
\hat t^{b_k}\|I_k\|_{L^2} &\leq C\hat t^{b_k}\|\nabla w\|_{L^\infty}\|\nabla^{k+1}W\|_{L^2}+C\hat t^{b_k}\|\nabla W\|_{L^\infty} \|\nabla^{k+1}w\|_{L^2}\\
&\quad+C\delta_{2k}\hat t^{b_k}\|\nabla^2w\|_{L^4}\|\nabla^2W\|_{L^4} \leq C\hat t^{-c-\frac{n+6 }{2(9-n)}(b_2-c)}\mathcal E\leq C\hat t^{-1-d}\mathcal E.
\end{aligned}
\end{equation}

We next estimate $J_k$. Expanding the products with the Leibniz formula, we obtain
\begin{equation}\label{jkk}
\begin{aligned}
\hat t^{b_k}\|J_k\|_{L^2}&\leq \underline{C\nu\varepsilon^2\hat t^{b_k}\|\psi\|_{L^\infty}\|\nabla^{k+2}w\|_{L^2}}_{:=J_{k,1}}\\
&\quad+\underline{C\nu\varepsilon^2\hat t^{b_k} \big(\|\nabla\psi\|_{L^\infty}\|\nabla^{k+1}w\|_{L^2}+ \|\nabla^{k+1}\psi\|_{L^2}\|\nabla w\|_{L^\infty}}\\
&\qquad\qquad \quad \qquad\qquad  \underline{ + \delta_{2k}\|\nabla^2\psi\|_{L^4}\|\nabla^2w\|_{L^4}\big)}_{:=J_{k,2}} 
\end{aligned}
\end{equation}
for $0\leq k\leq2$. To estimate $J_{k,1}$, by Lemmas \ref{lem:pointwise-decay2} and \ref{lem:GN-appendix}--\ref{lem:div-curl}, we have
\begin{equation}\label{psi-lwuqiong}
\begin{aligned}
\nu^\frac12\varepsilon\|\psi\|_{L^\infty} &\leq C\nu^\frac12\varepsilon \|\psi\|_{L^6}^{1-\frac{n}{2(9-n)}}
\|\nabla^3\psi\|_{L^2}^{\frac{n}{2(9-n)}} \leq C\nu^{\frac{9-2n}{2(9-n)}}\varepsilon^{\frac{54-13n}{8(9-n)}}\hat t^{-c- \frac{n}{2(9-n)}(b_2-c)}\cE^\frac12\\
&\leq C\hat t^{-c-\frac{n}{2(9-n)}(b_2-c)}\cE^\frac12\leq C\hat t^{-\frac{1+d}{2}}\cE^\frac12,    
\end{aligned}
\end{equation}
where we used $0<\nu,\varepsilon\leq1$ and
\begin{equation*}
-c-\frac{n}{2(9-n)}(b_2-c)\leq -c-\frac{n}{12}<-\frac{1+d}{2}.
\end{equation*}
Hence, it follows from the relation
\begin{equation*} 
-1-\frac{1+d}{2}=-\frac{3+d}{2}<-1-d,
\end{equation*}
Lemma \ref{lem:pointwise-decay2}, and \eqref{psi-lwuqiong} that
\begin{equation}\label{jk1}
J_{k,1}\leq C\hat t^{-1-\frac{1+d}{2}}\cE^{p_1}+ \delta_{2k}C\hat t^{-\frac{1+d}{2}}\cE^\frac12\cD^\frac12\leq C\hat t^{-1-d}\mathcal E+C\hat t^{-\frac{1+d}{2}}\mathcal E^{\frac{1}{2}}\mathcal D^{\frac{1}{2}}.
\end{equation}
For $J_{k,2}$, using Lemma \ref{lem:pointwise-decay2}, \eqref{relat}, and the same calculation as $I_k$ in \eqref{ik}, we have
\begin{equation}\label{jk2}
J_{k,2}\leq C\hat t^{-c-\frac{n+6}{2(9-n)}(b_2-c)}\cE\leq C\hat t^{-1-d}\mathcal E.
\end{equation}

Summing \eqref{ik}--\eqref{jkk} and \eqref{jk1}--\eqref{jk2} over $0\leq k\leq2$, we derive the last assertion of this lemma.
\end{proof}

Finally, we conclude the estimates of the linear remainders $(\ol R_w,\ol R_\psi,\ol R_\Omega,\ol R_F,\ol R_G)$.  Set
\begin{equation*}
\ol B_\Omega=\nu\varepsilon^2\alpha\Delta\curl\overline v,\qquad
\ol B_F=\nu\varepsilon^2(2\alpha+\beta)\Delta\Div\overline v,\qquad \ol B_G=0 .
\end{equation*}
Then we have the following estimates.

\begin{lemma}\label{lem:linear}
For $0\leq t\leq T$, 
\begin{equation*}
\hat t^c\big(\|\overline R_w\|_{L^6}+\varepsilon^{\frac{1}{4}}\|\overline R_\psi\|_{L^6}\big)
+\sum_{X\in\{\Omega,F,G\}}\sum_{0\leq k\leq 2}\hat t^{b_k}
\|\nabla^k(\overline R_X-\delta_{2k}\ol B_X)\|_{L^2}
\leq C\hat t^{-1-d}(\mathcal E^{\frac{1}{2}}+\varepsilon^{\frac{1}{4}}).
\end{equation*}
The weighted density linear remainder satisfies
\begin{equation*}
\varepsilon^{\frac{2+nA}{2}}\hat t^{b_2}\|h^{\frac{1}{2}}\nabla\operatorname{div}\overline R_\psi\|_{L^2}
\leq C\hat t^{-1-d}\big(\Phi(\mathcal E)+\varepsilon^{\frac{1}{4}}\big).
\end{equation*}
\end{lemma}

\begin{proof}
It follows from Proposition \ref{ass:bg}, Lemma \ref{lem:GN-appendix}, and $\nabla^j\ol\cK=\hat t^2\nabla^{j+1}\ol v$ that
\begin{equation}\label{422}
\begin{aligned}
\|\nabla^j\ol v\|_{L^p}&\leq C\hat t^{\frac np-(j+1)} &&\text{for }(j,p)\in\{(2,6),(3,2),(4,2)\},\\
\|\nabla^j\ol\cK\|_{L^p}&\leq C\hat t^{\frac np-j} &&\text{for }(j,p)\in\{(0,\infty),(1,2),(1,3),(1,6),(2,2),(3,2)\}.
\end{aligned}
\end{equation}
Besides, let $(\mathcal{H}_\ell,\mathcal{H}_h,r^*)$ be defined as in Lemma \ref{lem:weighted-psi-second}. We divide the proof into two steps.

\smallskip
\textbf{1. Estimates for $(\ol R_w,\ol R_\psi)$.} We first give the $L^6$-estimate and the weighted $L^2$-estimates. By the definitions of $(\ol R_w,\ol R_\psi)$ and the algebraic structure of the operators $(L,\mathscr Q)$, we have
\begin{equation*}
\begin{aligned}
|\ol R_w|&\leq C\nu\varepsilon^2|\nabla^2\ol v| +C\nu\varepsilon^2\hat t^{-2}|\ol\cK||\psi| +C\hat t^{-2}|\ol\cK||w|,\\
|\ol R_\psi| &\leq C|\nabla^2\ol v| +C\hat t^{-2}|\ol\cK||\psi|.
\end{aligned}
\end{equation*}
Estimate \eqref{422} directly yields
\begin{equation}\label{1'}
\nu\varepsilon^2\hat t^c\|\nabla^2\ol v\|_{L^6}\leq C\varepsilon^2\hat t^{c+\frac n6-3},\qquad \varepsilon^\frac14\hat t^c\|\nabla^2\ol v\|_{L^6} \leq C\varepsilon^\frac14\hat t^{c+\frac n6-3}.
\end{equation}
Moreover, by Lemma \ref{lem:pointwise-decay2} and
$0<\nu,\varepsilon\leq1$,
\begin{equation}\label{3'}
\hat t^{c-2}\|\ol\cK\|_{L^\infty}\|\psi\|_{L^6} \leq C\varepsilon^{-\frac{1}{4}}\hat t^{-2}\cE^\frac12,\qquad \hat t^{c-2}\|\ol\cK\|_{L^\infty}\|w\|_{L^6} \leq C\hat t^{-2}\cE^\frac12.    
\end{equation}
Combining \eqref{1'}--\eqref{3'} with $c+\frac{n}{6}-3\leq -2<-1-d$ establishes
\begin{equation}
\hat t^c\big(\|\overline R_w\|_{L^6}+\varepsilon^{\frac{1}{4}}\|\overline R_\psi\|_{L^6}\big)
\leq C\hat t^{-1-d}(\mathcal E^{\frac{1}{2}}+\varepsilon^{\frac{1}{4}})
\end{equation}

We next establish the $h$-weighted estimate. Let $(\mathcal{H}_\ell,\mathcal{H}_h,r^*)$ be defined as in Lemma \ref{lem:weighted-psi-second}. Apply $\nabla\Div$ to $\ol R_\psi$ and expand the products by the Leibniz formula. Then
\begin{equation}\label{pre1}
h^\frac{1}{2}|\nabla\Div\ol R_\psi|\leq Ch^\frac{1}{2}|\nabla^4\ol v|+C\hat t^{-2}h^\frac{1}{2} \big(|\ol\cK||\nabla^2\psi|+|\nabla\ol\cK||\nabla\psi|+|\nabla^2\ol\cK||\psi|\big):=\sum_{4\leq i\leq 7}\mathcal{I}_i.
\end{equation}
It follows from \eqref{eq:h-basic-decay2}, \eqref{422}, and Lemma \ref{lem:weighted-psi-second} that
\begin{equation}\label{pre2}
\begin{aligned}
\varepsilon^\frac{2+nA}{2}\hat t^{b_2}\|\mathcal{I}_4\|_{L^2}&\leq C\varepsilon^\frac{2+nA}{2}\hat t^{b_2}\|h\|_{L^\infty}^\frac12\|\nabla^4\ol v\|_{L^2}\leq C\varepsilon^{\eta_{10}}\hat t^{q_{10}}\cE^{p_{17}},\\
\varepsilon^\frac{2+nA}{2}\hat t^{b_2}\|\mathcal{I}_5\|_{L^2}&\leq C\varepsilon^\frac{2+nA}{2}\hat t^{-2+b_2}\|\ol\cK\|_{L^\infty}\|h^\frac12\nabla^2\psi\|_{L^2}\\
&\leq C\varepsilon^\frac{2+nA}{2}\hat t^{-2+b_2}\mathcal{H}_h \leq C\varepsilon^{\eta_{11}}\hat t^{q_{11}}(\cE^{p_{18}}+\cE^{p_{19}}),\\
\varepsilon^\frac{2+nA}{2}\hat t^{b_2}\|\mathcal{I}_6\|_{L^2}&\leq C\varepsilon^\frac{2+nA}{2}\hat t^{-2+b_2}\|\nabla\ol\cK\|_{L^6}\|h^\frac12\nabla\psi\|_{L^3} \\
&\leq C\varepsilon^\frac{2+nA}{2}\hat t^{b_2+\frac{n}{6}-3}(\mathcal{H}_\ell\mathcal{H}_h)^\frac{1}{2} \leq C\varepsilon^{\eta_{12}}\hat t^{q_{12}}(\cE^{p_{20}}+\cE^{p_{21}}),\\
\varepsilon^\frac{2+nA}{2}\hat t^{b_2}\|\mathcal{I}_7\|_{L^2}&\leq C\varepsilon^\frac{2+nA}{2}\hat t^{-2+b_2}\|\nabla^2\ol\cK\|_{L^2}\|h^\frac12\psi\|_{L^\infty}\\
&\leq C\varepsilon^\frac{2+nA}{2}\hat t^{b_2+\frac{n}{2}-4}\mathcal{H}_\ell^{1-r^*}\mathcal{H}_h^{r^*} \leq C\varepsilon^{\eta_{13}}\hat t^{q_{13}}(\cE^{p_{22}}+\cE^{p_{23}}).
\end{aligned}
\end{equation}
Here, $(\eta_i,q_i)$ ($10\leq i\leq 13$) and $p_j$ ($17\leq j\leq 23$) are given and estimates as follows.

Recall $\kappa=\frac{3}{4}+(\frac{n }{2}-\frac{1}{16})A>\frac{3}{4}$. In \eqref{pre2} the factors involving the density are, in order, $\|h\|_{L^\infty}^{\frac{1}{2}}$, $\mathcal{H}_h$, $(\mathcal{H}_\ell\mathcal{H}_h)^{\frac{1}{2}}$, and $\mathcal{H}_\ell^{1-r^*}\mathcal{H}_h^{r^*}$. Inserting the bounds of Lemma \ref{lem:weighted-psi-second} gives
\begin{equation*}
\eta_{10}=1+\frac{nA}{2}-\frac{A}{16}>0,\qquad \eta_{11}=0,\qquad \eta_{12}=\frac{\kappa}{2}>0,\qquad \eta_{13}=(1-r^*)\kappa>0.
\end{equation*}

For the time exponents $q_i$ ($10\leq i\leq 13$), using $b_2-c\leq 2- \frac{n}{3}$,
\begin{align*}
q_{10}&=b_2+\frac n2-5-\frac{nA}{2}=-2-\theta-\frac{nA}{2},\qquad q_{11}=-2,\\
q_{12}&=-3+\frac n6+\frac{b_2-c}{2}-\frac{nA}{4}\leq-2-\frac{nA}{4},\\
q_{13}&=-1-\theta-(1-r^*)\Big(\frac{nA}{2}+c\Big)-r^*b_2=-1-\theta+q_4,
\end{align*}
where the exponent $q_4<-1-d$ is obtained in Step 4 of the proof of Lemma \ref{cor:pressure-decay2}. Thus, we have $q_i<-1-d$ for $10\leq i\leq13$.

Finally, the energy powers $p_j$ for $17\leq j\leq 23$ are
\begin{align*}
p_{17}&=\frac A4, & p_{18}&=\frac12, & p_{19}&=\frac32+\frac A4,\\
p_{20}&=\frac12+\frac A8, & p_{21}&=1+\frac A4,\\
p_{22}&=\frac12+(1-r^*)\frac A4, & p_{23}&=\frac12+r^*+\frac A4.
\end{align*}
For $18\leq j\leq23$, we have $\leq p_j\in [\frac{1}{2},\frac{5+A}{2}]$, so that $\cE^{p_j}\leq\Phi(\cE)$. For $j=17$, if $\cE\leq1$, then $\varepsilon^{\eta_{10}}\cE^{\frac{A}{4}}\leq\varepsilon^{\frac{1}{4}}$; if $\cE\geq1$, then $\varepsilon^{\eta_{10}}\cE^{\frac{A}{4}}\leq\cE^{\frac{5+A}{2}}\leq \Phi(\cE)$. 

Therefore, these calculations show that the right-hand side of \eqref{pre2} can be controlled by $C\hat t^{-1-d}\big(\Phi(\mathcal E)+\varepsilon^{\frac{1}{4}}\big)$. Consequently, together with \eqref{pre1}, this yields 
\begin{equation*}
\varepsilon^{\frac{2+nA}{2}}\hat t^{b_2}\|h^{\frac{1}{2}}\nabla\operatorname{div}\overline R_\psi\|_{L^2}
\leq \sum_{4\leq i\leq 7}\varepsilon^{\frac{2+nA}{2}}\hat t^{b_2}\|\mathcal{I}_i\|_{L^2}\leq C\hat t^{-1-d}\big(\Phi(\mathcal E)+\varepsilon^{\frac{1}{4}}\big).
\end{equation*}

\smallskip
\textbf{2. Estimates for $(\ol R_\Omega,\ol R_F,\ol R_G)$.} Suppressing the coefficients and retaining only the derivative structure, we may write $(\ol R_\Omega,\ol R_F,\ol R_G)$ schematically as
\begin{equation}\label{defRRR}
\ol R_X =\ol B_X+\nu\varepsilon^2\hat t^{-2}\nabla(\ol\cK \psi)+\hat t^{-2}\nabla(\ol\cK w) +\hat t^{-2}\ol\cK\nabla W.
\end{equation}
where $W=w$ for $X=\Omega$ or $F$ and $W=w_{\rm e}$ for $X=G$. Therefore, it suffices to establish the estimates for the following two types of terms:
\begin{equation*}
\overline{B}_X,\qquad \wt I_{Z}= \hat t^{-2}\nabla(\ol\cK Z)+\hat t^{-2}\ol\cK\nabla Z\quad\text{for $Z\in \{\nu\varepsilon^2\psi,w,w_{\rm e}\}$}.
\end{equation*}

We first estimate $\overline{B}_X$. Since we estimate $\nabla^k(\overline R_X-\delta_{2k}\overline B_X)$, it suffices to show the estimates for $\nabla^{k}\overline{B}_X$ with $k=0,1$. Then, it follows from \eqref{422} that, for $k=0,1$,
\begin{equation}\label{1}
\hat t^{b_k}\|\nabla^{k}\overline{B}_X\|_{L^2}\leq C\varepsilon^2\hat t^{-3-\theta}\leq C\varepsilon^\frac{1}{4}\hat t^{-1-d}.
\end{equation}

Next, for $\wt I_Z$, the Leibniz formula, \eqref{422}, and Lemma \ref{lem:pointwise-decay2} imply that, for $0\leq k\leq 2$,
\begin{equation}\label{2}
\begin{aligned}
\hat t^{b_k}\|\nabla^{k}\wt I_Z\|_{L^2}&\leq C\hat t^{-2+b_k}\big(\|Z\|_{L^\infty}\|\nabla^{k+1}\ol\cK\|_{L^2}
+ \|\ol\cK\|_{L^\infty}\|\nabla^{k+1}Z\|_{L^2}\big)\\
&\quad+C\hat t^{-2+b_k}\big((1-\delta_{0k})\|\nabla Z\|_{L^\infty}\|\nabla^k\ol\cK\|_{L^2}+ \delta_{2k} \|\nabla^2Z\|_{L^6}\|\nabla\ol\cK\|_{L^3}\big)\\
&\leq C\big(\hat t^{(1-\frac n{2(9-n)})(b_2-c)+\frac n2-5}+\hat t^{-2}\big)\cE^\frac{1}{2}\\
&\quad +C\big(\hat t^{(1-\frac{n+6}{2(9-n)})(b_2-c)+\frac n2-4}+\hat t^{(1-\frac{6}{9-n})(b_2-c)+\frac n3-3}\big)\cE^\frac{1}{2} \leq C\hat t^{-1-d}\cE^\frac12,
\end{aligned}
\end{equation}
where we have used the facts that $-2<-1-d$ and 
\begin{equation*}
\begin{aligned}
&\Big(1-\frac{n}{2(9-n)}\Big)(b_2-c)+\frac n2-5<-2,\\
&\Big(1-\frac{n+6}{2(9-n)}\Big)(b_2-c)+\frac n2-4<-2,\qquad
\Big(1-\frac{6}{9-n}\Big)(b_2-c)+\frac n3-3\leq-2.    
\end{aligned}
\end{equation*}

Therefore, combining \eqref{defRRR} with \eqref{1}--\eqref{2} proves
\begin{equation*}
\sum_{0\leq k\leq 2}\hat t^{b_k}
\|\nabla^k(\overline R_X-\delta_{2k}\ol B_X)\|_{L^2}
\leq C\hat t^{-1-d}(\mathcal E^{\frac{1}{2}}+\varepsilon^{\frac{1}{4}}),
\end{equation*}
where $X=\Omega$, $F$, or $G$.
\end{proof}

\subsection{Proof of Proposition \ref{prop:energy-ode}}\label{subsec:4.3}

With the auxiliary estimates presented in \S\ref{subsec:fuzhu}, we are ready to establish the differential energy inequality in Proposition \ref{prop:energy-ode}.  

\subsubsection{Estimates for $(w,\Omega,F,G)$}\label{subsubsec:curl}

We begin with the lower-order estimate for $w$.

\begin{lemma}\label{lem:lower-order2}
For a.e. $t\in(0,T)$,
\begin{equation*}
\frac{\dd E^w}{\dd t}\leq C\varepsilon^{\frac14}\hat t^{-1} \cE +C\hat t^{-1-d}\big(\cE^\frac{1}{2}\Phi(\cE)+\varepsilon^\frac{1}{4}\big).
\end{equation*}
\end{lemma}

\begin{proof}
Test $\eqref{system:w-psi}_1$ against $2|w|^4w(\|w\|_{L^6}^6+\iota)^{-\frac{2}{3}}$ with $\iota>0$ and integrate over $\R^n$. Then, letting $\iota\to 0$, we obtain from Lemma \ref{lem:burgers-damping} that, for a.e. $t\in(0,T)$,
\begin{equation}\label{eq:w-L6-low1}
\frac{\dd}{\dd t}\|w\|_{L^6}^2+\Big(2-\frac n3\Big)\hat t^{-1}\|w\|_{L^6}^2 \leq\mathfrak F_0,
\end{equation}
where, by the H\"older inequality,
\begin{equation*}
\begin{aligned}
\mathfrak F_0
&\leq C(\hat t^{-2}+\|\nabla w\|_{L^\infty})\|w\|_{L^6}^2 +C\nu\varepsilon^2\big(\|\nabla^2w\|_{L^6} +  \hat t^{-1}\|\psi\|_{L^6}\big)\|w\|_{L^6} \\
&\quad+C\big(\varepsilon^{2+nA}\|h\psi\|_{L^6}+\|N_w+w\cdot\nabla w\|_{L^6}+\|\ol R_w\|_{L^6}\big)\|w\|_{L^6}.
\end{aligned}
\end{equation*}

It follows from Lemmas \ref{lem:pointwise-decay2} and \ref{cor:pressure-decay2}--\ref{lem:linear} that
\begin{equation}\label{used0}
\begin{aligned}
\hat t^{2c}\mathfrak F_0 &\leq C\big(\varepsilon^{\frac74}\hat t^{-1}+\nu\varepsilon^2\hat t^{-\frac{6}{9-n}(b_2-c)}+\hat t^{-2}\big)\cE+C\hat t^{-c-\frac{n+6}{2(9-n)}(b_2-c)}\cE^\frac{3}{2}\\
&\quad +C\hat t^{-1-d}\big(\Phi(\cE)+\cE^\frac{1}{2}+\varepsilon^\frac{1}{4}\big)\cE^\frac{1}{2} \leq C\varepsilon^{\frac14}\hat t^{-1} \cE +C\hat t^{-1-d}\big(\cE^\frac{1}{2}\Phi(\cE)+\varepsilon^\frac{1}{4}\big).
\end{aligned}
\end{equation}
Here we used \eqref{relat}, $-\frac{6}{9-n}(b_2-c)\leq -1$, $\cE\leq \cE^\frac{1}{2}\Phi(\cE)$,  and the Young inequality in the form
\begin{equation}\label{inform}
\varepsilon^\frac{1}{4}\hat t^{-1-d}\cE^{\frac12} \leq C\varepsilon^{\frac14}\hat t^{-1-d}(\cE+1)\leq C \hat t^{-1-d}\big(\cE^\frac{1}{2}\Phi(\cE) +\varepsilon^{\frac14}\big).
\end{equation}

Finally, multiplying \eqref{eq:w-L6-low1} by $\hat t^{2c}$ and then using \eqref{used0} and $2-\frac n3-2c\geq0$,  we obtain the desired inequality of this lemma.
\end{proof}

The next estimate controls the rotational part of $w$.

\begin{lemma}\label{lem:curl2}
For a.e. $t\in(0,T)$,
\begin{equation*}
\frac{\dd E^\Omega}{\dd t}+\cD^\Omega- \frac{\cD}{200}\leq C\hat t^{-1-d}\big(\cE^\frac{1}{2}\Phi(\cE)+\varepsilon^\frac{1}{4}\big).
\end{equation*}
\end{lemma}

\begin{proof}
Apply $\partial^\sigma$ with $|\sigma|=k$ ($k=0,1,2$) to $\eqref{eq:3.9}_1$, multiply the resulting equation by $2\partial^\sigma\Omega$, and integrate over $\R^n$. Summing over all $\sigma$ with $|\sigma|=k$ and applying Lemma \ref{lem:burgers-damping} with $p=m=2$, we obtain that, for a.e. $t\in(0,T)$,
\begin{equation}\label{eq:curl-energy-classified}
\begin{aligned}
&\frac{\dd}{\dd t}\|\nabla^k \Omega\|_{L^2}^2
 +(2k+4-n)\hat t^{-1}\|\nabla^k\Omega\|_{L^2}^2
+2\nu\varepsilon^2 \alpha\|\nabla^{k+1} \Omega\|_{L^2}^2\\
&=\mathfrak J_{k,2}^\Omega+\mathfrak T_k^\Omega
+\mathfrak N_k^\Omega+\mathfrak R_k^\Omega+\delta_{2k}\mathfrak L^\Omega,
\end{aligned}
\end{equation}
where $\mathfrak J_{k,2}^\Omega$ is defined in Lemma \ref{lem:burgers-damping} and
\begin{equation*} 
\begin{aligned}
\mathfrak T_k^\Omega &:=-2\sum_{|\sigma|=k}\int (w\cdot\nabla\partial^\sigma\Omega)\cdot\partial^\sigma\Omega,\qquad
\mathfrak N_k^\Omega  :=2\sum_{|\sigma|=k}\int
\big(\partial^\sigma N_\Omega+w\cdot\nabla\partial^\sigma\Omega\big)
\cdot\partial^\sigma\Omega,\\
\mathfrak R_k^\Omega& :=2\sum_{|\sigma|=k}\int
\partial^\sigma\big(\ol R_\Omega-\delta_{2k}\ol B_\Omega\big)\cdot\partial^\sigma\Omega,\\
\mathfrak L^\Omega& := 2 \sum_{|\sigma|=2} \int
\partial^\sigma \ol B_\Omega\cdot\partial^\sigma\Omega,\qquad \ol B_\Omega=\nu\varepsilon^2\alpha\Delta\curl\overline v.
\end{aligned}
\end{equation*}

First, the bound for $\mathfrak J_{k,2}^\Omega$ in Lemma \ref{lem:burgers-damping}, together with the definition of $E^\Omega$, implies
\begin{equation}\label{eq:curl-bg-comm}
\begin{aligned}
\sum_{0\leq k\leq2}\hat t^{2b_k}|\mathfrak J_{k,2}^\Omega|&\leq C\hat t^{-2}E^\Omega+C\hat t^{2b_2-3}\|\nabla\Omega\|_{L^2}\|\nabla^2\Omega\|_{L^2} \leq C\hat t^{-2}\cE\leq C\hat t^{-1-d}\cE^\frac{1}{2}\Phi(\cE).
\end{aligned}
\end{equation}

Next, we obtain from integration by parts, Lemma \ref{lem:pointwise-decay2}, \eqref{relat}, and Proposition \ref{ass:bg} that
\begin{equation}\label{eq:transport-curl-bound}
\begin{aligned}
\sum_{0\leq k\leq2}\hat t^{2b_k}|\mathfrak T_k^\Omega|&\leq C\sum_{0\leq k\leq2}\hat t^{2b_k}\|\nabla w\|_{L^\infty}\|\nabla^k\Omega\|_{L^2}^2\\
&\leq C\hat t^{-c-\frac{n+6}{2(9-n)}(b_2-c)}\cE^{\frac{3}{2}} \leq C\hat t^{-1-d}\cE^{\frac{1}{2}}\Phi(\cE).
\end{aligned}
\end{equation}
Moreover, by $-4-2\theta<-1-d$ and the Young inequality,
\begin{equation}
\begin{aligned}
\hat t^{2b_2}\mathfrak{L}^\Omega& =-2\nu\varepsilon^2\alpha\hat t^{2b_2} \sum_{|\sigma|=2}\int \partial^\sigma\nabla\curl\ol v\cdot\partial^\sigma\nabla\Omega\\
&\leq C\varepsilon\hat t^{b_2}\|\nabla^4\ol v\|_{L^2}(\cD^\Omega)^\frac12\leq C\varepsilon^2\hat t^{-4-2\theta}+\frac{\cD}{400}\leq C\varepsilon^\frac{1}{4}\hat t^{-1-d}+\frac{\cD}{400}.
\end{aligned}
\end{equation}

Finally, using Lemmas \ref{lem:source-remainders}--\ref{lem:linear}, the Young inequality, and \eqref{inform}, we obtain
\begin{equation}\label{N_R}
\begin{aligned}
\sum_{0\leq k\leq2}\hat t^{2b_k}|\mathfrak N_k^\Omega|&\leq C\sum_{0\leq k\leq2}\hat t^{b_k}\|\nabla^kN_\Omega+w\cdot\nabla\nabla^k\Omega\|_{L^2}(E_k^\Omega)^\frac12\\
&\leq C \hat t^{-1-d}\cE^\frac{3}{2}+ C\hat t^{-\frac{1+d}{2}}\cE\cD^\frac{1}{2}\leq C\hat t^{-1-d}\cE^\frac{1}{2}\Phi(\cE) +\frac{\cD}{400},\\
\sum_{0\leq k\leq2}\hat t^{2b_k}|\mathfrak R_k^\Omega|&\leq C\sum_{0\leq k\leq2}\hat t^{b_k} \big\|\nabla^k\big(\ol R_\Omega-\delta_{2k} \ol B_\Omega\big)\big\|_{L^2}(E_k^\Omega)^\frac12\\
&\leq C\hat t^{-1-d}(\cE^\frac{1}{2}+\varepsilon^\frac{1}{4})\cE^\frac{1}{2}\leq C\hat t^{-1-d}\big(\cE^\frac{1}{2}\Phi(\cE)+\varepsilon^\frac{1}{4}\big).
\end{aligned}
\end{equation}

Multiplying \eqref{eq:curl-energy-classified} by $\hat t^{2b_k}$ and summing over $0\leq k\leq2$, we conclude the desired estimate from \eqref{eq:curl-bg-comm}--\eqref{N_R} and $2k+4-n-2b_k=2+2\theta>0$. 
\end{proof}

Finally, we estimate the divergences of $(w,w_{\rm e})$.

\begin{lemma}\label{lem:effective-div2}
For a.e. $t\in(0,T)$,
\begin{equation*}
\begin{aligned}
\frac{\dd}{\dd t}(E^F+E^G)+\cD^F- \frac{\cD}{100} &\leq -2K\gamma\varepsilon^{2+nA}\hat t^{2b_2}\sum_{|\sigma|=2}\int (h \partial^\sigma\Div\psi)\partial^\sigma (F+G)\\
&\quad+C\hat t^{-1-d}\big(\cE^\frac{1}{2}\Phi(\cE)+\varepsilon^\frac{1}{4}\big).
\end{aligned}
\end{equation*}
\end{lemma}

\begin{proof}
We divide the proof into three steps.

\smallskip
\textbf{1. Classified energy identities.}
Apply $\partial^\sigma$ with $|\sigma|=k$ ($k=0,1,2$) to $\eqref{eq:3.9}_2$--$\eqref{eq:3.9}_3$, multiply the resulting equations by $2\partial^\sigma F$ and $2\partial^\sigma G$, respectively, and integrate over $\R^n$. Summing over all $\sigma$ with $|\sigma|=k$ and applying Lemma \ref{lem:burgers-damping}, we obtain that, for a.e. $t\in(0,T)$,
\begin{align}
&\begin{aligned}
&\frac{\dd}{\dd t}\|\nabla^kF\|_{L^2}^2+(2k+4+2\chi-n)\hat t^{-1}\|\nabla^kF\|_{L^2}^2 +2\nu\varepsilon^2(2\alpha+\beta)\|\nabla^{k+1}F\|_{L^2}^2\\
&=2\chi\hat t^{-1}\sum_{|\sigma|=k}\int\partial^\sigma G\,\partial^\sigma F+\mathfrak J_{k,2}^F+\mathfrak T_k^F+\mathfrak N_k^F+\mathfrak R_k^F+\mathfrak P_k^F+\delta_{2k}\mathfrak L^F,
\end{aligned}\label{eq:F-classified-energy}\\
&\begin{aligned}
&\frac{\dd}{\dd t}\|\nabla^kG\|_{L^2}^2+(2k+4-2\chi-n)\hat t^{-1}\|\nabla^kG\|_{L^2}^2\\
&=-2\chi\hat t^{-1}\sum_{|\sigma|=k}\int\partial^\sigma G\,\partial^\sigma F+\mathfrak J_{k,2}^G+\mathfrak T_k^G+\mathfrak N_k^G+\mathfrak R_k^G+\mathfrak P_k^G,
\end{aligned}\label{eq:G-classified-energy}
\end{align}
where $(\mathfrak J_{k,2}^F,\mathfrak J_{k,2}^G)$ are defined as in Lemma \ref{lem:burgers-damping},
\begin{align*}
\mathfrak T_k^X &:=-2\sum_{|\sigma|=k}\int (w\cdot\nabla \partial^\sigma X)\,\partial^\sigma X,\qquad \mathfrak N_k^X :=2\sum_{|\sigma|=k}\int \big(\partial^\sigma N_X+w\cdot\nabla\partial^\sigma X\big)
\,\partial^\sigma X,\\
\mathfrak P_k^X &:=-2K\gamma\varepsilon^{2+n(\gamma-1)} \sum_{|\sigma|=k}\int\partial^\sigma\Div(h\psi)\,\partial^\sigma X,
\end{align*}
for $X=F$ or $G$, and
\begin{equation*}
\begin{aligned}
\mathfrak R_k^G &:=2\sum_{|\sigma|=k}\int \partial^\sigma\ol R_G\,\partial^\sigma G,\qquad
\mathfrak L^F := 2\sum_{|\sigma|=2}\int \partial^\sigma \ol B_F\,\partial^\sigma F,\\
\mathfrak R_k^F &:=2\sum_{|\sigma|=k}\int \partial^\sigma\big(\ol R_F-\delta_{2k}\ol B_F\big)\,\partial^\sigma F ,\qquad \ol B_F=\nu\varepsilon^2(2\alpha+\beta) \Delta\Div\ol v.
\end{aligned}
\end{equation*}

\smallskip
\textbf{2. Estimates for $F$.} Notice that the terms $(\mathfrak J_{k,2}^F,\mathfrak T_k^F,\mathfrak N_k^F,
\mathfrak R_k^F,\mathfrak L^F)$ have the same structure as their $\Omega$-counterparts in the proof of Lemma \ref{lem:curl2}. In particular, repeating the argument in the proof of Lemma \ref{lem:curl2}, we obtain 
\begin{equation*}
\sum_{0\leq k\leq2}\hat t^{2b_k}\big(|\mathfrak J_{k,2}^F|+|\mathfrak T_k^F|+|\mathfrak N_k^F|
+|\mathfrak R_k^F|+\delta_{2k}|\mathfrak L^F|\big) \leq C\hat t^{-1-d}\big(\cE^\frac{1}{2}\Phi(\cE) +\varepsilon^\frac14\big)+\frac{\cD}{200}.
\end{equation*}

It remains to treat $\mathfrak P_k^F$. For $k=0,1$, Lemma \ref{cor:pressure-decay2} yields
\begin{equation}\label{eq:div-pressure-low}
\hat t^{2b_k}|\mathfrak P_k^F|\leq C\varepsilon^{2+nA}\hat t^{b_k} \|\nabla^k\Div(h\psi)\|_{L^2}(E_k^F)^\frac12\leq C \hat t^{-1-d}\cE^{\frac{1}{2}}\Phi(\cE).
\end{equation}
For $k=2$, it follows from the Leibniz formula and Lemma \ref{cor:pressure-decay2} that
\begin{equation}\label{eq:div-pressure-top-rem}
\begin{aligned}
\hat t^{2b_2}\mathfrak P_2^F &=-2K\gamma\varepsilon^{2+nA}\hat t^{2b_2} \sum_{|\sigma|=2}\int (h \partial^\sigma \Div\psi)\partial^\sigma F \\
&\quad -2K\gamma\varepsilon^{2+nA} \hat t^{2b_2}\sum_{|\sigma|=2}\int ([\partial^\sigma\Div,h]\psi) \partial^\sigma F\\
&\leq -2K\gamma\varepsilon^{2+nA}\hat t^{2b_2} \sum_{|\sigma|=2}\int (h \partial^\sigma \Div\psi)\partial^\sigma F+C\varepsilon^{2+nA}\hat t^{2b_2} \|[\nabla^3,h]\psi\|_{L^2}\|\nabla^2 F\|_{L^2}\\
&\leq -2K\gamma\varepsilon^{2+nA} \hat t^{2b_2}\sum_{|\sigma|=2}\int (h \partial^\sigma \Div\psi)\partial^\sigma F+C \hat t^{-1-d}\cE^{\frac{1}{2}}\Phi(\cE).
\end{aligned}
\end{equation}

Multiplying \eqref{eq:F-classified-energy} by $\hat t^{2b_k}$, summing over $0\leq k\leq2$, and using \eqref{eq:div-pressure-low}--\eqref{eq:div-pressure-top-rem}, we arrive at, for a.e. $t\in(0,T)$,
\begin{equation}\label{F1}
\begin{aligned}
&\frac{\dd E^F}{\dd t}+(2+2\chi+2\theta)\hat t^{-1}E^F+\cD^F- \frac{\cD}{200}-2\chi\sum_{0\leq k\leq2}\hat t^{2b_k-1}
\sum_{|\sigma|=k}\int\partial^\sigma G\,\partial^\sigma F\\
&\leq  -2K\gamma\varepsilon^{2+nA}\hat t^{2b_2}\sum_{|\sigma|=2}\int (h \partial^\sigma\Div\psi)\partial^\sigma F  +C \hat t^{-1-d}\big(\cE^{\frac{1}{2}}\Phi(\cE)+\varepsilon^\frac{1}{4}\big).
\end{aligned}
\end{equation}

\textbf{3. Estimates for $G$.} We repeat the argument used to derive \eqref{eq:div-pressure-low}--\eqref{eq:div-pressure-top-rem} with $F$ replaced by $G$, use $\ol R_G$ in place of $\ol R_F$, and omit
the viscous and $\mathfrak L^F$ terms. Multiplying \eqref{eq:G-classified-energy} by $\hat t^{2b_k}$ and summing over $0\leq k\leq2$, we find that, for a.e. $t\in(0,T)$,
\begin{equation}\label{G1}
\begin{aligned}
&\frac{\dd E^G}{\dd t} +(2-2\chi+2\theta)\hat t^{-1}E^G-\frac{\cD}{200}+2\chi\sum_{0\leq k\leq2}\hat t^{2b_k-1}\sum_{|\sigma|=k}\int\partial^\sigma G\,\partial^\sigma F \\
&\leq -2K\gamma\varepsilon^{2+nA}\hat t^{2b_2}\sum_{|\sigma|=2}\int (h \partial^\sigma\Div\psi)\partial^\sigma G+C \hat t^{-1-d}\big(\cE^{\frac{1}{2}}\Phi(\cE)+\varepsilon^\frac{1}{4}\big).
\end{aligned}
\end{equation}

Since $\chi\geq0$ by \eqref{eq:2.4} and $\theta=(\chi-1)_+$, we have
\begin{equation*}
2+2\chi+2\theta\geq2-2\chi+2\theta=2(1-\chi)_+\geq0.
\end{equation*}
Adding \eqref{F1} and \eqref{G1} cancels the cross terms and proves the desired estimate. 
\end{proof}

\subsubsection{Estimates for $(\varrho,\psi)$}\label{subsubsec:psi}

We first derive the weighted $L^\infty$-estimate of $\varrho$ and the lower-order estimate of $\psi$.

\begin{lemma}\label{lem:density-upper2}
For a.e. $t\in (0,T)$,
\begin{equation*}
\frac{\dd E^\varrho}{\dd t}  \leq C \hat t^{-1-d}\ \cE^{\frac{1}{2}}\Phi(\cE),\qquad
\frac{\dd E^\psi}{\dd t}  \leq C\varepsilon^\frac{1}{4}\hat t^{-1}\cE+C \hat t^{-1-d}\big(\cE^{\frac{1}{2}}\Phi(\cE)+\varepsilon^\frac{1}{4}\big).
\end{equation*}
\end{lemma}
\begin{proof}
By the characteristic formula for $\eqref{eq:2.3}_1$ and Proposition \ref{ass:bg}, for a.e. $t\in (0,T)$,
\begin{equation}\label{dt-rho}
\frac{\dd}{\dd t}\|\varrho\|_{L^\infty}+n\hat t^{-1}\|\varrho\|_{L^\infty}\leq C\big(\hat t^{-2}+\|\nabla w\|_{L^\infty}\big)\|\varrho\|_{L^\infty}.
\end{equation}
Multiplying \eqref{dt-rho} by $2\varepsilon^{\frac14}\hat t^{2n} \|\varrho\|_{L^\infty}$ and using Lemma \ref{lem:pointwise-decay2} and \eqref{relat} give the first estimate.
 
Next, test $\eqref{system:w-psi}_2$ against $2|\psi|^4\psi(\|\psi\|_{L^6}^6+\iota)^{-\frac{2}{3}}$ with $\iota>0$ and integrate over $\R^n$. Then, letting $\iota\to 0$, we obtain from Lemma \ref{lem:burgers-damping} that, for a.e. $t\in(0,T)$,
\begin{equation}\label{est-psi0}
\begin{aligned}
\frac{\dd}{\dd t}\|\psi\|_{L^6}^2 +\Big(2-\frac n3\Big)\hat t^{-1}\|\psi\|_{L^6}^2&\leq C\big(\hat t^{-2}+\|\nabla w\|_{L^\infty}\big) \|\psi\|_{L^6}^2+C\|\nabla^2 w\|_{L^6}\|\psi\|_{L^6}\\
&\quad +C\big(\|N_\psi+w\cdot\nabla\psi\|_{L^6}+\|\ol R_\psi\|_{L^6}\big) \|\psi\|_{L^6}:=\mathcal{R}_\psi.
\end{aligned}
\end{equation}
It follows from \eqref{relat}, \eqref{inform}, the fact that $-\frac{6}{9-n}(b_2-c)\leq -1$, Lemmas \ref{lem:pointwise-decay2} and \ref{lem:source-remainders}--\ref{lem:linear}, and the Young inequality that
\begin{equation*}
\begin{aligned}
\varepsilon^\frac12\hat t^{2c} \|\mathcal{R}_\psi\|_{L^6} &\leq C\hat t^{-c-\frac{n+6}{2(9-n)(b_2-c)}}\cE^\frac{3}{2}+C\big(\varepsilon^\frac14\hat t^{-\frac{6}{9-n}(b_2-c)}+\hat t^{-2}+\hat t^{-1-d}\big)\cE +C\varepsilon^\frac14\hat t^{-1-d}\cE^\frac12\\
&\leq C\varepsilon^\frac14\hat t^{-1}\cE +C\hat t^{-1-d}\big(\cE^\frac{1}{2}\Phi(\cE)+\varepsilon^\frac{1}{4}\big).
\end{aligned}
\end{equation*}

After multiplying \eqref{est-psi0} by $\varepsilon^\frac12\hat t^{2c}$, we can use the above estimate and $2-\frac n3-2c\geq0$ to conclude the second asserted inequality.
\end{proof}

Next, we establish the $h$-weighted estimate for $\psi$.
\begin{lemma}\label{lem:psi-high2}
For a.e. $t\in(0,T)$,
\begin{equation*}
\begin{aligned}
\frac{\dd\wt E^\psi}{\dd t} &\leq 2K\gamma\varepsilon^{2+nA}\hat t^{2b_2}
\sum_{|\sigma|=2}\int  h \partial^\sigma (F+G)\partial^\sigma\Div\psi+C\hat t^{-1-d}\big(\cE^\frac{1}{2}\Phi(\cE)+\varepsilon^\frac{1}{4}\big).
\end{aligned}
\end{equation*}
\end{lemma}

\begin{proof} 
Apply $2\partial^\varsigma\Div$, with $|\varsigma|=1$, to $\eqref{system:w-psi}_2$. We obtain from \eqref{tt1} in Lemma \ref{lem:burgers-damping} that
\begin{equation}\label{prep}
2\partial_t\partial^\varsigma\Div\psi+2\ol v\cdot\nabla\partial^\varsigma\Div\psi +6\hat t^{-1}\partial^\varsigma\Div\psi =-2\partial^\varsigma\Delta F+2\partial^\varsigma\Div N_\psi
+2\partial^\varsigma\Div\ol R_\psi+\mathfrak I_\varsigma,
\end{equation}
where $\mathfrak I_\varsigma$ satisfies
\begin{equation}\label{form-I}
|\mathfrak I_\varsigma|\leq C\hat t^{-2}|\ol\cK||\nabla^2\psi|+C\sum_{1\leq l\leq2}|\nabla^{l+1}\ol v||\nabla^{2-l}\psi|.
\end{equation}

Next, multiply \eqref{prep} by $h\partial^\varsigma\Div\psi$, integrate over $\R^n$, and sum over $|\varsigma|=1$. By using
\begin{equation*}
h_t+\ol v\cdot\nabla h+nA\hat t^{-1} h =-w\cdot\nabla h-A h\Div w-A \hat t^{-2} h(\mathrm{tr}\ol\cK),
\end{equation*}
we have, for a.e. $t\in(0,T)$,
\begin{equation}\label{dt-psi}
\frac{\dd}{\dd t}\|h^{\frac12}\nabla\Div\psi\|_{L^2}^2 +(6-n+nA)\hat t^{-1} \|h^{\frac12}\nabla\Div\psi\|_{L^2}^2 =\wt{\mathfrak T}+\wt{\mathfrak N}+\wt{\mathfrak R}+\wt{\mathfrak P},
\end{equation}
where
\begin{align*}
\wt{\mathfrak T}&:=-2\sum_{|\varsigma|=1}\int \big(hw\cdot\nabla\partial^\varsigma\Div\psi\big)
\partial^\varsigma\Div\psi\\
&\quad \ -\int w\cdot\nabla h|\nabla\Div\psi|^2-A\int h(\Div w)|\nabla\Div\psi|^2,\\
\wt{\mathfrak N}&:=2\sum_{|\varsigma|=1}\int h\big(\partial^\varsigma\Div N_\psi +w\cdot\nabla\partial^\varsigma\Div\psi\big) \partial^\varsigma\Div\psi,\\
\wt{\mathfrak R}&:=\sum_{|\varsigma|=1}\int h\big(2\partial^\varsigma\Div\ol R_\psi+\mathfrak I_\varsigma\big)
\partial^\varsigma\Div\psi+(1-A)\hat t^{-2} \int h(\tr\ol\cK)|\nabla\Div\psi|^2,\\
\wt{\mathfrak P}&:=-2 \int h \nabla\Delta F\cdot\nabla\Div\psi.
\end{align*}

For $\wt{\mathfrak T}$, integration by parts in the first term, Lemma \ref{lem:pointwise-decay2}, and \eqref{relat} imply
\begin{equation}\label{w1}
\varepsilon^{2+nA}\hat t^{2b_2}|\wt{\mathfrak T}|\leq C\|\nabla w\|_{L^\infty}\wt E^\psi\leq C\hat t^{-1-d}\cE^\frac{1}{2}\Phi(\cE).
\end{equation}

For the nonlinear source $\wt{\mathfrak N}$, we apply Lemma \ref{lem:source-remainders} to obtain
\begin{equation}\label{w2}
\varepsilon^{2+nA}\hat t^{2b_2}|\wt{\mathfrak N}|\leq C\varepsilon^{\frac{2+nA}{2}}\hat t^{b_2}\big\|h^\frac12\big(\nabla\Div N_\psi+w\cdot\nabla\nabla\Div\psi\big)\big\|_{L^2}(\wt E^\psi)^\frac12\leq C\hat t^{-1-d}\cE^\frac{1}{2}\Phi(\cE).
\end{equation}

For the remainder contribution $\wt{\mathfrak R}$, we use Proposition \ref{ass:bg}, Lemmas
\ref{lem:weighted-psi-second} and \ref{lem:linear}, \eqref{inform}, \eqref{form-I}, and the Young inequality to obtain
\begin{equation}\label{w3}
\begin{aligned}
\varepsilon^{2+nA}\hat t^{2b_2}|\wt{\mathfrak R}|&\leq C\varepsilon^{\frac{2+nA}{2}}\hat t^{b_2}\big\|h^\frac12\nabla\Div\ol R_\psi\big\|_{L^2}\cE^\frac12+C\hat t^{-2}\cE\\
&\quad+C\varepsilon^{\frac{2+nA}{2}}\big(\hat t^{b_2-2}\|h^\frac12\nabla^2\psi\|_{L^2}
+\hat t^{b_2+\frac n6-3}\|h^\frac12\nabla\psi\|_{L^3}\big)\cE^\frac{1}{2}\\
&\quad +C\varepsilon^{\frac{2+nA}{2}}\hat t^{-1-\theta}\|h^\frac12\psi\|_{L^\infty} \cE^\frac12\\
&\leq C\hat t^{-1-d}\big(\cE^\frac{1}{2}\Phi(\cE)+\varepsilon^\frac{1}{4}\big)+\sum_{1\leq i\leq 3}\cR_i.
\end{aligned}
\end{equation}
where $(\cR_1,\cR_2,\cR_3)$ are defined and handled by
\begin{equation}\label{w3'}
\begin{aligned}
\cR_1&:=C\varepsilon^{\frac{2+nA}{2}} \hat t^{b_2-2}\|h^\frac12\nabla^2\psi\|_{L^2}\cE^\frac{1}{2}\\
&\leq C\varepsilon^{\frac{2+nA}{2}} \hat t^{b_2-2}\mathcal{H}_h\cE^\frac{1}{2}\leq C\varepsilon^{\eta_{14}}\hat t^{q_{14}}(\cE^{p_{24}}+\cE^{p_{25}}),\\
\cR_2&:= C\varepsilon^{\frac{2+nA}{2}}\hat t^{b_2+\frac n6-3}\|h^\frac12\nabla\psi\|_{L^3} \cE^\frac{1}{2}\\
&\leq C\varepsilon^{\frac{2+nA}{2}}\hat t^{b_2+\frac n6-3}(\mathcal{H}_\ell\mathcal{H}_h)^\frac{1}{2}\cE^\frac{1}{2}\leq C\varepsilon^{\eta_{15}}\hat t^{q_{15}}(\cE^{p_{26}}+\cE^{p_{27}})\\
\cR_3 &:= C\varepsilon^{\frac{2+nA}{2}}\hat t^{-1-\theta}\|h^\frac12\psi\|_{L^\infty} \cE^\frac12\\
&\leq C\varepsilon^{\frac{2+nA}{2}} \hat t^{-1-\theta}\mathcal{H}_\ell^{1-r^*}\mathcal{H}_h^{r^*} \cE^\frac{1}{2}\leq C\varepsilon^{\eta_{16}}\hat t^{q_{16}}(\cE^{p_{28}}+\cE^{p_{29}}).
\end{aligned}
\end{equation}

To compute the powers in \eqref{w3'}, recall $\kappa=\frac{3}{4}+(\frac{n}{2}-\frac{1}{16})A>\frac{3}{4}$. Lemma \ref{lem:weighted-psi-second} shows that the $\varepsilon$-factors in the bounds of $(\mathcal{H}_\ell,\mathcal{H}_h)$ are $ \varepsilon^{-\frac{A+4}{16}}$ and $ \varepsilon^{-\frac{2+nA}{2}}$, respectively.
Thus,
\begin{equation*}
\eta_{14}=0,\qquad \eta_{15}=\frac{\kappa}{2}>0,\qquad \eta_{16}=(1-r^*)\kappa>0.
\end{equation*}

For the time exponents $q_i$ ($14\leq i\leq 16$), using $b_2-c\leq2-\frac{n}{3}$ and the expression for $q_4$ in the Step 4 of the proof of Lemma \ref{cor:pressure-decay2}, we obtain
\begin{align*}
q_{14}&=-2,\qquad q_{15} =-3+\frac n6+\frac{b_2-c}{2}-\frac{nA}{4} \leq -2-\frac{nA}{4},\\
q_{16}&=-1-\theta-(1-r^*)\Big(\frac{nA}{2}+c\Big)-r^*b_2 =-1-\theta+q_4 .
\end{align*}
Since $d\leq\frac{1}{3}$, $\frac{nA}{2}>\frac{1}{2}$ and $q_4<-1-d$, all three exponents
are strictly less than $-1-d$. 

Finally, Lemma \ref{lem:weighted-psi-second} gives the following pairs of energy powers:
\begin{equation*}
\begin{aligned}
(p_{24},p_{25}) &=(1,2+\frac{A}{4}),\qquad
(p_{26},p_{27}) =(1+\frac{A}{8},\frac{3}{2}+\frac{A}{4}),\\
(p_{28},p_{29}) &=(1+(1-r^*)\frac{A}{4},1+r^*+\frac{A}{4}).
\end{aligned}
\end{equation*}
Since $A>0$ and $0<r^*\leq\frac{1}{2}$, these six powers belong to $[\frac{1}{2},\frac{5+A}{2}]$. 

Hence, based on the above calculations, we obtain from \eqref{w3}--\eqref{w3'} that
\begin{equation}\label{w3''}
\varepsilon^{2+nA}\hat t^{2b_2}|\wt{\mathfrak R}|\leq C\hat t^{-1-d}\big(\cE^\frac{1}{2}\Phi(\cE)+\varepsilon^\frac{1}{4}\big)+C\sum_{24\leq j\leq 29}\hat t^{-1-d} \cE^{p_j}\leq C\hat t^{-1-d}\big(\cE^\frac{1}{2}\Phi(\cE)+\varepsilon^\frac{1}{4}\big).
\end{equation}

It remains to handle the pressure contribution $\wt{\mathfrak P}$.  Since $G=F+(2\alpha+\beta) \nu\varepsilon^2\Div\psi$, $h>0$, and $2\alpha+\beta>0$, it follows that
\begin{align*}
\wt{\mathfrak P} &=2\sum_{|\sigma|=2}\int h\partial^\sigma F\,\partial^\sigma\Div\psi +2A\int h  \psi\cdot \nabla^2 F \cdot\nabla\Div\psi\\
&=\sum_{|\sigma|=2}\int h\partial^\sigma(F+G)\,\partial^\sigma\Div\psi- \underline{(2\alpha+\beta)\nu\varepsilon^2\sum_{|\sigma|=2}\int h |\partial^\sigma\Div\psi|^2}_{\,\geq 0}\\
&\quad+2A \int h  \psi\cdot \nabla^2 F \cdot\nabla\Div\psi\\
&\leq\sum_{|\sigma|=2}\int h\partial^\sigma(F+G)\, \partial^\sigma\Div\psi+2A \int h  \psi\cdot \nabla^2 F \cdot\nabla\Div\psi.
\end{align*}
Consequently, Lemma \ref{lem:weighted-psi-second} yields
\begin{equation}\label{w4}
\begin{aligned}
\varepsilon^{2+nA}\hat t^{2b_2}\wt{\mathfrak P}&\leq \varepsilon^{2+nA}\hat t^{2b_2} \sum_{|\sigma|=2} \int h\partial^\sigma(F+G)\,\partial^\sigma\Div\psi\\
&\quad+C\varepsilon^{2+nA}\hat t^{b_2}\|h^\frac12\psi\|_{L^\infty} \|h^\frac12\nabla\Div\psi\|_{L^2} \cE^\frac12\\
&\leq \varepsilon^{2+nA}\hat t^{2b_2}\sum_{|\sigma|=2}\int h\partial^\sigma(F+G)\,\partial^\sigma\Div\psi +C\underline{\varepsilon^{2+nA}\hat t^{b_2}\mathcal{H}_\ell^{1-r^*}\mathcal{H}_h^{1+r^*}} \cE^\frac12.
\end{aligned}
\end{equation}
Notice that the underlined term on the right-hand side of \eqref{w4} can be treated in the same way as $\cC_1$ in Step 3 of Lemma \ref{cor:pressure-decay2}. Hence, by using the notations $(\eta_4,q_4,p_6,p_7)$ in that step and the properties
\begin{equation*}
\eta_4>0,\qquad q_4<-1-d,\qquad p_6,\ p_7\in \Big[\frac{1}{2},\frac{5+A}{2}\Big],    
\end{equation*}
we have
\begin{equation*}
C \varepsilon^{2+nA}\hat t^{b_2}\mathcal{H}_\ell^{1-r^*}\mathcal{H}_h^{1+r^*} \cE^\frac12\leq C\varepsilon^{\eta_4}\hat t^{q_4}\big(\cE^{p_6+\frac{1}{2}}+\cE^{p_7+\frac{1}{2}}\big)\leq C\hat t^{-1-d}\cE^\frac{1}{2}\Phi(\cE).
\end{equation*}
Combining \eqref{w4} with the above implies
\begin{equation}\label{w4''}
\varepsilon^{2+nA}\hat t^{2b_2}\wt{\mathfrak P} \leq \varepsilon^{2+nA}\hat t^{2b_2}\sum_{|\sigma|=2}\int h\partial^\sigma(F+G)\,\partial^\sigma\Div\psi +C\hat t^{-1-d}\cE^\frac{1}{2}\Phi(\cE).
\end{equation}

Finally, multiply \eqref{dt-psi} by $2K\gamma\varepsilon^{2+nA}\hat t^{2b_2}$. It follows from \eqref{w1}--\eqref{w2}, \eqref{w3''}, \eqref{w4''}, and $6-n+nA-2b_2=nA+2\theta>0$ that the desired estimate holds.
\end{proof}

\subsubsection{Closing the energy inequality}\label{subsubsec:close}

We can now complete the proof of Proposition \ref{prop:energy-ode}.

\begin{proof}[Proof of Proposition \ref{prop:energy-ode}]
Adding the estimates in Lemmas \ref{lem:lower-order2}--\ref{lem:psi-high2}, we observe that the highest-order pressure terms in Lemmas \ref{lem:effective-div2} and \ref{lem:psi-high2} cancel exactly:
\begin{equation*}
\begin{aligned}
&-2K\gamma\varepsilon^{2+nA}\hat t^{6-n-2\theta}\sum_{|\sigma|=2}\int (h\partial^\sigma\Div\psi) \partial^\sigma (F+G)\\
&\quad+2K\gamma\varepsilon^{2+nA}\hat t^{6-n-2\theta}\sum_{|\sigma|=2}\int  h \partial^\sigma (F+G)\partial^\sigma\Div\psi=0.
\end{aligned}
\end{equation*}
Since $\mathcal D=\mathcal D^\Omega+\mathcal D^F$, the net dissipation is
\begin{equation*}
\mathcal D^\Omega+\mathcal D^F-\frac{\mathcal D}{200}-\frac{\mathcal D}{100}
=\frac{197}{200}\mathcal D\geq\frac12\mathcal D.
\end{equation*}
Moreover, the estimates for $(E^w,E^\psi)$ contribute $C\varepsilon^{\frac{1}{4}}\hat t^{-1}\mathcal E$, and all the other terms are bounded by $C\hat t^{-1-d}(\sqrt{\mathcal E}\Phi(\cE) +\varepsilon^{\frac{1}{4}})$. Hence, we obtain \eqref{energy-ode}.
\end{proof}

\subsection{Global a priori estimates}\label{subsec:solve-ODE}
We now use \eqref{energy-ode} to obtain the global time-weighted energy and the time integral of the dissipation. 

\begin{proposition} \label{prop:energy-decay}
There exist positive constants $\varepsilon_0$ and $C$, depending only on $n$, $\alpha$, $\beta$, $K$, $\gamma$, $\mathfrak{M}_0$, and $C_*$, and independent of $\nu\in(0,1]$ and $T>0$, such that, if $0<\varepsilon\leq\varepsilon_0$, then
\begin{equation}\label{eq:closed-decay}
\sup_{0\leq t\leq T} \big(\hat t^{-C\varepsilon^{\frac14}} \cE(t)\big)+\int_0^T \hat t^{-C\varepsilon^{\frac14}} \cD(t)\,\dd t\leq C.
\end{equation}
\end{proposition}

\begin{proof}
We divide the proof into two steps.

\smallskip
\textbf{1. Initial value of the total energy.} Using the same argument as in Step 1 of the proof of Proposition \ref{prop-goal} in Appendix \ref{AppendixB} and $\|\varrho_{0}\|_{L^1}\leq \mathfrak{M}_0$, we have
\begin{equation}\label{density-wuqiong}
\|\varrho_{0}\|_{L^\infty}\leq C\|\varrho_0\|_{L^1}e^{C\|\psi_0\|_{L^6}}\leq C\mathfrak{M}_0e^{C\mathfrak{M}_0}\leq C.
\end{equation}
Since $A>0$ and $0<\varepsilon,\nu\leq1$, we obtain from the definitions of the energy components, \eqref{density-wuqiong}, $w_0=0$, and the initial-data assumption \eqref{MM} that
\begin{equation}\label{inini}
\cE(0)\leq C\varepsilon^{\frac14}\big(\|\varrho_0\|_{L^\infty}^2+\|\psi_0\|_{L^6}^2 +\|h_0^{\frac12}\nabla^2\psi_0\|_{L^2}^2+\nu^2\|\nabla\psi_0\|_{H^2}^2\big)\leq C\varepsilon^{\frac14}.
\end{equation}

\smallskip
\textbf{2. Close the energy estimates.} Fix $C_1$ at least as large as the coefficient of $\varepsilon^{\frac{1}{4}}\hat t^{-1}\mathcal E$ in \eqref{energy-ode}. Choose $\varepsilon_0\le1$ so that
\begin{equation*}
\Big(2+\frac{A}{2}\Big)C_1\varepsilon_0^{\frac{1}{4}}\leq \frac{d}{2}.
\end{equation*}
Multiplying \eqref{energy-ode} by $\hat t^{-C_1\varepsilon^{\frac{1}{4}}}$ absorbs the critical linear term $\varepsilon^{\frac{1}{4}}\hat t^{-1}\mathcal E$. On any interval starting at zero on which $\hat t^{-C_1\varepsilon^{\frac{1}{4}}}\mathcal E(t)\le1$, we have
\begin{equation*}
\hat t^{-C_1\varepsilon^{\frac{1}{4}}}\mathcal E^{3+\frac{A}{2}}
\leq \hat t^{(2+\frac{A}{2})C_1\varepsilon^{\frac{1}{4}}}\big(\hat t^{-C_1\varepsilon^{\frac{1}{4}}}\mathcal E\big).
\end{equation*}
Define $\wt \cE:=\hat t^{-C_1\varepsilon^{\frac{1}{4}}}\mathcal E$ and $\wt \cD:=\hat t^{-C_1\varepsilon^{\frac{1}{4}}}\mathcal D$. It follows that, for $\varepsilon\in (0,\varepsilon_0]$,
\begin{equation}\label{this}
\begin{aligned}
\frac{\mathrm{d}}{\mathrm{d}t}\wt \cE+\frac12\wt \cD \leq C\hat t^{-1-\frac{d}{2}}\wt \cE +C\varepsilon^{\frac{1}{4}}\hat t^{-1-d}.
\end{aligned}
\end{equation}
The two time weights on the right are integrable on $(0,\infty)$. The Gr\"onwall inequality therefore bounds the weighted energy by $C(\mathcal E(0)+\varepsilon^{\frac{1}{4}})$, with $C$ independent of $(T,\nu,\varepsilon)$. The initial estimate \eqref{inini} allows us to decrease $\varepsilon_0$, depending also on $C$, so that $C(\mathcal E(0)+\varepsilon^{\frac{1}{4}})\leq \frac{1}{2}$ for $\varepsilon\in (0,\varepsilon_0]$. By continuity, the bound $\wt\cE(t)\leq 1$ holds throughout $[0,T]$. Integrating \eqref{this} over $[0,T]$ and applying the bound $\wt\cE(t)\leq C(\cE(0)+\varepsilon^{\frac{1}{4}})$ to its right-hand side, we obtain
\begin{equation*}
\sup_{0\leq t\leq T}\wt \cE(t)+\int_0^T \wt \cD(t)\,\mathrm{d}t\leq C\big(\mathcal E(0)+\varepsilon^{\frac{1}{4}}\big).
\end{equation*}
This gives \eqref{eq:closed-decay} and completes the proof.
\end{proof}

\section{Global Well-Posedness of M-D Regular Solutions with Far-Field Vacuum}\label{sec:theorem2.1}

The uniform estimates established in \S\ref{sec:uniform} provide the basis for the global well-posedness statements in Theorems \ref{thm:2.1}--\ref{thm:2.2}.

\begin{proof}[Proof of Theorem \ref{thm:2.1}]
We divide the proof into two steps.

\smallskip
\textbf{1. Global continuation.}
Since \eqref{eq:2.4} implies \eqref{al-be} and $w_0=0$, Theorem \ref{thm:local-regular} provides a unique regular solution on a nontrivial time interval. Let $T_m>0$ be its maximal existence time. Choose $\varepsilon_0$ as in Proposition \ref{prop:energy-decay}. Then for each $T<T_m$, \eqref{eq:closed-decay} holds on $[0,T]$ with the constant $C$ independent of $(T,\nu)$. Hence, letting $T\to T_m$, we obtain
\begin{equation}\label{eq:E-max-proof}
\sup_{0\leq t<T_m}\big(\hat t^{-C\varepsilon^{\frac14}}\cE(t)\big)\leq C.
\end{equation}

Suppose that $T_m<\infty$. Since $\hat t$ is bounded above and below on $[0,T_m)$, mass conservation $\|\varrho(t)\|_{L^1}=\|\varrho_0\|_{L^1}$ and \eqref{eq:E-max-proof} imply that, for any $t\in [0,T_m)$,
\begin{equation}\label{eq:endpoint-uniform-bound}
\|\varrho(t)\|_{L^1}+\|(w,\psi)(t)\|_{L^6}+\|(\nabla w,\nabla\psi)(t)\|_{H^2}\leq C_{\varepsilon,\nu,T_m},
\end{equation}
where $C_{\varepsilon,\nu,T_m}>1$ depends only on $(C,\varepsilon,\nu,T_m)$ and is finite for each fixed $(\varepsilon,\nu,T_m)$.

Now, fix any $\tau\in(0,T_m)$. The data $(\varrho,w,\psi)(\tau)$ have positive density, satisfy $\psi(\tau)=\nabla\log\varrho(\tau)$ and meet \eqref{ass-loc2} with a common constant by \eqref{eq:endpoint-uniform-bound}. Write $\overline v_\tau(s,y)=\overline v(s+\tau,y)$ and decompose it with respect to $s$. Then we have
\begin{equation*}
\nabla\overline v_\tau(s,y)=\hat s^{-1}\mathbb{I}_n+\hat s^{-2}\ol\cK_\tau(s,y),\qquad \ol\cK_\tau(s,y):=\Big(\frac{\hat s}{\hat s+\tau}\Big)^2\overline{\mathcal K}(s+\tau)-\frac{\tau \hat s}{\hat s+\tau}\mathbb I_n,
\end{equation*}
where $\hat s=1+s$. Notice that $\ol\cK_\tau$ is bounded uniformly in $\tau$, and the derivative bounds in Proposition \ref{ass:bg} also hold with $\hat s$. Along a characteristic line of the Burgers equation, if $\lambda_0$ is an eigenvalue of $\nabla v_0$, then the corresponding eigenvalue of $\nabla\overline v(\tau)$ is $\lambda_\tau:=\frac{\lambda_0}{1+\tau\lambda_0}$. Since $|\lambda_0|\leq\|\nabla v_0\|_{L^\infty}$, $\mathrm{dist}(\lambda_0,\mathbb R^-)\ge\kappa$, and $0\leq\tau\leq T_m$, compactness implies that $\mathrm{dist}(\lambda_\tau,\mathbb R^-)\ge\kappa$. When $y=0$, we can obtain from the Burgers equation that
\begin{equation*}
|\overline v_\tau(0)|\leq |v_0(0)|\exp\Big(\int_0^{T_m}\|\nabla\overline v\|_{L^\infty}\,\mathrm{d}t\Big).
\end{equation*}
Thus, all parameters in Theorem \ref{thm:local-regular} are bounded by constants independent of $\tau$. By Theorem \ref{thm:local-regular}, we can find a $T_0>0$ independent of $\tau$ and show that the problem $\eqref{eq:2.3}_1$--$\eqref{eq:2.3}_3$ with the initial data $(\varrho,w,\psi)(\tau)$ admits a unique regular solution $(\varrho^\sharp,w^\sharp,\psi^\sharp)$ on $[\tau,\tau+T_0]\times \R^n$.

Consequently, choose $\tau<T_m$ sufficiently close to $T_m$ so that $T_m-\tau<T_0$. Then solutions $(\varrho^\sharp,w^\sharp,\psi^\sharp)$ and $(\varrho,w,\psi)$ solve the same equations with the same initial data at $t=\tau$. Moreover, for every $\tau'\in(\tau,T_m)$, both solutions are defined on $[\tau,\tau']\times\R^n$ and belong to the solution class given in Theorem \ref{thm:local-regular}. Hence, by the uniqueness, we have $(\varrho^\sharp,w^\sharp,\psi^\sharp)=(\varrho,w,\psi)$ on $[\tau,\tau']\times \R^n$. Since $\tau'<T_m$ is arbitrary, $(\varrho^\sharp,w^\sharp,\psi^\sharp)$ extends $(\varrho,w,\psi)$ to $[0,\tau+T_0] \times \R^n$. However, $\tau+T_0>T_m$, which contradicts the maximality of $T_m$. Therefore, $T_m=\infty$.

Finally, the uniform estimate \eqref{eq:E-max-proof} holds for all $t\geq 0$ and the uniqueness follows from the corresponding local uniqueness assertion.

\smallskip
\textbf{2. Decay estimates \eqref{eq:2.6}.}
It follows from the definitions of $( E^\varrho, E^\psi, E^w)$ and \eqref{eq:E-max-proof} that
\begin{equation*}
\begin{aligned}
\varepsilon^{\frac18}\|\varrho(t)\|_{L^\infty}&\leq\hat t^{-n}\cE^{\frac12}\leq C\hat t^{-n+C\varepsilon^{\frac14}},\\
\|w(t)\|_{L^6}+\varepsilon^{\frac14}\|\psi(t)\|_{L^6}&\leq C\hat t^{-c}\cE^{\frac12}\leq C\hat t^{-c+C\varepsilon^{\frac14}}.
\end{aligned}
\end{equation*}
Moreover, by the definition of $c$,
\begin{equation*}
-c=-1+\frac n6+\big(\theta+\frac{n-3}{6}\big)_+.
\end{equation*}
This proves $\eqref{eq:2.6}_1$--$\eqref{eq:2.6}_2$.

Next, for $\eqref{eq:2.6}_3$, it follows from Lemma \ref{lem:weighted-psi-second} that 
\begin{equation*}
\varepsilon^{\frac{2+nA}{2}}\|h^{\frac{1}{2}}\nabla^2\psi\|_{L^2}
\leq C\hat t^{-b_2}\cE^{\frac12}+C\varepsilon^{\frac{4+(8n-1)A}{16}}\hat t^{-\frac{nA}{2}-3c}\cE^{\frac A4+\frac32}.
\end{equation*}
Since $-\frac{nA}{2}-3c<-b_2=\frac n2-3+\theta$ and $0<\varepsilon\le1$, the weighted energy bound \eqref{eq:closed-decay} yields
\begin{equation*}
\varepsilon^{\frac{2+nA}{2}}\|h^{\frac{1}{2}}\nabla^2\psi\|_{L^2}
\leq C\hat t^{\frac{n}{2}-3+\theta+C\varepsilon^{\frac{1}{4}}}.
\end{equation*}

Similarly, $\eqref{eq:2.6}_4$ follows from Lemma \ref{lem:pointwise-decay2} and \eqref{eq:E-max-proof}:
\begin{equation*}
\|\nabla^kw(t)\|_{L^2}+\nu\varepsilon^2\|\nabla^k\psi(t)\|_{L^2}\leq C\hat t^{\frac n2-k+\theta}\cE^{\frac12}\leq C\hat t^{\frac n2-k+\theta+C\varepsilon^{\frac14}} \quad\text{for $k=1,2,3$}.
\end{equation*}

Finally, the characteristic formula for the continuity equation $\eqref{eq:2.3}_1$ gives the mass conservation $\|\varrho(t)\|_{L^1}=\|\varrho_0\|_{L^1}$ for all $t\geq0$. This completes the proof of Theorem \ref{thm:2.1}.
\end{proof}

Next, we give the proof for Theorem \ref{thm:2.2}.
\begin{proof}[Proof of Theorem \ref{thm:2.2}]

We divide the proof into five steps.

\smallskip
\textbf{1. Normalization of the initial data.}
The definition \eqref{def-e} and $0<\rho_0\in L^1$ imply $\mathfrak e>0$: otherwise, $\nabla_x\log\rho_0=0$ almost everywhere, so $\rho_0$ would be a positive constant, which cannot belong to $L^1(\R^n)$. After reducing $\delta_0$ if necessary, we may assume $\mathfrak e\leq1$. Define
\begin{equation}\label{eq:reverse-scaling-data-proof}
\varrho_0^{\mathfrak e}(y):=\mathfrak e^{-n}\rho_0(\mathfrak e^{-1}y),\qquad
v_0^{\mathfrak e}(y):=\mathfrak e\,u_0(\mathfrak e^{-1}y),\qquad
\psi_0^{\mathfrak e}:=\nabla\log\varrho_0^{\mathfrak e}.
\end{equation}
Under the change of variables $x=\mathfrak e^{-1}y$, we have
\begin{equation*}
\begin{aligned}
\|\psi_0^{\mathfrak e}\|_{L^6}
&=\mathfrak e^{-1+\frac n6}\|\nabla_x\log\rho_0\|_{L^6},\\
\|\nabla^{j-1}\psi_0^{\mathfrak e}\|_{L^2}
&=\mathfrak e^{-j+\frac n2}\|\nabla_x^j\log\rho_0\|_{L^2},
\qquad 2\leq j\leq4,\\
\big\|(\varrho_0^{\mathfrak e})^{\frac{\gamma-1}{2}}\nabla^2\psi_0^{\mathfrak e}\big\|_{L^2}
&=\mathfrak e^{-\frac{n(\gamma-2)+6}{2}}
\big\|\rho_0^{\frac{\gamma-1}{2}}\nabla_x^3\log\rho_0\big\|_{L^2},\\
\|\nabla^jv_0^{\mathfrak e}\|_{L^2}
&=\mathfrak e^{1-j+\frac n2}\|\nabla_x^ju_0\|_{L^2},
\qquad 2\leq j\leq4.
\end{aligned}
\end{equation*}
Consequently, every summand in \eqref{def-e} acquires the common factor $\mathfrak e^{-1}$, and hence
\begin{equation}\label{eq:normalized-equals-one-proof}
\begin{aligned}
&\|\psi_0^{\mathfrak e}\|_{L^6}^{\frac{6}{6-n}}
+\big\|(\varrho_0^{\mathfrak e})^{\frac{\gamma-1}{2}}\nabla^2\psi_0^{\mathfrak e}\big\|_{L^2}^{\frac{2}{n(\gamma-2)+6}}\\
&\qquad +\sum_{3\leq j\leq4}\|\nabla^jv_0^{\mathfrak e}\|_{L^2}^{\frac{2}{2j-2-n}}
+\sum_{2\leq j\leq4}\nu^{\frac{2}{2j-n}}
\|\nabla^{j-1}\psi_0^{\mathfrak e}\|_{L^2}^{\frac{2}{2j-n}}=1.
\end{aligned}
\end{equation}
In particular,
\begin{equation}\label{eq:scaled-density-bounds-proof}
\|\psi_0^{\mathfrak e}\|_{L^6}
+\big\|(\varrho_0^{\mathfrak e})^{\frac{\gamma-1}{2}}\nabla^2\psi_0^{\mathfrak e}\big\|_{L^2}
+\nu\|\nabla\psi_0^{\mathfrak e}\|_{H^2}\leq C.
\end{equation}
Moreover,
\begin{equation*}
\begin{aligned}
&\|\varrho_0^{\mathfrak e}\|_{L^1}=\|\rho_0\|_{L^1},\qquad
\|\nabla v_0^{\mathfrak e}\|_{L^\infty}=\|\nabla_xu_0\|_{L^\infty},\\
&\mathrm{dist}\big(\mathrm{Sp}(\nabla v_0^{\mathfrak e}(y)),\R^-\big)
=\mathrm{dist}\big(\mathrm{Sp}(\nabla_xu_0(\mathfrak e^{-1}y)),\R^-\big)\geq\kappa.
\end{aligned}
\end{equation*}
The remaining lower-order velocity norm satisfies
\begin{equation*}
\|\nabla^2v_0^{\mathfrak e}\|_{L^2}
=\mathfrak e^{\frac n2-1}\|\nabla_x^2u_0\|_{L^2}.
\end{equation*}
This norm is controlled by \eqref{M*} when $n=2$ and by the additional condition in \eqref{xiaoxing} when $n=3$. Together with \eqref{eq:normalized-equals-one-proof}, this implies
\begin{equation}\label{eq:scaled-profile-bounds-proof}
\|\varrho_0^{\mathfrak e}\|_{L^1}+\|\nabla v_0^{\mathfrak e}\|_{L^\infty}
+\|\nabla^2v_0^{\mathfrak e}\|_{H^2}+\kappa^{-1}\leq C_{M_{\rm in}},
\end{equation}
for some constant $C_{M_{\rm in}}>0$, depending only on $(C,M_{\rm in})$.

\smallskip
\textbf{2. Application of the scaled theorem.}
Let $\ol v^{\mathfrak e}$ be the Burgers solution with initial data $v_0^{\mathfrak e}$. We claim that, when $N=3$, the constant $C_*$ in Proposition \ref{ass:bg} can be uniformly controlled by $C_{M_{\rm in}}$ in \eqref{eq:scaled-profile-bounds-proof}. Indeed, set $\mathbb{G}=(\mathbb I_n+t\nabla_a v_0^{\mathfrak e}(a))^{-1}$ along the characteristic $Y(t;a)=a+tv_0^{\mathfrak e}(a)$. Since $\|\nabla_a v_0^{\mathfrak e}\|_{L^\infty}+\kappa^{-1}\leq C_{M_{\rm in}}$ by \eqref{eq:scaled-profile-bounds-proof}, we have $|\mathbb{G}|\leq C_{M_{\rm in}}\hat t^{-1}$. In addition, it follows from $\nabla\overline v^{\mathfrak e}=\nabla_a v_0^{\mathfrak e}(a)\mathbb{G}$ that
\begin{equation*}
\nabla\overline v^{\mathfrak e}=\hat t^{-1}\mathbb{I}_n+\hat t^{-2}\ol\cK^{\mathfrak e},\qquad \ol\cK^{\mathfrak e}:= \hat t(\nabla_a v_0^{\mathfrak e}(a)-\mathbb I_n)\mathbb{G}.
\end{equation*}
Hence, remainder $\ol\cK^{\mathfrak e}$ is uniformly bounded by $C_{M_{\rm in}}$.

For the higher derivatives, write $\mathfrak{D}_j=|\nabla_a^j v_0^{\mathfrak e}(a)|$. We then obtain from the chain rules that, for $j=2,3,4$,
\begin{equation*}
\hat t^{j+1}|\nabla^j\overline v^{\mathfrak e}(t,y)|
\leq C_{M_{\rm in}}\times 
\begin{cases}
\mathfrak{D}_2,&j=2,\\
\mathfrak{D}_3+\mathfrak{D}_2^2,&j=3,\\
\mathfrak{D}_4+\mathfrak{D}_2\mathfrak{D}_3+\mathfrak{D}_2^3,&j=4 .
\end{cases}
\end{equation*}
By \eqref{eq:scaled-profile-bounds-proof} and Lemma \ref{lem:sobolev-appendix}, $\mathfrak{D}_2$ and $(\mathfrak{D}_2,\mathfrak{D}_3,\mathfrak{D}_4)$ are uniformly bounded by $C_{M_{\rm in}}$ in $L^\infty$ and $L^2$, respectively. Moreover, $|\det(\nabla_a Y)|=|(\det \mathbb{G})^{-1}|\leq C_{M_{\rm in}}\hat t^n$. Thus, changing the variables gives all the weighted bounds in Proposition \ref{ass:bg} with $C_*\leq C_{M_{\rm in}}$. 

Therefore, it follows from \eqref{eq:scaled-density-bounds-proof}--\eqref{eq:scaled-profile-bounds-proof} and Proposition \ref{ass:bg} with $N=3$ that the parameters $(\mathfrak M_0,C_*)$ in Theorem \ref{thm:2.1} are all bounded by $C_{M_{\rm in}}$. Thus, we can choose $\delta_0>0$, depending only on $(\alpha,\beta,\gamma,K,n,M_{\rm in})$, so that Theorem \ref{thm:2.1} applies with $\varepsilon=\mathfrak e$, which yields a unique global regular solution $(\varrho^{\mathfrak e},w^{\mathfrak e},\psi^{\mathfrak e})$ of system \eqref{eq:2.3}.

\smallskip
\textbf{3. Scaling back to the original variables.}
Set
\begin{equation*}
v^{\mathfrak e}:=\ol v^{\mathfrak e}+w^{\mathfrak e},\quad
\rho(t,x):=\mathfrak e^n\varrho^{\mathfrak e}(t,\mathfrak e x),\quad
u(t,x):=\mathfrak e^{-1}v^{\mathfrak e}(t,\mathfrak e x),\quad \ol u(t,x):=\mathfrak e^{-1}\ol v^{\mathfrak e}(t,\mathfrak e x).
\end{equation*}
Adding the Burgers equation for $\ol v^{\mathfrak e}$ to \eqref{eq:2.3}, we show that $(\varrho^{\mathfrak e},v^{\mathfrak e},\psi^{\mathfrak e})$ solves \eqref{eq:1.12} with $\varepsilon=\mathfrak e$. Then it follows from the inverse transformation of \eqref{eq:1.9} that $(\rho,u)$ solves \eqref{eq:1.1} with  \eqref{eq:1.4}--\eqref{eq:1.3}. Since $w^{\mathfrak e}(0)=0$, the initial condition \eqref{inin} follows from \eqref{eq:reverse-scaling-data-proof}.

\smallskip
\textbf{4. Regularity, mass conservation, and decay.} It follows from Theorem \ref{thm:2.1} that 
\begin{equation*}
\rho>0,\qquad \|\rho(t)\|_{L^1}=\|\varrho^{\mathfrak e}(t)\|_{L^1}
=\|\varrho_0^{\mathfrak e}\|_{L^1}=\|\rho_0\|_{L^1}.
\end{equation*}
Due to Definition \ref{def:2.1} and the scaling identities
\begin{equation*}
\begin{aligned}
\mathfrak e^{\frac18-n}\|\rho(t)\|_{L^\infty}
&=\mathfrak e^{\frac18}\|\varrho^{\mathfrak e}(t)\|_{L^\infty},\\
\mathfrak e^{1+\frac n6}\|(u-\ol u)(t)\|_{L^6}
&=\|w^{\mathfrak e}(t)\|_{L^6},\\
\mathfrak e^{\frac n6-\frac34}\|\nabla_x\log\rho(t)\|_{L^6}
&=\mathfrak e^{\frac14}\|\psi^{\mathfrak e}(t)\|_{L^6},\\
\mathfrak e^{\frac n2-2}
\big\|\rho^{\frac{\gamma-1}{2}}\nabla_x^3\log\rho(t)\big\|_{L^2}
&=\mathfrak e^{\frac{2+n(\gamma-1)}2}
\big\|(\varrho^{\mathfrak e})^{\frac{\gamma-1}{2}}\nabla^2\psi^{\mathfrak e}(t)\big\|_{L^2},\\
\mathfrak e^{\frac n2-k+1}\|\nabla_x^k(u-\ol u)(t)\|_{L^2}
&=\|\nabla^kw^{\mathfrak e}(t)\|_{L^2},\qquad\hspace{1mm} 1\leq k\leq3,\\
\mathfrak e^{\frac n2-k+1}\nu\|\nabla_x^{k+1}\log\rho(t)\|_{L^2}
&=\nu\mathfrak e^2\|\nabla^k\psi^{\mathfrak e}(t)\|_{L^2},\quad 1\leq k\leq3,
\end{aligned}
\end{equation*}
we establish precisely the regularity required in Definition \ref{def:2.2}. Finally, applying \eqref{eq:2.6} with $\varepsilon=\mathfrak e$ and the above relations proves \eqref{eq:2.14}. 

\smallskip
\textbf{5. Uniqueness.} Let $(\rho_2,u_2)$ be another global regular solution with the same initial data $(\rho_0,u_0)$, and define $\varrho_2(t,y):=\mathfrak e^{-n}\rho_2(t,\mathfrak e^{-1}y)$, $v_2(t,y):=\mathfrak e u_2(t,\mathfrak e^{-1}y)$, $w_2:=v_2-\ol v^{\mathfrak e}$, and $\psi_2:=\nabla\log\varrho_2$. Then $(\varrho_2,w_2,\psi_2)$ is a regular solution of \eqref{eq:2.3} with $\varepsilon=\mathfrak e$ and initial data $(\varrho_0^{\mathfrak e},0,\psi_0^{\mathfrak e})$. Uniqueness in Theorem \ref{thm:2.1} therefore forces $(\varrho_2,w_2,\psi_2)=(\varrho^{\mathfrak e},w^{\mathfrak e},\psi^{\mathfrak e})$. Scaling $(\varrho_2,w_2)$ and $(\varrho^{\mathfrak e},w^{\mathfrak e})$ back to the coordinates $(t,x)$, we prove that $(\rho_2,u_2)=(\rho,u)$. 
\end{proof}

\section{Global Inviscid Limit From Navier--Stokes Equations to Euler Equations}\label{sec:theorem2.3}

In this section, we aim to prove Theorem \ref{thm:2.3}, and we denote by $C>0$ a generic constant depending only on $(n,\gamma,K,M_{\rm in})$ and denote by $C_q>0$ the constant depending on $(C,q)$, which may change from line to line.

\begin{proof}[Proof of Theorem \ref{thm:2.3}]
We divide the proof into four steps.

\smallskip
\textbf{1. Construction of viscous approximations.}
Let $A:=\gamma-1$, $\Psi_0:=\nabla_x\log\rho_0$, and let $\ol u$ solve \eqref{bg''}. By Proposition \ref{prop-goal} in Appendix \ref{AppendixB}, there are smooth profiles $\rho_0^\nu>0$, with $\Psi_0^\nu:=\nabla_x\log\rho_0^\nu$, such that, as $\nu\to0$,
\begin{equation}\label{eq:23-approx-convergence-proof}
\begin{aligned}
&\rho_0^\nu\to\rho_0\quad\text{in }L^1\cap L^\infty,\qquad \|\rho_0^\nu\|_{L^1}\leq\|\rho_0\|_{L^1},\qquad \Psi_0^\nu\to\Psi_0\quad\text{in }L^6,\\
&(\rho_0^\nu)^{\frac A2}\nabla_x^2\Psi_0^\nu\to\rho_0^{\frac A2}\nabla_x^2\Psi_0\quad\text{in }L^2,\qquad \nu\|\nabla_x\Psi_0^\nu\|_{H^2}\to0.
\end{aligned}
\end{equation}
Let $\mathfrak e^\nu$ be defined as in \eqref{def-e}. Then \eqref{eq:23-approx-convergence-proof} gives
\begin{equation}\label{eq:23-energy-limit-proof}
\mathfrak e^\nu\to\mathfrak e_\star.
\end{equation}
Let $M_{\rm in}$ be defined as in Theorem \ref{thm:2.3} such that 
\begin{equation}\label{M**}
\|\rho_0\|_{L^1}+\|\nabla_x u_0\|_{L^\infty}+\delta_{2n}\|\nabla_x^2 u_0\|_{L^2}+\kappa^{-1}\leq M_{\rm in}.
\end{equation}
Clearly, $\|\rho_0^\nu\|_{L^1}\leq\|\rho_0\|_{L^1}$ in \eqref{eq:23-approx-convergence-proof} implies that \eqref{M**} holds for $\rho_0$ replaced by $\rho_0^\nu$. Thus, for every $\nu\in (0,1]$, apply Theorem \ref{thm:2.2} with $(\alpha,\beta)=(1,0)$ and $2M_{\rm in}$. Then we can find a $\delta_{\rm ns}>0$, depending only on $(n,\gamma,K,M_{\rm in})$, such that, if 
\begin{equation}\label{6363}
\mathfrak{e}^\nu\leq \delta_{\rm ns}\quad \text{if $n=2$};\qquad \mathfrak{e}^\nu\leq \delta_{\rm ns} \ \ \text{and} \ \ (\mathfrak{e}^\nu)^\frac{1}{2}\|\nabla_x^2u_0\|_{L^2}\leq 2 M_{\rm in} \quad \text{if $n=3$},
\end{equation}
problem \eqref{eq:1.1}--\eqref{eq:1.3} with initial data $(\rho^\nu,u^\nu)|_{t=0}=(\rho^\nu_0,u_0)$ admits a unique regular solution $(\rho^\nu,u^\nu)$, satisfying \eqref{eq:2.14} uniformly in $\nu$ and $\|\rho^\nu(t)\|_{L^1}=\|\rho_0^\nu\|_{L^1}$ for all $t\geq 0$.

Set $\Psi^\nu:=\nabla_x\log\rho^\nu$. By \eqref{chuyi} and the logarithmic derivative of $\eqref{eq:1.1}_1$, we have
\begin{equation}\label{eq:23-original-NS}
\begin{cases}
\partial_t\rho^\nu+u^\nu\cdot\nabla_x\rho^\nu+\rho^\nu\Div_xu^\nu=0,\\
\partial_tu^\nu+u^\nu\cdot\nabla_xu^\nu+K\gamma(\rho^\nu)^A\Psi^\nu+\nu Lu^\nu=\nu\Psi^\nu\cdot Q(u^\nu),\\
\partial_t\Psi^\nu+u^\nu\cdot\nabla_x\Psi^\nu+(\nabla_xu^\nu)^\top\Psi^\nu+\nabla_x\Div_xu^\nu=0,
\end{cases}
\end{equation}
where $L$ and $Q$ are defined in \eqref{LQ}.

\textbf{2. Choice of the threshold $\delta_0$ in Theorem \ref{thm:2.3}.}
Choose $\delta_0=\frac{\delta_{\rm ns}}{2}$ depending only on $(n,\gamma,K,M_{\rm in})$. Since $\mathfrak e_\star>0$, \eqref{eq:23-energy-limit-proof} implies $\mathfrak e^\nu\leq2\mathfrak e_\star$ for all small $\nu$. Hence, by \eqref{xiaoxing2},
\begin{equation*} 
\mathfrak{e}^\nu\leq \delta_{\rm ns}\quad \text{if $n=2$};\qquad \mathfrak{e}^\nu\leq \delta_{\rm ns} \ \ \text{and} \ \ (\mathfrak{e}^\nu)^\frac{1}{2}\|\nabla_x^2u_0\|_{L^2}\leq \sqrt{2}M_{\rm in} \quad \text{if $n=3$},
\end{equation*}
which implies \eqref{6363}. So Theorem \ref{thm:2.2} applies for such a $\delta_0$ and sufficiently small $\nu$. Therefore, in the remaining steps, we assume $0<\nu\ll 1$ sufficiently small without loss of generality.

\smallskip
\textbf{3. Construction and uniqueness of the Euler solution.}
Fix $T>0$. In the compactness argument, constants $(C_T,C_{T,R})$ below may also depend on the fixed initial data $(\rho_0,u_0)$ and are uniform for all sufficiently small $\nu$. 

Set $U^\nu:=u^\nu-\ol u$. The estimate \eqref{eq:2.14}, mass conservation, and \eqref{eq:23-energy-limit-proof} yield
\begin{equation}\label{eq:23-uniform-viscous-m-proof}
\sup_{0\leq t\leq T}\big(\|\rho^\nu\|_{L^1\cap L^\infty}+\|(U^\nu,\Psi^\nu)\|_{L^6}+\|\nabla_xU^\nu\|_{H^2}+\|(\rho^\nu)^{\frac A2}\nabla_x^2\Psi^\nu\|_{L^2}+\nu\|\nabla_x\Psi^\nu\|_{H^2}\big)\leq C_T.
\end{equation}

\textbf{3.1. Existence.} First, \eqref{eq:23-uniform-viscous-m-proof}, Proposition \ref{ass:bg} and Lemma \ref{lem:GN-appendix} in Appendix \ref{sec:auxiliary-estimates} give
\begin{equation}\label{eq:23-flow-bounds-proof}
\|\nabla_xu^\nu(t)\|_{L^\infty}+\|U^\nu(t)\|_{L^\infty}\leq C_T,\qquad |u^\nu(t,x)|\leq C_T(1+|x|).
\end{equation}
Then it follows from the characteristic formula for $\eqref{eq:23-original-NS}_1$, \eqref{eq:23-approx-convergence-proof}, and \eqref{eq:23-flow-bounds-proof} that, for each $R>0$,
\begin{equation}\label{eq:23-local-positive-proof}
C_{T,R}^{-1}\leq\rho^\nu(t,x)\leq C_{T,R}\qquad\text{on }[0,T]\times B_R.
\end{equation}
Here, we also used the continuity and local positivity of $\rho_0$ on each compact subset. Local interpolation and $\nabla_x\rho^\nu=\rho^\nu\Psi^\nu$ now give, by \eqref{eq:23-uniform-viscous-m-proof} and \eqref{eq:23-local-positive-proof},
\begin{equation}\label{eq:23-local-bounds-proof}
\sup_{0\leq t\leq T}\big(\|\rho^\nu\|_{H^2(B_R)}+\|u^\nu\|_{H^3(B_R)}+\|\Psi^\nu\|_{H^2(B_R)}\big)\leq C_{T,R}.
\end{equation}
Substituting \eqref{eq:23-local-bounds-proof} into \eqref{eq:23-original-NS} and using Lemma \ref{lem:sobolev-appendix}, we obtain
\begin{equation}\label{eq:23-local-time-bounds-proof}
\|\partial_t\rho^\nu\|_{L^\infty(0,T;H^1(B_R))}+\|\partial_tu^\nu\|_{L^\infty(0,T;H^1(B_R))}+\|\partial_t\Psi^\nu\|_{L^\infty(0,T;L^2(B_R))}\leq C_{T,R}.
\end{equation}
Apply Lemma \ref{lem:aubin-lions-simon} to \eqref{eq:23-local-bounds-proof}--\eqref{eq:23-local-time-bounds-proof}. A diagonal extraction in $T$ and $R$ gives
\begin{equation}\label{eq:23-euler-compactness-proof}
\begin{aligned}
\rho^\nu&\to\rho&&\text{in }C([0,T];H^s(B_R))\quad \text{for $\frac{n}{2}<s<2$},\\
u^\nu&\to u&&\text{in }C([0,T];H^2(B_R)),\qquad \Psi^\nu \to\Psi\quad  \text{in }C([0,T];H^1(B_R)).
\end{aligned}
\end{equation}
Along the same subsequence, \eqref{eq:23-uniform-viscous-m-proof} implies, with $U:=u-\ol u$,
\begin{equation}\label{eq:23-global-weak-limits-proof}
\begin{aligned}
(U^\nu,\Psi^\nu)&\to (U,\Psi)&&\text{weakly* in }L^\infty([0,T];L^6),\\
(\nabla_x^kU^\nu,(\rho^\nu)^{\frac A2}\nabla_x^2\Psi^\nu)&\to (\nabla_x^kU,H)&&\text{weakly* in }L^\infty([0,T];L^2),\quad k=1,2,3.
\end{aligned}
\end{equation}
Thanks to $\eqref{eq:23-euler-compactness-proof}_1$, $\rho^\nu\to \rho$ uniformly on $B_R$ for every fixed $R>0$. Combined with \eqref{eq:23-local-positive-proof}, this yields $\rho>0$ and $\Psi=\nabla_x\log\rho$, and also identifies $H=\rho^{\frac A2}\nabla_x^2\Psi$ in $\eqref{eq:23-global-weak-limits-proof}_2$. In particular, $(\rho,U,\Psi)$ satisfies \eqref{eq:23-uniform-viscous-m-proof} with its last term omitted and
\begin{equation*}
\begin{aligned}
&\rho\in L^\infty([0,T];L^1\cap L^\infty),\qquad (U,\Psi)\in L^\infty([0,T];L^6),\\
&\nabla_xU\in L^\infty([0,T];H^2),\qquad \rho^{\frac A2}\nabla_x^2\Psi \in L^\infty([0,T];L^2). 
\end{aligned}
\end{equation*}
By \eqref{eq:23-local-bounds-proof}, terms $\nu Lu^\nu$ and $\nu\Psi^\nu\cdot Q(u^\nu)$ in $\eqref{eq:23-original-NS}_2$ tend to zero in $L^\infty([0,T];H^1(B_R))$. Consequently, \eqref{eq:23-euler-compactness-proof} allows passage to the limit in \eqref{eq:23-original-NS}, yielding
\begin{equation}\label{eq:23-euler-limit-system-proof}
\begin{cases}
\partial_t\rho+u\cdot\nabla_x\rho+\rho\Div_xu=0,\\
\partial_tu+u\cdot\nabla_xu+K\gamma\rho^A\Psi=0,\\
\partial_t\Psi+u\cdot\nabla_x\Psi+(\nabla_xu)^\top\Psi+\nabla_x\Div_xu=0.
\end{cases}
\end{equation}
Since $\Psi=\nabla_x\log\rho$, \eqref{eq:23-euler-limit-system-proof} gives \eqref{eq:2.15}, and the initial data follow from \eqref{eq:23-approx-convergence-proof} and \eqref{eq:23-euler-compactness-proof}.

\smallskip
\textbf{3.2. Time continuity.} We verify the time continuity for $\rho$ itself. Let $\eta^\nu(t;x)$ be the flow map of $u^\nu$ with $\eta^\nu(0;x)=x$. Apply the characteristic argument to $\eqref{eq:23-original-NS}_1$ yields
\begin{equation}\label{caca}
\rho^\nu(t,\eta^\nu(t,x))=\rho_0^\nu(x)\exp\Big(-\int_0^t \Div_x u^\nu(s,\eta^\nu(s;x))\,\mathrm{d}s\Big).
\end{equation}
Moreover, it follows from \eqref{eq:23-flow-bounds-proof} that $|\eta^\nu(t;x)|\leq C_T(1+|x|)$. Then \eqref{caca}, combined with the Jacobian equation and a change of variables along $\eta^\nu(t;x)$, gives that, for $R>C_T$,
\begin{equation*}
\sup_{0\leq t\leq T}
\|\rho^\nu\|_{L^1(\R^n \backslash B_{R})}\leq \int_{|x|>R C_T^{-1}-1}\rho_0^\nu(x)\,\dd x=:I^\nu_R.
\end{equation*}
It follows from $\eqref{eq:23-approx-convergence-proof}_1$ and $\rho_0\in L^1$ that $(\limsup_{\nu\to 0} I^\nu_R)\to 0$ as $R\to\infty$. Fix $t\in [0,T]$. Along the chosen subsequence, Lemma \ref{lem:fatou} gives
\begin{equation*}
\|\rho(t)\|_{L^1(\R^n \backslash B_{R})}\leq \liminf_{\nu\to 0} I^\nu_R
\end{equation*}
by the pointwise convergence of $\rho^\nu\to\rho$. This bound is uniform in $t$, so for every $\epsilon>0$, we may choose $R$ sufficiently large that
\begin{equation*}
I^*_R:=\limsup_{\nu\to 0}\sup_{0\leq t\leq T}
\|\rho^\nu\|_{L^1(\R^n \backslash B_{R})}+\sup_{0\leq t\leq T} \|\rho\|_{L^1(\R^n \backslash B_{R})}\leq \epsilon.
\end{equation*}
Combining this estimate with $\eqref{eq:23-euler-compactness-proof}_1$, we have
\begin{equation*}
\limsup_{\nu\to 0}\sup_{0\leq t\leq T}\|\rho^\nu-\rho\|_{L^1}\leq \lim_{\nu\to 0} \sup_{0\leq t\leq T}\|\rho^\nu-\rho\|_{L^1(B_R)}+ I_R^*=I_R^*\leq \epsilon.
\end{equation*}
Since $\epsilon>0$ can be chosen arbitrarily small and $\rho^\nu\in C([0,T];L^1)$, we arrive at
\begin{equation}\label{eq:23-euler-mass-proof}
\rho^\nu\to\rho\quad\text{in }C([0,T];L^1),\qquad \rho\in C([0,T];L^1),\qquad \|\rho(t)\|_{L^1}=\|\rho_0\|_{L^1}.
\end{equation}
Besides, by $(\Psi^\nu,\Psi)=(\nabla_x\log\rho^\nu,\nabla_x\log\rho)$ and \eqref{eq:23-uniform-viscous-m-proof}, we deduce that $(\nabla_x\rho^\nu,\nabla_x\rho)$ are uniformly bounded in $L^\infty([0,T];L^6)$. Lemma \ref{lem:GN-appendix}, along with \eqref{eq:23-euler-mass-proof}, therefore yields
\begin{equation}\label{eq:23-density-uniform-convergence-proof}
\sup_{0\leq t\leq T}\|\rho^\nu(t)-\rho(t)\|_{L^\infty}\leq C_T\Big(\sup_{0\leq t\leq T}\|\rho^\nu(t)-\rho(t)\|_{L^1}\Big)^{\frac{6-n}{6+5n}}\to0.
\end{equation}
Since $\rho^\nu\in C([0,T];L^\infty)$, we obtain from \eqref{eq:23-density-uniform-convergence-proof} that $\rho\in C([0,T];L^\infty)$.

We verify the time continuity for $(\Psi,U)$. Due to the lower semicontinuity of the weak convergence, $u$ satisfies the same estimate as in \eqref{eq:23-flow-bounds-proof}. Next, by \eqref{bg''} and \eqref{eq:23-euler-limit-system-proof},
\begin{equation}\label{eq:23-transport-regularity-proof}
\begin{cases}
\partial_tU+u\cdot\nabla U=-U\cdot\nabla\ol u-K\gamma\rho^A\Psi,\\
\partial_t\Psi+u\cdot\nabla \Psi=-(\nabla u)^\top\Psi-\nabla\Div u.
\end{cases}
\end{equation}
Proposition \ref{ass:bg}, \eqref{eq:23-uniform-viscous-m-proof}, and Lemma \ref{lem:sobolev-appendix} imply that both right-hand sides in \eqref{eq:23-transport-regularity-proof} belong to $L^\infty([0,T];L^6)$, which, along with Lemma \ref{lem:cutoff-transport-ibp}, gives $(U,\Psi)\in C([0,T];L^6)$. Apply $\partial^\sigma$ to $\eqref{eq:23-transport-regularity-proof}_1$ with $|\sigma|=1,2$. Then using Proposition \ref{ass:bg}, Lemmas \ref{lem:div-curl}--\ref{lemma-commutator}, and the estimates in the proofs of Lemmas \ref{lem:weighted-psi-second} and \ref{cor:pressure-decay2} with $(h,\psi,\hat t,\varepsilon)$ replaced by $(\rho^A,\Psi,1,1)$, we can show that the resulting right-hand side belongs to $L^\infty([0,T];L^2)$, and hence, by Lemma \ref{lem:cutoff-transport-ibp}, $\nabla U\in C([0,T];H^1)$.

For the highest derivatives, set $\phi:=\frac{2\sqrt{K\gamma}}{A}\rho^\frac{A}{2}$ and $W:=(\phi,U)^\top$. Then the equation of $W$ becomes a symmetric hyperbolic system:
\begin{equation}\label{eq:23-symmetric-euler-proof}
\partial_t W+ \sum_{1\leq j\leq n}\mathbb{B}_j(W)\partial_{x_j} W=-\mathbb{H}(\nabla\ol u) W, 
\end{equation}
where
\begin{equation*}
\mathbb{B}_j(W)=\begin{pmatrix}
U_j+\ol u_j&\frac{A}{2}\phi e_j\\
\frac{A}{2}\phi e_j^\top& (U_j+\ol u_j)\mathbb{I}_n
\end{pmatrix},\qquad \mathbb{H}(\nabla\ol u)=\begin{pmatrix}
\frac{A}{2}\Div_x \ol u&0\\
0& \nabla_x\ol u
\end{pmatrix},
\end{equation*}
and $e_j$ is the $j$-th unit row vector. Applying $\partial^\sigma$ with $|\sigma|=3$ to \eqref{eq:23-symmetric-euler-proof} gives
\begin{equation}\label{eq:23-symmetric-euler-proof2}
\partial_t(\partial^\sigma W)+ \sum_{1\leq j\leq n}\mathbb{B}_j(W)\partial_{x_j}(\partial^\sigma W)=-\sum_{1\leq j\leq n}[\partial^\sigma,\mathbb{B}_j(W)]\partial_{x_j}W-\partial^\sigma\big(\mathbb{H}(\nabla\ol u) W\big). 
\end{equation}
By Proposition \ref{ass:bg}, \eqref{eq:weighted-second-L20}, \eqref{eq:23-global-weak-limits-proof}, and Lemma \ref{lem:GN-appendix}, $(W,\mathbb{H}(\nabla\ol u)W)\in L^\infty([0,T];D^3)$. Moreover, it follows from Lemma \ref{lemma-commutator} that, for $1\leq j\leq n$,
\begin{equation*}
\big\|[\partial^\sigma,\mathbb{B}_j(W)]\partial_{x_j}W\big\|_{L^2}\leq C\big(\|\nabla_x\mathbb{B}_j(W)\|_{L^\infty}\|\nabla^3 W\|_{L^2}+\|\nabla_x^3\mathbb{B}_j(W)\|_{L^2}\|\nabla W\|_{L^\infty}\big)\leq C_T.
\end{equation*}
Since $|\mathbb{B}_j(W)|\leq C_T(1+|x|)$ and $\|\nabla_x \mathbb{B}_j(W)\|_{L^\infty}\leq C_T$, applying a spatial mollification argument similar to the proof of \cite[Lemma II.1(ii)]{DiPernaLions1989} in the component sense, we can justify the $L^2$-energy equality for $\partial^\sigma W$ with $|\sigma|=3$ by integration by parts, with the cutoff error vanishing by the linear growth of the coefficients. Therefore, we deduce that $\nabla_x^3 W\in C([0,T];L^2)$, that is, $(\nabla_x^3\phi,\nabla_x^3 U)\in C([0,T];L^2)$.

Finally, the Leibniz formula, together with $\nabla_x \phi=\frac{A}{2}\phi\Psi$, gives
\begin{equation}\label{lianshi-L2}
\|\phi\nabla_x^2\Psi\|_{L^2}\leq C\big(\|\nabla_x^3\phi\|_{L^2}+\|\Psi\|_{L^6}\|\phi\nabla_x\Psi\|_{L^3}+\|\rho\|_{L^\infty}^\frac{A}{2}\|\Psi\|_{L^6}^3\big).
\end{equation}
Recall from \eqref{argu} and \eqref{jiaquan-L3} that
\begin{equation} \label{jiaquan-L32}
\|\phi\nabla_x\Psi\|_{L^3}\leq C\big(\|\rho\|_{L^\infty}^{\frac A2}\|\Psi\|_{L^6}\big)^\frac{1}{2} \|\phi\nabla_x^2\Psi\|_{L^2}^{\frac12} +C\|\rho\|_{L^\infty}^\frac{A}{2}\|\Psi\|_{L^6}^2.
\end{equation}
Substitute \eqref{jiaquan-L32} into \eqref{lianshi-L2}. Then we deduce from the Young inequality that
\begin{equation}\label{jiaquanll}
\|\phi\nabla_x^2\Psi\|_{L^2}\leq C\big(\|\nabla_x^3\phi\|_{L^2} +\|\rho\|_{L^\infty}^\frac{A}{2}\|\Psi\|_{L^6}^3\big).
\end{equation}
This, along with $\rho\in C([0,T];L^\infty)$, $\Psi\in C([0,T];L^6)$, and $\nabla_x^3\phi\in C([0,T];L^2)$, implies that $\phi\nabla_x^2\Psi\in L^\infty([0,T];L^2)$. To prove strong time continuity, first note that $\phi\in C([0,T];L^\infty)$ and $\nabla_x\phi=\frac{A}{2}\phi\Psi\in C([0,T];L^6)$. For $s,t\in[0,T]$, interpolation gives
\begin{equation*}
\begin{aligned}
 \|\nabla_x^2(\phi(t)-\phi(s))\|_{L^3}
 &\leq C\|\nabla_x(\phi(t)-\phi(s))\|_{L^6}^{\frac{1}{2}}\|\nabla_x^3(\phi(t)-\phi(s))\|_{L^2}^{\frac{1}{2}}.
\end{aligned}
\end{equation*}
Thus $\nabla_x^2\phi\in C([0,T];L^3)$. The identity $\phi\partial_{x_j}\Psi_i=\frac{2}{A}\partial_{x_i}\partial_{x_j}\phi-\frac{A}{2}\phi\Psi_i\Psi_j$ then gives $\phi\nabla_x\Psi\in C([0,T];L^3)$. Differentiating $\phi\Psi_i=\frac{2}{A}\partial_{x_i}\phi$ twice yields
\begin{equation*}
\begin{aligned}
\phi\partial_{x_j}\partial_{x_k}\Psi_i&=\frac{2}{A}\partial_{x_i}\partial_{x_j}\partial_{x_k}\phi-(\partial_{x_j}\partial_{x_k}\phi)\Psi_i -\frac{A}{2}\big(\Psi_j(\phi\,\partial_{x_k}\Psi_i)     +\Psi_k(\phi\,\partial_{x_j}\Psi_i)\big).
\end{aligned}
\end{equation*}
We can check that each term belongs to $C([0,T];L^2)$ by the H\"older inequality. Recall the definition of $\phi$, this proves the desired time continuity and gives
\begin{equation}\label{eq:23-euler-time-continuity-proof}
(U,\Psi)\in C([0,T];L^6),\quad \nabla_xU\in C([0,T];H^2),\quad
\rho^{\frac A2}\nabla_x^2\Psi \in C([0,T];L^2). 
\end{equation}
Together with $\rho>0$, \eqref{eq:23-euler-limit-system-proof}, and \eqref{eq:23-euler-mass-proof}, this verifies Definition \ref{def:2.3}.

\smallskip
\textbf{3.3. Uniqueness and proof of \eqref{eq:2.14'}.} Let $(\rho_i,u_i)$, $i=1,2$, be two regular Euler solutions with the same initial data, and set $\phi_i:=\frac{2\sqrt{K\gamma}}{A}\rho_i^\frac{A}{2}$, $U_i:=u_i-\ol u$,  $W_i:=(\phi_i,U_i)^\top$, and $\wh W=W_1-W_2$. By \eqref{zhishu-rho}, \eqref{eq:weighted-second-L20}, Proposition \ref{ass:bg}, and Lemma \ref{lem:GN-appendix}, we have $W_i\in L^\infty([0,T];W^{1,\infty})$ for $i=1,2$. Subtracting \eqref{eq:23-symmetric-euler-proof} for the two solutions and multiplying the resulting equality by $\omega(x):=(1+|x|^2)^{-2}>0$ yields
\begin{equation*}
\partial_t(\omega\wh W)+\sum_{1\leq j\leq n}\mathbb{B}_j(W_1)\partial_{x_j}(\omega\wh W)= \Big(\sum_{1\leq j\leq n} \mathbb{B}_j(W_1)\partial_{x_j}\omega\Big)\wh W-\wt{\mathbb{H}}(\nabla W_2)(\omega\wh W),
\end{equation*}
where
\begin{equation*}
\wt{\mathbb{H}}(\nabla_x W_2)=\begin{pmatrix}
\frac{A}{2}\Div_x u_2&  (\nabla_x\phi_2)^\top\\
 \frac{A}{2}\nabla_x\phi_2& \nabla_x u_2
\end{pmatrix}.
\end{equation*}
Notice that $\omega\wh W\in C([0,T];L^2)$ and $|\mathbb{B}_j(W_1)|\leq C_T(1+|x|)$, $\sum_{j=1}^n|\mathbb{B}_j(W_1)\partial_{x_j}\omega|\leq C_T\omega$, and $\|\nabla_x \mathbb{B}_j(W_1)\|_{L^\infty}+\|\wt{\mathbb{H}}(\nabla_x W_2)\|_{L^\infty}\leq C_T$. Thus, we obtain 
\begin{equation*}
\frac{\dd}{\dd t}\|\omega\wh W\|_{L^2}^2\leq C_T\|\omega\wh W\|_{L^2}^2\qquad\text{for a.e. $t\in (0,T)$}.
\end{equation*}
It follows from the Gr\"onwall inequality, $\omega\wh W|_{t=0}=0$, and $\omega>0$ on $\R^n$ that $(\rho_1,u_1)=(\rho_2,u_2)$.

Finally, pass to the limit in \eqref{eq:2.14} using \eqref{eq:23-energy-limit-proof}, \eqref{eq:23-global-weak-limits-proof}, and \eqref{eq:23-density-uniform-convergence-proof}. The resulting bounds hold at any $t\geq 0$ by \eqref{eq:23-euler-time-continuity-proof} and $\rho\in C([0,T];L^\infty)$. Since $\theta=0$ by $(\alpha,\beta)=(1,0)$, these are precisely \eqref{eq:2.14'}, with constants depending only on $(n,K,\gamma,M_{\rm in})$. This proves part  (i).

\smallskip
\textbf{4. Proof of part (ii).} Let $\rho_0^\nu$ satisfy \eqref{eq:2.17} and  $(\rho^\nu,u^\nu)$ be the solutions specified in part (ii). By \eqref{zhishu-rho} and \eqref{eq:2.17}, we have $\|\rho_0^\nu\|_{L^\infty} +\|\nabla_x\rho_0^\nu\|_{L^6}\leq C$ uniformly in $0<\nu\ll 1$. Applying Lemma \ref{lem:GN-appendix} as in \eqref{eq:23-density-uniform-convergence-proof} yields $\rho_0^\nu\to\rho_0$ in $L^\infty$, and hence the local lower bound in \eqref{eq:23-local-positive-proof} still holds. Moreover, it follows from \eqref{def-e} and \eqref{eq:2.17} that \eqref{eq:23-energy-limit-proof} holds, and the uniform estimate \eqref{eq:2.14} for $(\rho^\nu,u^\nu)$ gives \eqref{eq:23-uniform-viscous-m-proof}, with constants also depending on the fixed $(\alpha,\beta)$.

Now, for any sequence $\nu_j\to0$, repeat the argument used in \eqref{eq:23-euler-compactness-proof}--\eqref{eq:23-euler-mass-proof}. Since the local estimates and the vanishing of the viscous terms are applied with fixed $(\alpha,\beta)$, we can follow the same compactness argument and show the uniqueness of corresponding limits. The limit has initial data $(\rho_0,u_0)$ and satisfies Definition \ref{def:2.3} by the time-continuity argument shown in Step 3.2. Therefore, by uniqueness of solutions, we show that this limit is $(\rho,u)$.

Every sequence tending to zero consequently has a subsequence with this same limit. Hence, the whole sequence converges as in \eqref{eq:23-euler-compactness-proof}--\eqref{eq:23-global-weak-limits-proof} and \eqref{eq:23-euler-mass-proof}, with $H=\rho^{\frac A2}\nabla_x^2\Psi$. These are the strong and weak convergences asserted in part (ii). 
\end{proof}

\section{Local Well-Posedness of the M-D Regular Solutions with Far-Field Vacuum}\label{sec:loc}

In this section, we prove Theorem \ref{thm:local-regular}. Since the local estimates need not be uniform with respect to $\varepsilon$ or $\nu$, we set $\varepsilon=\nu=1$ throughout this section and denote by $C\in[1,\infty)$ a generic constant depending only on $(n,\alpha,\beta,K,\gamma,C_*,|v_0(0)|)$, which may be different at each occurrence. Let $\mathscr P(\cdot)$ denote a generic polynomial with positive coefficients depending only on $C$. The same argument applies to every fixed $0<\varepsilon,\nu\leq1$, with constants and an existence time that may depend on these parameters.  Define the space
\begin{equation*}
\mathfrak X:=\{f\in L^6:\nabla f\in H^2\},\qquad
\|f\|_{\mathfrak X}^2:=\|f\|_{L^6}^2+\|\nabla f\|_{H^2}^2.
\end{equation*}
By Lemmas \ref{lem:sobolev-appendix}--\ref{lem:GN-appendix} in Appendix \ref{sec:auxiliary-estimates},
\begin{equation}\label{eq:loc-X-embedding}
\|f\|_{W^{1,\infty}}+\|\nabla f\|_{W^{1,3}}+\|f\|_{W^{2,6}}\leq C\|f\|_{\mathfrak X},\qquad n=2,3.
\end{equation}

\subsection{Linearization and Truncation}\label{sub-linear}
To construct the solution, we first solve the linearized problem with the truncated Burgers solution induced by $\eqref{eq:2.3}_1$--$\eqref{eq:2.3}_3$. 

Specifically, fix $T>0$ and let $(\wt \varrho,\wt w,\wt\psi:= \nabla\log\wt \varrho)$ be given functions such that 
\begin{equation}\label{eq:loc-linear-wbar-class}
\wt \varrho>0,\qquad \wt \varrho\in C([0,T];L^1), \qquad
(\wt w,\wt\psi)\in C([0,T];\mathfrak X),\qquad \wt w\in L^2([0,T];D^4).
\end{equation}
For each $R\geq 1$, set
\begin{equation*}
\wt u^R:=\ol v^R+\wt w,\qquad \ol v^R:=\varphi_R\ol v, \qquad \varphi_R(y):=\varphi(R^{-1}y),
\end{equation*}
where $\varphi\in C_{\rm c}^\infty(\R^n)$ is a cut-off function with $0\leq\varphi\leq1$, $\varphi=1$ on $B_1$, and $\varphi=0$ on $\R^n\backslash B_2$. Clearly, Proposition \ref{ass:bg}, together with the Leibniz formula, yields that $\ol v^R=\ol v$ on $B_R$ and
\begin{equation}\label{eq:loc-background-cutoff-bounds}
\begin{aligned}
&|\ol v^R(t,y)|\leq C(1+|y|)\qquad\text{for $t\geq 0$ and $y\in \R^n$},\\[4pt]
&\sup_{R\geq1}\sup_{0\leq t\leq T}\big(\|\nabla\ol v^R\|_{W^{1,\infty}}+\|\nabla^2\ol v^R\|_{W^{1,3}} +\|\nabla^3\ol v^R\|_{H^1}\big)\leq C.
\end{aligned}
\end{equation}

Set $A:=\gamma-1$. Then we consider the following linearized approximate problem:
\begin{equation}\label{eq:loc-linearized-R}
\begin{cases}
\partial_t \varrho+\wt u^R\cdot\nabla \varrho + \varrho\Div(\ol v+w)=0,\\
\partial_t w+\wt u^R\cdot\nabla w+w\cdot\nabla\ol v+Lw
=\wt\psi\cdot Q(w)-L\ol v+\wt\psi\cdot Q(\ol v)-K\gamma\wt \varrho^A\wt\psi,\\
\partial_t\psi+\wt u^R\cdot\nabla\psi+(\nabla \wt u^R)^\top\psi+\nabla\Div(\ol v+w)=0,\\
(\varrho,w,\psi)|_{t=0}=(\varrho_0,w_0,\psi_0).
\end{cases}
\end{equation}
Notice that, since the terms $-L\ol v$ and $\nabla\Div\ol v$ in \eqref{eq:loc-linearized-R} retain the original background, if we define the effective velocity as $w_{\rm e}:=w+(2\alpha+\beta)\psi$, this choice preserves their cancellation in the equation for $w_{\rm e}$, as shown in \S \ref{sec:strategy}. 

We have the following well-posedness result for problem \eqref{eq:loc-linearized-R}.
\begin{lemma}\label{lem:loc-linearized-R}
Let \eqref{al-be}--\eqref{ass-loc2} and \eqref{eq:loc-linear-wbar-class} hold and let $\ol v$ satisfy Proposition \ref{ass:bg}. Then, for each $R\geq 1$, problem \eqref{eq:loc-linearized-R} has a unique solution $(\varrho^R,w^R,\psi^R)$ on $[0,T]\times\R^n$ such that
\begin{equation}
\begin{aligned}
&\varrho^R \in C([0,T];L^1),  \ \
&&\psi^R \in C([0,T];L^6\cap D^1\cap D^2),\\
&w^R \in C([0,T];\mathfrak X), \ \ &&\nabla^2w^R\in L^2([0,T];H^2).
\end{aligned}
\end{equation}
Moreover, $\varrho^R>0$ and $\nabla\log \varrho^R(t,y)= \psi^R(t,y)$ for a.e. $(t,y)\in [0,T]\times \R^n$.  
\end{lemma}
\begin{proof}
First, for fixed $R\geq 1$, $\wt u^R$ is bounded and Lipschitz continuous in $\R^n$. The condition \eqref{al-be} implies that $\eqref{eq:loc-linearized-R}_2$ is a uniformly parabolic linear system for $w$. From the well-posedness theory of parabolic equations, we obtain that there exists a unique solution $w=w^R$ of $\eqref{eq:loc-linearized-R}_2$, satisfying $\nabla w^R\in C([0,T];H^2)$ and $\nabla^2w^R\in L^2([0,T];H^2)$. Rewrite $\eqref{eq:loc-linearized-R}_2$ as
\begin{equation*}
\partial_t w+\wt u^R\cdot\nabla w+w\cdot\nabla\ol v= \wt\psi\cdot Q(w)-(L\ol v+L w)+\wt\psi\cdot Q(\ol v)-K\gamma\wt \varrho^A\wt\psi.
\end{equation*}
Then this equation becomes a linear symmetric hyperbolic system. With $w=w^R$, the right-hand side of the above belongs to $L^\infty([0,T];L^6)$ due to Lemma \ref{lem:sobolev-appendix}. Hence, the regularity theory of hyperbolic equations gives $w^R\in C([0,T];L^6)$. 

Next, with this $w=w^R$, $\eqref{eq:loc-linearized-R}_3$ also becomes a linear symmetric hyperbolic system. Since $\nabla\Div(\ol v+w^R)\in L^2([0,T];H^2)$, there exists a unique solution $\psi^R$ of $\eqref{eq:loc-linearized-R}_3$ such that $\psi^R\in C([0,T];L^6)$ and $\nabla\psi^R\in C([0,T];H^1)$.

Equation $\eqref{eq:loc-linearized-R}_1$ is solved by the characteristic method. Indeed, if $\wt\eta^R(t,y)$ is the corresponding flow map of $\wt u^R$ with $\wt\eta^R(0,y)=y$, then
\begin{equation}\label{eq:loc-linearized-h-formula}
\varrho^R(t,\wt\eta^R(t;y))=\varrho_0(y)\exp\Big(- \int_0^t\Div(\ol v+w^R)(s,\wt\eta^R(s;y))\,\dd s\Big)>0,
\end{equation}
which, along with \eqref{ass-loc2} and the regularity properties of $w^R$, gives that $\varrho^R\in C([0,T];L^1)$.

Finally, to show that $\nabla \varrho^R=\varrho\psi^R$, consider the equation for $\mathcal Z^R:=\nabla \varrho^R-\varrho^R\psi^R$:
\begin{equation}\label{ZZ}
\partial_t\mathcal Z^R+\wt u^R\cdot\nabla\mathcal Z^R+(\nabla \wt u^R)^\top\mathcal Z^R+ \Div(\ol v+w^R)\mathcal Z^R=0,\qquad \mathcal Z^R(0)=0.
\end{equation}
Then the uniqueness of \eqref{ZZ} implies $\mathcal{Z}^R=0$, which shows the assertion.  
\end{proof}

\subsection{Uniform estimates independent of \texorpdfstring{$R$}{}} Next, we give the uniform estimates for $(\varrho^R,w^R,\psi^R)$ in the following Lemmas \ref{lem:loc-est-low}--\ref{lem:loc-improve}, which are independent of $R$. Suppose that 
\begin{equation}\label{eq:loc-linear-coefficient-ball}
\sup_{0\leq t\leq T^*}\big(\|\wt \varrho\|_{L^1}^2+ \|(\wt w,\wt\psi)\|_{\mathfrak X}^2\big)(t)+\int_0^{T^*}\|\nabla^2\wt w\|_{H^2}^2\,\dd t\leq c_1^2,
\end{equation}
for some $c_1\geq c_0$ and $T^*\in (0,T]$. Here, $(c_1,T^*)$ depend only on $(c_0,T,n,\alpha,\beta,K,\gamma,C_*,|v_0(0)|)$, which will be determined later so that $(\varrho^R,w^R,\psi^R)$ satisfy the same bound; see \eqref{close-est}.

Using \eqref{eq:loc-X-embedding}, \eqref{eq:loc-linear-coefficient-ball}, and the same argument as in Step 1 of the proof of Proposition \ref{prop-goal} in Appendix \ref{AppendixB}, we have
\begin{equation}\label{youjie}
\sup_{0\leq t\leq T^*} \|\wt \varrho(t)\|_{L^\infty}\leq  e^{Cc_1}\mathscr{P}(c_1),\qquad \sup_{0\leq t\leq T^*}\|\nabla\wt w(t)\|_{L^{\infty}} \leq \mathscr{P}(c_1).
\end{equation}

First, we have the uniform estimates for $(\varrho,w)$ and the lower-order derivatives of $\psi$.
\begin{lemma}\label{lem:loc-est-low}
For any $t\in [0,T_1]$ with $T_1:=\min\{(1+e^{Cc_1}\mathscr{P}(c_1))^{-1},T^*\}$,    
\begin{equation*}
\big(\|\varrho^R\|_{L^1}^2+\|w^R\|_{\mathfrak X}^2+\|\psi^R\|_{L^6}^2+\|\nabla\psi^R\|_{H^1}^2\big)(t)+ \int_0^t\|\nabla^2 w^R\|_{H^2}^2\,\mathrm{d}t\leq Cc_0^2.
\end{equation*}
\end{lemma}

\begin{proof}
For simplicity, we denote $(\varrho^R,w^R,\psi^R)$ as $(\varrho,w,\psi)$ in the rest of proof.

We first estimate $w$. Multiply $\eqref{eq:loc-linearized-R}_2$ by $2|w|^4 w(\|w\|_{L^6}^6+\iota)^{-\frac{2}{3}}$ with $\iota>0$, integrate over $\R^n$. Then using \eqref{eq:loc-X-embedding} and \eqref{eq:loc-linear-coefficient-ball}--\eqref{youjie} and then letting $\iota\to 0$, we can get
\begin{equation}\label{dt-w0}
\frac{\dd}{\dd t}\|w\|_{L^6}^2\leq\mathscr P(c_1)\big(1+\|w\|_{\mathfrak X}^2\big).
\end{equation}

For $1\leq|\sigma|=k\leq3$, apply $\partial^\sigma$ to $\eqref{eq:loc-linearized-R}_2$, multiply by $2\partial^\sigma w$, and integrate over $\R^n$. Then it follows from Lemma \ref{lem:cutoff-transport-ibp} that
\begin{equation}\label{dt-w1}
\frac{\dd}{\dd t}\|\partial^\sigma w\|_{L^2}^2+2\alpha\|\nabla\partial^\sigma w\|_{L^2}^2+2(\alpha+\beta)\|\partial^\sigma\Div w\|_{L^2}^2=\sum_{1\leq i\leq 4}L_i,
\end{equation}
where
\begin{equation*}
\begin{aligned}
L_1&:= \int\Div \wt u^R|\partial^\sigma w|^2-2\int\big([\partial^\sigma,\wt u^R]\cdot\nabla w\big)\cdot\partial^\sigma w,\\
L_2&:=2\int \partial^\sigma\big(\wt\psi\cdot Q(\ol v)-w\cdot\nabla\ol v-K\gamma\wt \varrho^A \wt\psi\big)\cdot\partial^\sigma w,\\
L_3&:=2\int\partial^\sigma(\wt\psi\cdot Q(w))\cdot\partial^\sigma w,\qquad L_4:=-2\int\partial^\sigma L\ol v\cdot\partial^\sigma w.
\end{aligned}
\end{equation*}

To estimate the pressure term $\wt\varrho^A\wt\psi$, we need to prove the following inequality:
\begin{equation}\label{need}
\big\|\wt\varrho^A|\wt\psi|^2\big\|_{L^2}\leq C\|\wt\varrho^A\|_{L^\infty}\|\nabla\wt\psi\|_{L^2}.
\end{equation}
Indeed, use the cut-off function $\varphi_R$ and $\nabla(\wt\varrho^{2A})=2A\wt\varrho^{2A}\wt\psi$, we have
\begin{equation*}
I_R:=\int\varphi_R^4\wt\varrho^{2A}|\wt\psi|^4=-\frac1{2A}\int \wt\varrho^{2A}\Div\big(\varphi_R^4|\wt\psi|^2\wt\psi\big) .
\end{equation*}
Then it follows from the H\"older and Young inequalities that
\begin{equation*}
I_R\leq C\|\wt\varrho^{A} \nabla\wt\psi\|_2 I_R^\frac{1}{2}+ C\|\wt\varrho\|_\infty^\frac{A}{2}R^\frac{n-4}{4}I_R^\frac{3}{4}\implies I_R\leq C\|\wt\varrho\|_\infty^{2A}\|\nabla\wt\psi\|_2^2 + C\|\wt\varrho\|_\infty^{2A}R^{n-4}.
\end{equation*}
Since $n=2,3$, letting $R\to\infty$ gives \eqref{need}. 

Consequently, to estimate $L_1$--$L_3$, using following inequalities:
\begin{equation}\label{lianshi-rho}
\begin{aligned}
|\nabla(\wt\varrho^A\wt\psi)|&\leq C\wt\varrho^A(|\nabla\wt\psi|+|\wt\psi|^2),\qquad
|\nabla^2(\wt\varrho^A\wt\psi)| \leq C\wt\varrho^A(|\nabla^2\wt\psi|+|\wt\psi||\nabla\wt\psi|+|\wt\psi|^3),\\
|\nabla^3(\wt\varrho^A\wt\psi)|&\leq C\wt\varrho^A(|\nabla^3\wt\psi|+|\wt\psi||\nabla^2\wt\psi|+|\nabla\wt\psi|^2+|\wt\psi|^2|\nabla\wt\psi|+|\wt\psi|^4),
\end{aligned}
\end{equation}
\eqref{eq:loc-X-embedding}, \eqref{eq:loc-background-cutoff-bounds}, \eqref{eq:loc-linear-coefficient-ball}--\eqref{youjie}, \eqref{need}, Lemma \ref{lemma-commutator}, and the H\"older and Young inequalities, we have
\begin{equation}\label{L1-L3}
\begin{aligned}
L_1&\leq C\big(\|\nabla\wt u^R\|_{L^\infty}\|\partial^\sigma w\|_{L^2} +\big\|[\partial^\sigma,\wt u^R]\cdot\nabla w\big\|_{L^2}\big)\|\partial^\sigma w\|_{L^2}\\
&\leq C \|\nabla\wt u^R\|_{L^\infty}\|\nabla^k w\|_{L^2}^2+ \delta_{1k}C\|\nabla\wt u^R\|_{L^\infty}\|\nabla w\|_{L^2} \|\nabla^k w\|_{L^2}\\
&\quad + \delta_{2k} C\|\nabla^2\wt u^R\|_{L^3}\|\nabla  w\|_{L^6} \|\nabla^2 w\|_{L^2}\\
&\quad + \delta_{3k} C\|\nabla^3\wt u^R\|_{L^2}\|\nabla  w\|_{L^\infty} \|\nabla^3 w\|_{L^2}\leq \mathscr{P}(c_1)\|w\|_{\mathfrak X}^2,\\
L_2&\leq  e^{Cc_1}\mathscr P(c_1)\big(1+\|w\|_{\mathfrak X}^2\big),\qquad L_3 \leq \frac{\alpha}{100}\|\nabla^2w\|_{H^2}^2+ \mathscr P(c_1)\|w\|_{\mathfrak X}^2,
\end{aligned}
\end{equation}

To estimate $L_4$, we additionally use integration by parts to obtain
\begin{equation}\label{L4}
L_4\leq C\|\nabla^{k+1}\ol v\|_{L^2}\|\nabla^{k+1} w\|_{L^2}
\leq\frac{\alpha}{100}\|\nabla^2w\|_{H^2}^2+C.
\end{equation}
Collecting \eqref{dt-w1} and \eqref{L1-L3}--\eqref{L4} and summing over $1\leq|\sigma| \leq3$, combined with \eqref{dt-w0}, yield
\begin{equation}\label{eq:loc-W-estimate}
\frac{\dd}{\dd t}\|w\|_{\mathfrak X}^2+\alpha \|\nabla^2 w\|_{H^2}^2\leq e^{Cc_1}\mathscr{P}(c_1)\big(1+\|w\|_{\mathfrak X}^2\big),
\end{equation}

Next, using a similar approach as in \eqref{dt-w0}--\eqref{eq:loc-W-estimate}, we can derive the $L^6\cap D^1\cap D^2$-estimate for $\psi$ via equation $\eqref{eq:loc-linearized-R}_3$. Indeed, Lemmas \ref{lem:sobolev-appendix}--\ref{lem:GN-appendix} imply
\begin{equation}\label{guodu-psi}
\|\psi\|_{L^\infty}+\|\nabla\psi\|_{L^6}\leq C\big(\|\psi\|_{L^6}+\|\nabla\psi\|_{H^1}\big).
\end{equation} 
Then  using the above estimate, \eqref{eq:loc-X-embedding}, \eqref{eq:loc-background-cutoff-bounds}, \eqref{eq:loc-linear-coefficient-ball},  Lemma \ref{lemma-commutator}, and the H\"older and Young inequalities, we can obtain
\begin{equation}\label{eq:loc-Y-estimate}
\frac{\dd}{\dd t}\big(\|\psi\|_{L^6}^2+\|\nabla\psi\|_{H^1}^2\big)\leq\mathscr P(c_1)\big(1+\|\psi\|_{L^6}^2+\|\nabla\psi\|_{H^1}^2\big)+\frac{\alpha}{100}\|\nabla^2 w\|_{H^2}^2,
\end{equation}
where the energy estimates involving $\nabla\Div w$ in $\eqref{eq:loc-linearized-R}_3$ account for the last term in \eqref{eq:loc-Y-estimate}:
\begin{equation*}
\begin{aligned}
\|\nabla\Div w\|_{L^6}\|\psi\|_{L^6}+\|\nabla^2\Div w\|_{H^1}\|\nabla\psi\|_{H^1}\leq \frac{\alpha}{100}\|\nabla^2 w\|_{H^2}^2+C\big(\|\psi\|_{L^6}^2+\|\nabla\psi\|_{H^1}^2\big).
\end{aligned}
\end{equation*}

Hence, combining \eqref{eq:loc-W-estimate} and \eqref{eq:loc-Y-estimate} and applying the Gr\"onwall inequality give
\begin{equation*}
\begin{aligned}
&\big(\|w\|_{\mathfrak X}^2+\|\psi\|_{L^6}^2+\|\nabla\psi\|_{H^1}^2\big)(t)+ \int_0^t\|\nabla^2 w\|_{H^2}^2\,\mathrm{d}t \\
&\leq C\exp\big(e^{Cc_1}\mathscr P(c_1)t\big)\big(c_0^2+\mathscr P(c_1)t\big)\leq Cc_0^2, 
\end{aligned}
\end{equation*}
for any $0\leq t\leq  T_1$ with $T_1:=\min\{(1+e^{Cc_1}\mathscr{P}(c_1))^{-1},T^*\}$.    

Finally, rewrite $\eqref{eq:loc-linearized-R}_1$ as
\begin{equation*}
\partial_t\varrho+\Div(\wt u^R\varrho)=\varrho\Div(\wt u^R-\ol v-w).
\end{equation*}
Then integrating the above over $\R^n$ implies that, for any $t\in [0,T_1]$,
\begin{equation}\label{eq:loc-linear-mass-bound}
\|\varrho(t)\|_{L^1}\leq\|\varrho_0\|_{L^1}\exp\Big(C\int_0^t\big(1+c_1+\|w\|_{\mathfrak X}\big)\,\dd s\Big)\leq c_0e^{\mathscr P(c_1)t}\leq Cc_0.
\end{equation}
\end{proof}

Next, we improve the regularity of $\psi$ and establish its $D^3$-estimate.
\begin{lemma}\label{lem:loc-improve}
Let $\psi$ be the solution obtained in Lemma \ref{lem:loc-linearized-R}. Then, for any $t\in [0,T_2]$ with $T_2:=\min\{T_1,(1+e^{Cc_1}\mathscr{P}(c_1))^{-2}\}$,   
\begin{equation*} 
\|\nabla^3\psi(t)\|_{L^2} \leq Cc_0.
\end{equation*}
Moreover, $\nabla^3\psi\in C([0,T_2];L^2)$.
\end{lemma}
\begin{proof}
We divide the proof into two steps. We suppress the superscript $R$ of $(\varrho^R,w^R,\psi^R)$.

\smallskip
\textbf{1.} To derive the third-order estimate for $\psi$, we use the effective velocity
\begin{equation*}
w_{\mathrm e}:=w+(2\alpha+\beta)\psi,\qquad G:=\Div w_{\mathrm e},\qquad \cG:=\nabla G.
\end{equation*}

Add $(2\alpha+\beta)\times\eqref{eq:loc-linearized-R}_3$ to the $\eqref{eq:loc-linearized-R}_2$ and take $\nabla\Div$ to the resulting equality. By Lemma \ref{lem:loc-linearized-R}, we have $\mathcal{G}\in C([0,T];L^2)$ and we can show that
\begin{equation}\label{eq:loc-GG-equation}
\partial_t\mathcal{G}+\wt u^R\cdot\nabla \mathcal{G}=\mathcal{S} 
\end{equation}
holds in the sense of distributions, where $\mathcal{S}:=\cR_1+\cR_2-(\nabla\wt u^R)^\top\mathcal G$ and
\begin{equation*}
\begin{aligned}
\mathcal R_1&:=-\nabla\big(\nabla \wt u^R:(\nabla w_{\mathrm e})^\top\big)-(2\alpha+\beta)\nabla\Div((\nabla \wt u^R)^\top\psi),\\
\mathcal R_2&:= \nabla\Div\big(\wt\psi\cdot Q(\ol v+w)-w\cdot\nabla\ol v -K\gamma \wt \varrho^A\wt\psi\big).
\end{aligned}
\end{equation*}
From the initial assumption \eqref{ass-loc2}, it holds that $\mathcal{G}(0)=\nabla\Div w_0+(2\alpha+\beta)\nabla\Div \psi_0 \in H^1$.

Now, we use the differential quotients to improve the regularity of $\mathcal{G}$. For $|z|\neq 0$, define
\begin{equation*}
\mathrm{D}_z f(y):=\frac{f(y+z)-f(y)}{|z|}.
\end{equation*}
We claim that if the following estimate holds: there exists $a(t)\in L^2(0,T_1)$ such that
\begin{equation}\label{DzS}
\|\mathrm{D}_z\mathcal{S}(t)\|_{L^2}\leq \mathscr{P}(c_1)\|\mathrm{D}_z\mathcal{G}(t)\|_{L^2}+a(t)\qquad \text{for a.e. $t\in (0,T_1)$ and any $|z|>0$},
\end{equation}
then $\nabla\mathcal{G}\in C([0,T_1];L^2)$ and, for any $t\in [0,T_1]$,
\begin{equation}\label{guji-GG}
\|\nabla\mathcal{G}(t)\|_{L^2}\leq  Ce^{\mathscr{P}(c_1)t}\big(\|\nabla \mathcal{G}(0)\|_2+ \sqrt{t} \|a\|_{L^2(0,t)}\big). 
\end{equation}

Indeed, set $\mathscr{K}(z)=k_n(1+|z|^2)^{-\frac{n+3}{2}}$ with $k_n$ such that $\int_{\R^n} z_1^2\mathscr{K}(z)\,\mathrm{d}z=1$, and set $\mathscr{K}_\ell(z)=\ell^{-n}\mathscr{K}(\ell^{-1}z)$ for $\ell>0$. Then we have
\begin{equation}\label{prop-K}
|z||\nabla_z\log \mathscr{K}_\ell(z)|\leq n+3,\qquad \ell^{-2}\int_{\R^n}z_iz_j\mathscr{K}_\ell(z)\,\mathrm{d}z= \delta_{ij}.
\end{equation}
Next, for two independent  variables $y$ and $y^*$ in $\R^n$, define
\begin{equation}\label{def-U}
U_\ell(t,y,y^*)=\frac{\sqrt{\mathscr{K}_\ell(y^*-y)}}{\ell}\big(\mathcal{G}(t,y^*)-\mathcal{G}(t,y)\big).
\end{equation}
Clearly, $U_\ell\in C([0,T];L^2_{y,y^*})$ for each $\ell>0$ due to Lemma \ref{lem:loc-linearized-R}, and the equation for $U_\ell$ in view of \eqref{eq:loc-GG-equation} can be written as 
\begin{equation}\label{eq-Ul}
\partial_tU_\ell+\wt u^R(t,y)\cdot\nabla_y U_\ell+\wt u^R(t,y^*)\cdot\nabla_{y^*} U_\ell=V_\ell+q_\ell U_\ell,
\end{equation}
where $V_\ell$ is defined in the same way as \eqref{def-U} with $\mathcal{G}$ replaced by $\mathcal{S}$, and \begin{equation*}
q_\ell=q_\ell(t,y,y^*)=\frac{1}{2}\big(\wt u^R(t,y^*)-\wt u^R(t,y)\big)\cdot\nabla_{y^*}\log \mathscr{K}_\ell(y^*-y).
\end{equation*}
It follows from \eqref{eq:loc-background-cutoff-bounds}, \eqref{youjie}, \eqref{DzS}, and \eqref{prop-K} that
\begin{equation}\label{qV}
\begin{aligned}
|q_\ell(t,y,y^*)|&\leq \frac{1}{2}\frac{|\wt u^R(t,y^*)-\wt u^R(t,y)|}{|y^*-y|}|y^*-y||\nabla_{y^*}\log \mathscr{K}_\ell(y^*-y)| \leq \mathscr{P}(c_1),\\
\|V_\ell(t)\|_{L^2_{y,y^*}}&\leq \mathscr{P}(c_1)\|U_\ell(t)\|_{L^2_{y,y^*}}+\sqrt n a(t). 
\end{aligned}
\end{equation}

Hence, applying Lemma \ref{lem:cutoff-transport-ibp} to \eqref{eq-Ul} (with $p=2$), we obtain from \eqref{qV} and the H\"older and Young inequalities that, for a.e. $t\in (0,T_1)$,
\begin{equation*}
\frac{\mathrm{d}}{\mathrm{d}t}\|U_\ell\|_{L^2_{y,y^*}}^2\leq  \mathscr{P}(c_1)\|U_\ell\|_{L^2_{y,y^*}}^2+C a(t)\|U_\ell\|_{L^2_{y,y^*}}. 
\end{equation*}
Multiply the above by $\frac{1}{2}(\|U_\ell\|_{L^2_{y,y^*}}^2+\iota)^{-\frac{1}{2}}$ and then let $\iota\to 0$. Then it follows from the Gr\"onwall inequality that
\begin{equation}\label{pre-claim}
\|U_\ell(t)\|_{L^2_{y,y^*}}\leq Ce^{\mathscr{P}(c_1)t}\big(\|U_\ell(0)\|_{L^2_{y,y^*}}+\sqrt{t}\|a\|_{L^2(0,t)}\big).
\end{equation}
Notice that the Plancherel formula implies 
\begin{equation*}
\|U_\ell(t)\|_{L^2_{y,y^*}}^2=\int_{\R^n}\int_{\R^n}\frac{\mathscr{K}_\ell(y^*-y)}{\ell^2}|\mathcal{G}(t,y^*)-\mathcal{G}(t,y)|^2\,\mathrm{d}y\mathrm{d}y^*=\int_{\R^n} m_\ell(\xi)|\hat\cG(t,\xi)|^2\,\mathrm{d}\xi,
\end{equation*}
where $\hat\cG(t,\xi)$ denotes the Fourier transform of $\cG(t,y)$ and 
\begin{equation*}
m_\ell(\xi)=\int_{\R^n} \mathscr{K}(z)\frac{|e^{i\ell z\cdot\xi}-1|^2}{\ell^2}\,\mathrm{d}z.
\end{equation*}
From \eqref{prop-K}, it follows that $m_\ell(\xi)\to |\xi|^2$ as $\ell\to 0$ and $m_\ell(\xi)\leq |\xi|^2$ for any $\ell >0$. Thus, we have $\|U_\ell(0)\|_{L^2_{y,y^*}}\leq \|\nabla\mathcal{G}(0)\|_{L^2}$ for $\ell>0$ and we can obtain from Lemma \ref{lem:fatou} that, for each $t\in [0,T_1]$,  $\|\nabla\mathcal{G}(t)\|_{L^2}\leq \liminf_{\ell\to 0}\|U_\ell(t)\|_{L^2_{y,y^*}}$. Hence, letting $\ell\to 0$ in \eqref{pre-claim} proves \eqref{guji-GG}.

\smallskip
\textbf{2. Improve the regularity.} We now prove that \eqref{DzS} holds. First, it follows from \eqref{eq:loc-background-cutoff-bounds} and \eqref{youjie} and Lemma \ref{lem:loc-est-low} that
\begin{equation}\label{D1}
\begin{aligned}
\big\|\mathrm{D}_z\big((\nabla\wt u^R)^\top\mathcal G\big)\|_{L^2}&\leq C\big(\|\nabla^2\wt u^R\|_{L^\infty}\|\cG\|_{L^2}+\|\nabla \wt u^R\|_{L^\infty}\|\mathrm{D}_z\cG\|_{L^2}\big)\\
&\leq  \mathscr P(c_1) \big(\|\mathrm{D}_z\cG\|_{L^2}+\|\nabla^2\wt w\|_{H^2}+1\big).
\end{aligned}
\end{equation}
 
Next, it follows from $\curl\psi=0$, $\mathrm{D}_z\nabla=\nabla \mathrm{D}_z$, and Lemma \ref{lem:div-curl} that
\begin{equation}\label{1-2}
\|\mathrm{D}_z\nabla^2w_{\rm e}\|_{L^2}\leq C\big(\|\mathrm{D}_z\cG\|_{L^2}+\|\nabla^3w\|_{L^2}\big)
\end{equation}
Hence, for $\cR_1$, we obtain from  \eqref{eq:loc-X-embedding}, \eqref{eq:loc-background-cutoff-bounds}, \eqref{youjie}, \eqref{guodu-psi}, \eqref{1-2}, $w_{\rm e}=w+(2\alpha+\beta)\psi$, Lemma \ref{lem:loc-est-low}, and the H\"older and Young inequalities that
\begin{equation}\label{D2}
\begin{aligned}
\|\mathrm{D}_z\cR_1\|_{L^2}&\leq  C \|\nabla\wt u^R\|_{L^\infty}\big(\|\mathrm{D}_z\nabla^2w_{\rm e}\|_{L^2}+\|\nabla^3w\|_{L^2}\big)+C\|\nabla^2\wt u^R\|_{L^\infty} \|\nabla^2(w,\psi)\|_{L^2}\\
&\quad +C\|\nabla^3\wt u^R\|_{L^3}\|\nabla(w,\psi)\|_{L^6}+C\|\nabla^4\wt u^R\|_{L^2}\|\psi\|_{L^\infty}\\
&\leq \mathscr{P}(c_1)\big(\|\mathrm{D}_z\cG\|_{L^2}+\|\nabla^2\wt w\|_{H^2}+1\big).
\end{aligned}
\end{equation}
For the estimate of $\cR_2$, additionally using \eqref{lianshi-rho}, we can similarly obtain
\begin{equation}\label{D3}
\begin{aligned}
\|\mathrm{D}_z\cR_2\|_{L^2}&\leq e^{Cc_1}\mathscr{P}(c_1)\big(\|\nabla^2 w\|_{H^2}+1\big)
\end{aligned}
\end{equation}

Collecting \eqref{D1} and \eqref{D2}--\eqref{D3}, we arrive at
\begin{equation*}
\|\mathrm{D}_z\cS\|_{L^2}\leq \mathscr{P}(c_1)\|\mathrm{D}_z\cG\|_{L^2}+ a(t) 
\end{equation*}
with $a(t):=e^{Cc_1}\mathscr{P}(c_1)\big(\|\nabla^2 w\|_{H^2}+\|\nabla^2\wt w\|_{H^2}+1\big)\in L^2(0,T_1)$ satisfying
\begin{equation}\label{jifen-a}
\|a\|_{L^2(0,t)}\leq e^{Cc_1}\mathscr{P}(c_1)\sqrt{1+t}.
\end{equation}
Hence \eqref{DzS} holds. Now, plug \eqref{jifen-a} into \eqref{guji-GG}. Then we obtain that, for $t\in [0,T_2]$ with $T_2:=\min\{T_1,(1+e^{Cc_1}\mathscr{P}(c_1))^{-2}\}$,
\begin{equation*} 
\|\nabla\mathcal{G}(t)\|_{L^2}\leq  Ce^{\mathscr{P}(c_1)t}\big(\|\nabla \mathcal{G}(0)\|_2+ e^{Cc_1}\mathscr{P}(c_1)(t^\frac{1}{2}+t)\big)\leq Cc_0. 
\end{equation*}

Finally, the above estimate, combined with \eqref{DzS} and \eqref{jifen-a}, implies $\nabla\cS\in L^1([0,T_2];L^2)$. Thus it follows from Lemma \ref{lem:cutoff-transport-ibp} that $\nabla\cG\in C([0,T_2];L^2)$. The $L^2$-estimate and time continuity for $\nabla^3\psi$ follow from the definition of $\cG$,  Lemmas \ref{lem:loc-est-low} and \ref{lem:div-curl}, and $\nabla^3w \in C([0,T_2];L^2)$.
\end{proof}

Combining Lemmas \ref{lem:loc-est-low}--\ref{lem:loc-improve} leads to
\begin{equation*} 
\big(\|\varrho^R\|_{L^1}^2+ \|(w^R,\psi^R)\|_{\mathfrak X}^2\big)(t)+\int_0^{t}\|\nabla^2w^R\|_{H^2}^2\,\dd s\leq Cc_0^2
\end{equation*}
for $0\leq t\leq \min\{T^* ,(1+e^{Cc_1}\mathscr{P}(c_1))^{-2}\}$. Therefore, define $c_1$ and $T^*$ by 
\begin{equation}\label{def-ct}
c_1:=\sqrt{C}c_0 ,\qquad T^*:=\min\{T, (1+e^{Cc_1}\mathscr{P}(c_1))^{-2}\}.
\end{equation}
Then we obtain
\begin{equation}\label{close-est}
\sup_{0\leq t\leq T^*}\big(\|\varrho^R\|_{L^1}^2+ \|(w^R,\psi^R)\|_{\mathfrak X}^2\big)(t)+\int_0^{T^*}\|\nabla^2w^R\|_{H^2}^2\,\dd s\leq c_1^2
\end{equation}

In conclusion, given fixed $(c_0,T)$, there exist positive constants $(c_1,T^*)$, depending solely on $(c_0,T,C)$, such that if \eqref{eq:loc-linear-coefficient-ball} holds for $(\wt \varrho,\wt w,\wt\psi)$, then \eqref{close-est} holds for the solution to \eqref{eq:loc-linearized-R} in $[0,T^*]\times \R^n$. Moreover, $(c_1,T^*)$ are all independent of $R\geq 1$.

\subsection{Passing to the limit as \texorpdfstring{$R\to\infty$}{}}
Due to the uniform estimate \eqref{close-est}, we can solve the following problem: set $\wt u:=\ol v+\wt w$,
\begin{equation}\label{eq:loc-linearized-system}
\begin{cases}
\partial_t \varrho+\wt u\cdot\nabla \varrho+\varrho\Div(\ol v+w)=0,\\
\partial_t w+\wt u\cdot\nabla w+w\cdot\nabla\ol v+Lw
=\wt\psi\cdot Q(w)-L\ol v+\wt\psi\cdot Q(\ol v)-K\gamma\wt \varrho^A\wt\psi,\\
\partial_t\psi+\wt u\cdot\nabla\psi+(\nabla \wt u)^\top\psi+\nabla\Div(\ol v+w)=0,\\
(\varrho,w,\psi)|_{t=0}=(\varrho_0,w_0,\psi_0=\nabla\log\varrho_0).
\end{cases}
\end{equation}

\begin{lemma}\label{lem:loc-linearized}
Let \eqref{al-be}--\eqref{ass-loc2} hold and let $\ol v$ satisfy Proposition \ref{ass:bg}. Assume \eqref{eq:loc-linear-wbar-class} and \eqref{eq:loc-linear-coefficient-ball}. Then problem \eqref{eq:loc-linearized-system} has a unique solution on $[0,T^*]\times\R^n$ such that
\begin{equation*}
\varrho>0,\qquad \varrho\in C([0,T^*];L^1) ,\qquad (w,\psi)\in C([0,T^*];\mathfrak X),\qquad \nabla^2w\in L^2([0,T^*];H^2).
\end{equation*}
Moreover, $\nabla\log \varrho(t,y)= \psi(t,y)$ for $(t,y)\in [0,T^*]\times \R^n$ and $(\varrho,w,\psi)$ satisfy \eqref{close-est}, that is,
\begin{equation}\label{close-est2}
\sup_{0\leq t\leq T^*}\big(\|\varrho\|_{L^1}^2+ \|(w,\psi)\|_{\mathfrak X}^2\big)(t)+\int_0^{T^*}\|\nabla^2w\|_{H^2}^2\,\dd s\leq c_1^2.
\end{equation} 
\end{lemma}
\begin{proof}
We divide the proof into four steps.

\smallskip
\textbf{1. Passage to the limit as $R\to\infty$.}
Let $(\varrho^R,w^R,\psi^R)$ be the solutions obtained in Lemma \ref{lem:loc-linearized-R}.
By \eqref{close-est} and the derivation of \eqref{youjie}, applied with $(\wt\varrho,\wt\psi)$ replaced by $(\varrho^R,\psi^R)$, the densities $\varrho^R$ are uniformly bounded in $L^\infty([0,T^*]\times\R^n)$. Using $\nabla\varrho^R=\varrho^R\psi^R$, \eqref{eq:loc-X-embedding}, and \eqref{close-est}, we obtain, for every $M>0$,
\begin{equation*}
\sup_{R\geq1}\sup_{0\leq t\leq T^*}\big(\|\varrho^R(t)\|_{H^4(B_M)}+\|(w^R,\psi^R)(t)\|_{H^3(B_M)}\big)\leq C_M.
\end{equation*}
where $C_M>0$ depends only on $(C,M,c_1)$ and is independent of $R$. Consequently, it follows from \eqref{eq:loc-background-cutoff-bounds}--\eqref{eq:loc-linearized-R} and \eqref{eq:loc-linear-coefficient-ball} that
\begin{equation*}
\sup_{R\geq1}\Big(\sup_{0\leq t\leq T^*}\|\partial_t\varrho^R(t)\|_{H^2(B_M)}+\int_0^{T^*}\|(\partial_t w^R,\partial_t\psi^R)\|_{H^1(B_M)}^2\,\mathrm{d}t\Big)\leq C_M.
\end{equation*}
Thus Lemma \ref{lem:aubin-lions-simon} yields a diagonal subsequence such that, for every $M>0$,
\begin{equation*}
\varrho^R\to\varrho\quad\text{in }C([0,T^*];H^3(B_M)),\qquad (w^R,\psi^R)\to(w,\psi)\quad\text{in }C([0,T^*];H^2(B_M)).
\end{equation*}
Since $\ol v^R=\ol v$ on $B_M$ for $R\geq M$, take the limit as $R\to\infty$ in \eqref{eq:loc-linearized-R} gives \eqref{eq:loc-linearized-system} with the prescribed initial data. The same convergence preserves $\nabla\varrho=\varrho\psi$, and the limit $(\varrho,w,\psi)$ satisfies \eqref{close-est2} due to the weak lower semicontinuity and Lemma \ref{lem:fatou}.

\smallskip
\textbf{2. Positivity and continuity of $\varrho$.}
Proposition \ref{ass:bg}, \eqref{eq:loc-X-embedding}, and \eqref{eq:loc-linear-coefficient-ball} imply that $\wt u=\ol v+\wt w\in W^{1,\infty}_{\rm loc}$ has at most linear growth.
Let $\wt\eta(t;y)$ be the flow map generated by $\wt u$ with $\wt\eta(0;y)=y$.
Applying \eqref{eq:loc-linearized-h-formula} with $(\wt u^R,w^R)$ replaced by $(\wt u,w)$, we obtain
\begin{equation}\label{cha-for}
\varrho(t,\wt\eta(t;y))=\varrho_0(y)\exp\Big(-\int_0^t\Div(\ol v+w)(s,\wt\eta(s;y))\,\dd s\Big)>0.
\end{equation}
Hence, the characteristic argument following \eqref{eq:loc-linearized-h-formula}, with
$(\wt u^R,w^R)$ replaced by $(\wt u,w)$ on $[0,T^*]$, yields $\varrho\in C([0,T^*];L^1)$.

\smallskip
\textbf{3. Time continuity of $(w,\psi)$.} First, write $\eqref{eq:loc-linearized-system}_2$--$\eqref{eq:loc-linearized-system}_3$ as
\begin{equation*}
\partial_t w+\wt u\cdot\nabla w=\cS_w,\qquad \partial_t\psi+\wt u\cdot\nabla\psi=\cS_\psi
\end{equation*}
with $(\cS_w,\cS_\psi)$ naturally defined. By Proposition \ref{ass:bg}, \eqref{eq:loc-X-embedding}, \eqref{eq:loc-linear-coefficient-ball}, \eqref{close-est2}, and the estimates used in \eqref{eq:loc-Y-estimate}, we can show that $(\cS_w,\cS_\psi)\in L^1([0,T^*];L^6)$ and $\cS_\psi \in L^1(0,T^*;D^1\cap D^2)$. Thus, applying Lemma \ref{lem:cutoff-transport-ibp} with $p=6$ and $p=2$, respectively, yields $(w,\psi)\in C([0,T^*];L^6)$ and $\nabla\psi\in C([0,T^*];H^1)$. Next, repeat the differentiated energy argument \eqref{dt-w1}--\eqref{eq:loc-W-estimate} with $\wt u^R$ replaced by $\wt u$. Their time-integrable right-hand sides show that $t\mapsto\|\nabla w(t)\|_{H^2}^2$ is continuous. This, combined with \eqref{close-est2}, gives $\nabla w\in C([0,T^*];H^2)$. 

To recover the third derivatives of $\psi$, set $\mathcal G:=\nabla\Div(w+(2\alpha+\beta)\psi)$ as in Lemma \ref{lem:loc-improve}.
It satisfies \eqref{eq:loc-GG-equation} with $\wt u^R$ replaced by $\wt u$, that is,
\begin{equation}\label{eq:loc-GG2-equation}
\partial_t\mathcal{G}+\wt u \cdot\nabla \mathcal{G}=\mathcal{S}, 
\end{equation}
where $\cS$ is defined in the same way as that in Lemma \ref{lem:loc-improve} with $R$ omitted. The source estimates in Step 2 of the proof of Lemma \ref{lem:loc-improve}, together with \eqref{eq:loc-linear-coefficient-ball} and \eqref{close-est}, give
\begin{equation}\label{SSS}
\|\nabla\mathcal S(t)\|_{L^2}\leq e^{Cc_1}\mathscr P(c_1)\big(1+\|\nabla^2w(t)\|_{H^2}+\|\nabla^2\wt w(t)\|_{H^2}\big).
\end{equation}
Hence $\nabla\mathcal S\in L^2([0,T^*];L^2)$. Differentiate \eqref{eq:loc-GG2-equation} and then apply Lemma \ref{lem:cutoff-transport-ibp} with $p=2$ to the resulting equality. Then we derive that $\nabla\mathcal G\in C([0,T^*];L^2)$. Since $\curl\psi=0$, it follows from Lemma \ref{lem:div-curl} that $\nabla^3\psi\in C([0,T^*];L^2)$. Thus, $(w,\psi)\in C([0,T^*];\mathfrak X)$.

\smallskip
\textbf{4. Uniqueness.}
Let $(\varrho_i,w_i,\psi_i)$ ($i=1,2$) be two solutions of \eqref{eq:loc-linearized-system} with the stated regularity and initial data. Set $\wh w:=w_1-w_2$. The argument of \eqref{eq:loc-W-estimate}, applied to the homogeneous equation for $\wh w$, gives
\begin{equation*}
\frac{\dd}{\dd t}\|\wh w\|_{\mathfrak X}^2+\alpha\|\nabla^2\wh w\|_{H^2}^2\leq e^{Cc_1}\mathscr P(c_1)\|\wh w\|_{\mathfrak X}^2\qquad \text{with $\wh w(0)=0$}.
\end{equation*}
Thus, it follows from the Gr\"onwall inequality that $w_1=w_2$. Finally, \eqref{cha-for} yields $\varrho_1=\varrho_2$ and Lemma \ref{lem:cutoff-transport-ibp} with $p=6$, applied to the difference of $\eqref{eq:loc-linearized-system}_3$, then gives $\psi_1=\psi_2$.
\end{proof}

\subsection{Picard iteration}\label{sub-picard}

We start the iteration with the solution of a linear parabolic problem:
\begin{equation*}
\partial_t w^0-\Delta w^0=0,\qquad w^0(0)=w_0,\qquad \varrho^0(t)=\varrho_0,\qquad\psi^0(t)=\psi_0.
\end{equation*}
The standard well-posedness theory of the linear parabolic equations implies that there exists a unique $w^0$ satisfying $w^0\in C([0,\infty);\mathfrak X)$ and $\nabla^2w^0\in L^2([0,\infty);H^2)$. Moreover, for $T>0$, 
\begin{equation}\label{738}
\sup_{0\leq t\leq T}\big(\|\varrho^0\|_{L^1}^2+\|(w^0,\psi^0)\|_{\mathfrak X}^2\big)(t)+\int_0^{T}\|\nabla^2w^0\|_{H^2}^2\,\dd t\leq C\big(\|\varrho_0\|_{L^1}^2+\|(w_0,\psi_0)\|_{\mathfrak X}^2\big)\leq Cc_0^2.
\end{equation}
Clearly, $\varrho^0>0$ and $\psi^0=\nabla\log\varrho^0$. Then we choose $c_1$ and $T^*$ in the same way as \eqref{def-ct}, so that the norms of $(\varrho^0,w^0,\psi^0)$ stated in \eqref{738} are bounded by $c_1^2$ on times interval $[0,T^*]$.

For $k\geq0$, let $u^k:=\ol v+w^k$ and define $(\varrho^{k+1},w^{k+1},\psi^{k+1})$ by
\begin{equation}\label{eq:loc-picard-system}
\begin{cases}
\partial_t \varrho^{k+1}+u^k\cdot\nabla \varrho^{k+1}+\varrho^{k+1}\Div(\ol v+w^{k+1})=0,\\
\partial_t w^{k+1}+u^k\cdot\nabla w^{k+1}+w^{k+1}\cdot\nabla\ol v+Lw^{k+1}\\
\qquad=\psi^k\cdot Q(w^{k+1})-L\ol v+\psi^k\cdot Q(\ol v)-K\gamma (\varrho^k)^A\psi^k,\\
\partial_t\psi^{k+1}+u^k\cdot\nabla\psi^{k+1}+(\nabla u^k)^\top\psi^{k+1}+\nabla\Div(\ol v+w^{k+1})=0,\\
(\varrho^{k+1},w^{k+1},\psi^{k+1})|_{t=0}=(\varrho_0,w_0,\psi_0).
\end{cases}
\end{equation}
We repetitively apply Lemma \ref{lem:loc-linearized} with $(\wt \varrho,\wt w,\wt\psi)=(\varrho^k,w^k,\psi^k)$ to construct the approximate sequences $(\varrho^k,w^k,\psi^k)$ on $[0,T^*]\times \R^n$. The choice of $(c_1,T^*)$ closes the induction and yields
\begin{equation}\label{eq:loc-picard-uniform-bound}
\sup_{k\geq0}\Big(\sup_{0\leq t\leq T^*}\big(\|\varrho^k\|_{L^1}^2+ \|(w^k,\psi^k)\|_{\mathfrak X}^2\big)(t)+\int_0^{T^*}\|\nabla^2w^k\|_{H^2}^2\,\dd t\Big)\leq c_1^2.
\end{equation}
Moreover, every $k\geq 0$, $\varrho^k>0$ and $\psi^k=\nabla\log\varrho^k$. In addition, by \eqref{eq:loc-picard-uniform-bound} and the derivation of \eqref{youjie}, applied with $(\wt\varrho,\wt\psi)$ replaced by $(\varrho^{k},\psi^{k})$, we have
\begin{equation}\label{youjie-rho}
\sup_{k\geq0} \sup_{0\leq t\leq T^*}\|\varrho^k(t)\|_{L^\infty}\leq e^{Cc_1}\mathscr{P}(c_1).
\end{equation}

\subsection{Convergence of the approximate sequences} For $k\geq0$, write 
\begin{equation*}
\wh\theta^{k+1}:=\log \frac{\varrho^{k+1}}{\varrho^k},\qquad \wh w^{k+1}:=w^{k+1}-w^k,\qquad \wh\psi^{k+1}:=\psi^{k+1}-\psi^k=\nabla\wh\theta^{k+1}.
\end{equation*}
For $k\geq1$, subtracting two consecutive systems in \eqref{eq:loc-picard-system} gives  
\begin{equation}\label{eq:loc-picard-differences}
\begin{cases}
\partial_t \wh\theta^{k+1}+u^k\cdot\nabla \wh\theta^{k+1} =-\wh w^k\cdot \psi^k- \Div \wh w^{k+1},\\
\partial_t \wh w^{k+1}+u^k\cdot\nabla \wh w^{k+1}+\wh w^{k+1}\cdot\nabla\ol v+L\wh w^{k+1}
=\psi^k\cdot Q(\wh w^{k+1})+\cS^k,\\
\partial_t \wh\psi^{k+1}+u^k\cdot\nabla \wh\psi^{k+1}+(\nabla u^k)^\top \wh\psi^{k+1}
=-\nabla\Div \wh w^{k+1}+\mathcal{T}^k,\\
(\wh\theta^{k+1},\wh w^{k+1},\wh\psi^{k+1})|_{t=0}=0,
\end{cases}
\end{equation}
where
\begin{align*}
\mathcal{S}^k&:=-\wh w^k\cdot\nabla w^k+\wh\psi^k\cdot Q(w^k)+\wh\psi^k\cdot Q(\ol v)-K\gamma\underline{ \big((\varrho^{k-1})^A(e^{A\wh\theta^k}-1)\psi^{k-1}+(\varrho^{k})^A\wh\psi^{k}\big)}_{:=\cP^k},\\
\mathcal{T}^k&:=-\wh w^k\cdot\nabla\psi^k-(\nabla \wh w^k)^\top\psi^k.
\end{align*}

Define
\begin{equation}\label{prepre}
\begin{aligned}
\mathrm{H}_k&:=\|\wh \theta^k\|_{L^\infty}^2,\qquad \mathrm{W}_k:=\|\wh w^k\|_{L^6}^2+\|\nabla \wh w^k\|_{H^1}^2,\\
\Psi_k&:=\|\wh\psi^k\|_{L^6}^2+\|\nabla \wh\psi^k\|_{L^2}^2, \qquad \mathrm{E}_k:=\mathrm{H}_k+\mathrm{W}_k+\Psi_k.
\end{aligned}
\end{equation}
By \eqref{eq:loc-picard-uniform-bound}, Proposition \ref{ass:bg}, and Lemmas \ref{lem:sobolev-appendix}--\ref{lem:GN-appendix}, the source terms satisfy
\begin{equation}\label{eq:loc-difference-sources}
\|(\cS^k,\mathcal{T}^k)\|_{L^6\cap D^1} \leq e^{Cc_1}\mathscr{P}(c_1)\sqrt{\mathrm{E}_k}\quad \text{for $k\geq 2$}.
\end{equation}

For brevity, we only give the calculation for $\cP^k$ in $\cS^k$; the remaining parts in $(\cS^k,\mathcal{T}^k)$ can be treated similarly. Indeed, we first deduce from \eqref{eq:loc-X-embedding}, \eqref{eq:loc-picard-uniform-bound}, the characteristic formula for $\eqref{eq:loc-picard-differences}_1$, and the definition of $T^*$ in \eqref{def-ct} that
\begin{equation}\label{youjie-theta}
\sup_{k\geq 2}\sup_{0\leq t\leq T^*}\|\wh\theta^k\|_{L^\infty}\leq C(c_1+c_1^2)T^*\leq Cc_1.
\end{equation}
Then \eqref{youjie-rho}, together with \eqref{youjie-theta}, implies
\begin{equation}\label{e-1}
\|e^{A\wh\theta^k}-1\|_{L^\infty}\leq A e^{A\|\wh\theta^k\|_{L^\infty}} \|\wh\theta^k\|_{L^\infty} \leq e^{Cc_1}\mathscr{P}(c_1)\sqrt{E_k}.
\end{equation}
As a consequence, we obtain from the above and \eqref{eq:loc-picard-uniform-bound}--\eqref{youjie-rho}  that
\begin{equation*} 
\|\cP^k\|_{L^6}\leq e^{Cc_1}\mathscr{P}(c_1)\sqrt{E_k}\|\psi^{k-1}\|_{L^6}+\|\varrho^{k}\|_{L^\infty}^A\|\wh\psi^k\|_{L^6} \leq e^{Cc_1}\mathscr{P}(c_1)\sqrt{E_k}.
\end{equation*}
To control the $D^1$-estimate of $\cP^k$, recall from the calculation of \eqref{need} that
\begin{equation}\label{l4l4}
\sup_{k\geq 0}\big\|(\varrho^k)^\frac{A}{2}\psi^k\|_{L^4}\leq C\sup_{k\geq 0}\|\varrho^{k}\|_{L^\infty}^\frac{A}{2}\|\nabla\psi^{k}\|_{L^2}^\frac{1}{2}\leq e^{Cc_1}\mathscr{P}(c_1).
\end{equation}
Moreover, it follows from Lemma \ref{lem:GN-appendix} that
\begin{equation}\label{l5l5}
\|\wh\psi^k\|_{L^4}=\|\nabla\wh\theta^k\|_{L^4}\leq C\|\wh\theta^k\|_{L^\infty}^\frac{1}{2}\|\nabla^2\wh\theta^k\|_{L^2}^\frac{1}{2}=C\|\wh\theta^k\|_{L^\infty}^\frac{1}{2}\|\nabla\wh\psi^k\|_{L^2}^\frac{1}{2}\leq C\sqrt{\mathrm{E}_k}.
\end{equation}
Consequently, we obtain from \eqref{eq:loc-picard-uniform-bound}--\eqref{youjie-rho} and \eqref{e-1}--\eqref{l5l5} that
\begin{equation*}
\begin{aligned}
\|\nabla\cP^k\|_{L^2}&\leq C\|\varrho^{k}\|_{L^\infty}^A\|\nabla\wh\psi^{k}\|_{L^2} +C\|e^{A\wh\theta^k}\!\!-1\|_{L^\infty}\big(\big\|(\varrho^{k-1})^\frac{A}{2} \psi^{k-1} \big\|_{L^4}^2+\|\varrho^{k-1}\|_{L^\infty}^A\|\nabla\psi^{k-1}\|_{L^2}\big)\\
&\quad +C\big(\|e^{A\wh\theta^k}\|_{L^\infty}\|\varrho^{k-1}\|_{L^\infty}^\frac{A}{2}\big\|(\varrho^{k-1})^\frac{A}{2} \psi^{k-1} \big\|_{L^4}+\|\varrho^{k}\|_{L^\infty}^\frac{A}{2}\big\|(\varrho^{k})^\frac{A}{2} \psi^{k} \big\|_{L^4}\big) \|\wh\psi^k\|_{L^4}\\
&\leq e^{Cc_1}\mathscr{P}(c_1)\sqrt{E_k}.
\end{aligned}
\end{equation*}

Now, we estimate $(\wh\theta^{k+1},\wh w^{k+1},\wh\psi^{k+1})$. First, for $L^6$-estimate of $\wh w^{k+1}$, using a similar argument as \eqref{dt-w0} and $\|L\wh w^{k+1}\|_{L^6}\leq C\|\nabla^2\wh w^{k+1}\|_{H^1}$, we obtain from \eqref{eq:loc-picard-uniform-bound}--\eqref{youjie-rho}, \eqref{eq:loc-difference-sources}, Lemma \ref{lem:cutoff-transport-ibp}, and the H\"older inequality that that
\begin{equation*} 
\frac{\dd}{\dd t}\|\wh w^{k+1}\|_{L^6} \leq e^{Cc_1}\mathscr{P}(c_1)\big(\sqrt{\mathrm{W}_{k+1}}+\sqrt{\mathrm{E}_k}+\|\nabla^2\wh w^{k+1}\|_{H^1}\big).
\end{equation*}
Hence, integrating the above over $[0,t]$ yields that, for any $t\in [0,T^*]$,
\begin{equation}\label{de-hat-w-l6}
\begin{aligned}
\|\wh w^{k+1}\|_{L^6}^2& \leq e^{Cc_1}\mathscr{P}(c_1) \Big(\int_0^t \big(\sqrt{\mathrm{W}_{k+1}}+\sqrt{\mathrm{E}_k}+\|\nabla^2\wh w^{k+1}\|_{H^1}\big)\,\mathrm{d}s\Big)^2\\
&\leq e^{Cc_1}\mathscr{P}(c_1)\Big(t^2\sup_{0\leq s\leq t}(\mathrm{W}_{k+1} + \mathrm{E}_k)(s)+  t \int_0^t\|\nabla^2\wh w^{k+1}\|_{H^1}^2 \,\mathrm{d}s\Big).
\end{aligned}
\end{equation}
For $1\leq|\sigma|\leq 2$, apply $\partial^\sigma$ to $\eqref{eq:loc-picard-differences}_2$, multiply by $2\partial^\sigma \wh w^{k+1}$, and integrate over $\R^n$. Then, after summing over $1\leq|\sigma|\leq 2$, we can additionally use Lemma \ref{lemma-commutator} to obtain
\begin{equation}\label{eq:loc-difference-velocity-gradient}
\frac{\dd}{\dd t}\|\nabla\wh w^{k+1}\|_{H^1}^2+\alpha \|\nabla^2\wh w^{k+1}\|_{H^1}^2\leq e^{Cc_1}\mathscr{P}(c_1)(\mathrm{W}_{k+1}+\mathrm{E}_k),
\end{equation}
where, when $|\sigma|=2$, we also used integration by parts for the integral involving $\cS^k$:
\begin{equation*}
\Big|\int \partial^\sigma\cS^k\cdot \partial^\sigma \wh w^{k+1}\Big|\leq C\|\nabla\cS^k\|_{L^2}\|\nabla^3\wh w^{k+1}\|_{L^2}\leq C\|\nabla\cS^k\|_{L^2}^2+\frac{\alpha}{100}\|\nabla^3\wh w^{k+1}\|_{L^2}^2.
\end{equation*}
Integrating \eqref{eq:loc-difference-velocity-gradient} over $[0,t]$ yields that, for any $t\in [0,T^*]$,
\begin{equation}\label{de-hat-w-l2}
\begin{aligned}
\|\nabla\wh w^{k+1}\|_{H^1}^2+\alpha\int_0^t \|\nabla^2\wh w^{k+1}\|_{H^1}^2\,\mathrm{d}s& \leq e^{Cc_1}\mathscr{P}(c_1)t \sup_{0\leq s\leq t}(\mathrm{W}_{k+1} + \mathrm{E}_k)(s).
\end{aligned}
\end{equation}

We next estimate $\wh\psi^{k+1}$ in $L^6\cap D^1$. This can be derived similarly to \eqref{eq:loc-Y-estimate} and the above calculations. Thus, based on the following inequality:
\begin{equation*}
\|\nabla\Div\wh w^{k+1}\|_{L^6}+\|\nabla^2\Div \wh w^{k+1}\|_{L^2}\leq C\|\nabla^2\wh w^{k+1}\|_{H^1},
\end{equation*}
we can obtain from Lemma \ref{lem:cutoff-transport-ibp} and \eqref{eq:loc-difference-sources} that, for any $t\in [0,T^*]$,
\begin{equation}\label{eq:loc-difference-psi-bound}
\begin{aligned}
\sup_{0\leq s\leq t}\Psi_{k+1}(s)&\leq  \mathscr{P}(c_1)\Big(\int_0^t\big(\sqrt{\Psi_{k+1}}+\sqrt{\mathrm{E}_k}+\|\nabla^2\wh w^{k+1}\|_{H^1}\big)\,\dd s\Big)^2\\
&\leq  \mathscr{P}(c_1)\Big(t^2\sup_{0\leq s\leq t}(\Psi_{k+1}+\mathrm{E}_k)(s)+ t \int_0^t \|\nabla^2\wh w^{k+1}\|_{H^1}^2 \,\dd s\Big).
\end{aligned}
\end{equation}

Finally, for $L^\infty$-estimate of $\wh \theta^k$, apply the characteristic argument to $\eqref{eq:loc-picard-differences}_1$ gives
\begin{equation}\label{eq:loc-difference-h-bound}
\sup_{0\leq s\leq t}\mathrm{H}_{k+1}(s)\leq \mathscr{P}(c_1)\Big(t^2\sup_{0\leq s\leq t}(\mathrm{W}_{k+1}+\mathrm{W}_{k})(s)+t\int_0^t\|\nabla^2\wh w^{k+1}\|_{H^1}^2\,\mathrm{d}s\Big).
\end{equation}

Thus, collecting \eqref{de-hat-w-l6} and \eqref{de-hat-w-l2}--\eqref{eq:loc-difference-h-bound}, we obtain that, for any $t\in [0,T^*]$,
\begin{equation*}
\begin{aligned}
&\sup_{0\leq s\leq t}\mathrm{E}_{k+1}(s)+\alpha\int_0^t\|\nabla^2\wh w^{k+1}\|_{H^1}^2\,\dd s\\
&\leq e^{Cc_1}\mathscr{P}(c_1) (t^2+t)\sup_{0\leq s\leq t}(\mathrm{E}_{k+1} + \mathrm{E}_k)(s)+  e^{Cc_1}\mathscr{P}(c_1)t \int_0^t\|\nabla^2\wh w^{k+1}\|_{H^1}^2 \,\mathrm{d}s 
\end{aligned}
\end{equation*}
Choose $T_*\in (0,T^*)$ sufficiently small such that
\begin{equation*}
T_*\leq 1 \quad \text{and} \quad  e^{Cc_1}\mathscr{P}(c_1) T_*\leq \min\Big\{\frac{1}{10},\frac{\alpha}{5}\Big\},
\end{equation*}
we arrive at, for any $0\leq t\leq T_*$,
\begin{equation}\label{eq:loc-picard-contraction}
\mathcal U_{k+1}(t)\leq \frac{5}{2}e^{Cc_1}\mathscr{P}(c_1)t\mathcal U_k(t)\leq\frac14\mathcal U_k(t)\qquad\text{for $k\geq 2$}.
\end{equation}
where
\begin{equation*}
\mathcal U_k(t):=\sup_{0\leq s\leq t}\mathrm{E}_k(s)+\alpha\int_0^t\|\nabla^2\wh w^{k}\|_{H^1}^2\,\dd s.
\end{equation*}
Since $\mathcal U_2(T_*)<\infty$ due to \eqref{eq:loc-picard-uniform-bound} and \eqref{youjie-theta}, it follows from \eqref{eq:loc-picard-contraction} that
\begin{equation}\label{qiuhe-U}
\sum_{k\geq2}\sqrt{\mathcal U_k(T_*)}<\infty.
\end{equation}
Moreover, the inequality $|a_1-a_2|\leq \max\{a_1,a_2\}\big|\log\frac{a_1}{a_2}\big|$ and \eqref{eq:loc-picard-uniform-bound} yield
\begin{equation}\label{qiuhe-U2}
\sup_{0\leq s\leq t}\|\varrho^{k}(s)-\varrho^{k-1}(s)\|_{L^1}\leq Cc_1\sup_{0\leq s\leq t}\|\wh\theta^k(s)\|_{L^\infty}\leq Cc_1\sqrt{\mathcal{U}_k(t)}.
\end{equation}
Hence, \eqref{qiuhe-U}--\eqref{qiuhe-U2} imply that the whole sequence converges, with
\begin{equation}\label{convergence}
\begin{aligned}
\varrho^k&\to \varrho\quad\text{in $C([0,T_*];L^1)$}, \hspace{2.7cm}\,\psi^k \to\psi  \quad \text{in } C([0,T_*];L^6\cap D^1),\\
w^k&\to w  \ \ \, \text{in } C([0,T_*];L^6\cap D^1\cap D^2), \qquad w^k \to w \quad \text{in } L^2([0,T_*];D^2\cap D^3).
\end{aligned}
\end{equation}

\subsection{Existence of the regular solutions}

By \eqref{eq:loc-picard-uniform-bound} and weak lower semicontinuity,
\begin{equation}\label{eq:loc-limit-bounds}
(w,\psi)\in L^\infty([0,T_*];\mathfrak X),\qquad \nabla^2w\in L^2([0,T_*];H^2).
\end{equation}
Moreover, \eqref{eq:loc-X-embedding}, \eqref{eq:loc-picard-uniform-bound}--\eqref{youjie-rho}, and $\nabla\varrho^k=\varrho^k\psi^k$ give a uniform bound for $\nabla\varrho^k$ in $L^\infty([0,T_*]\times\R^n)$.
Applying Lemma \ref{lem:GN-appendix} to the density differences and using \eqref{convergence}, we obtain $\varrho^k\to\varrho$ in $C([0,T_*];L^\infty)$.
Together with \eqref{eq:loc-picard-uniform-bound} and \eqref{convergence}, interpolation also gives
\begin{equation*}
(w^k,\psi^k)\to(w,\psi)\quad\text{in }C([0,T_*];H^2(B_M))\qquad\text{for every }M>0.
\end{equation*}
Since $A>0$, $(\varrho^k)^A\to\varrho^A$ in $C([0,T_*];L^\infty)$. We can therefore pass to the limit in \eqref{eq:loc-picard-system} and obtain $\eqref{eq:2.3}_1$--$\eqref{eq:2.3}_3$ with initial data $(\varrho_0,w_0,\psi_0)$ and $\nabla\varrho=\varrho\psi$.

Proposition \ref{ass:bg}, \eqref{eq:loc-X-embedding}, and \eqref{eq:loc-limit-bounds}, we can define the flow map $\eta(t;y)$ of $u:=\ol v+w$ with $\eta(0;y)=y$. The characteristic argument for \eqref{cha-for}, with $(\wt \eta,\wt u)$ replaced by $(\eta,u)$, yields
\begin{equation}\label{eq:loc-nonlinear-h-formula}
\varrho(t,\eta(t;y))=\varrho_0(y)\exp\Big(-\int_0^t\Div u(s,\eta(s;y))\,\dd s\Big)>0,
\end{equation}
and hence $\psi=\nabla\log\varrho$. The Jacobian equation and \eqref{eq:loc-nonlinear-h-formula} give $\big(\varrho(t,\eta)\det\nabla_y\eta\big)(t;y)=\varrho_0(y)$. Changing variables $\eta(t;y)\mapsto y$, we obtain $\|\varrho(t)\|_{L^1}=\|\varrho_0\|_{L^1}$ for $0\leq t\leq T_*$. 

We next apply the arguments in Step 3 of the proof of Lemma \ref{lem:loc-linearized}, with $(\wt\varrho,\wt w,\wt\psi)=(\varrho,w,\psi)$ and $\wt u=u$. In particular, the estimate \eqref{SSS} is controlled by $\nabla^2w\in L^2([0,T_*];H^2)$ in \eqref{eq:loc-limit-bounds}. Together with \eqref{convergence}, these arguments yield
\begin{equation}\label{eq:loc-final-regularity}
\varrho\in C([0,T_*];L^1\cap L^\infty),\qquad (w,\psi)\in C([0,T_*];\mathfrak X),\qquad \nabla^2w\in L^2([0,T_*];H^2).
\end{equation}
Since $A>0$, \eqref{eq:loc-final-regularity} implies $\varrho^{\frac{A}{2}}\nabla^2\psi\in C([0,T_*];L^2)$.
Thus $(\varrho,w,\psi)$ satisfies Definition \ref{def:2.1} with the initial data in \eqref{ass-loc}.

\subsection{Uniqueness of the regular solutions}

Let $(\varrho_i,w_i,\psi_i)$, $i=1,2$, be two regular solutions with the same initial data on $[0,T_*]$.
By Definition \ref{def:2.1}, $(w_i,\psi_i)\in C([0,T_*];\mathfrak X)$. The derivation of \eqref{youjie-rho}, applied to $(\varrho_i,\psi_i)$, also gives uniform upper bounds for $\varrho_i$. Set
\begin{equation*}
\wh\theta:=\log\frac{\varrho_1}{\varrho_2},\qquad \wh w:=w_1-w_2,\qquad \wh\psi:=\psi_1-\psi_2=\nabla\wh\theta,\qquad u_i:=\ol v+w_i.
\end{equation*}
Subtracting the two systems, as in \eqref{eq:loc-picard-differences}, gives
\begin{equation}\label{eq:loc-uniqueness-differences}
\begin{cases}
\partial_t\wh\theta+u_1\cdot\nabla\wh\theta=-\wh w\cdot\psi_2-\Div\wh w,\\
\partial_t\wh w+u_1\cdot\nabla\wh w+\wh w\cdot\nabla\ol v+L\wh w=\psi_1\cdot Q(\wh w)+\mathcal S^*,\\
\partial_t\wh\psi+u_1\cdot\nabla\wh\psi+(\nabla u_1)^\top\wh\psi=-\nabla\Div\wh w+\mathcal T^*,\\
(\wh\theta,\wh w,\wh\psi)|_{t=0}=0,
\end{cases}
\end{equation}
where
\begin{equation*}
\begin{aligned}
\mathcal S^*&:=-\wh w\cdot\nabla w_2+\wh\psi\cdot Q(\ol v+w_2)-K\gamma\big(\varrho_2^A(e^{A\wh\theta}-1)\psi_2+\varrho_1^A\wh\psi\big),\\
\mathcal T^*&:=-\wh w\cdot\nabla\psi_2-(\nabla\wh w)^\top\psi_2.
\end{aligned}
\end{equation*}

Let $C_2>0$ be a generic constant, which depends only on $(C,T_*)$ and the bounds of the two solutions. Define $(\mathrm H,\mathrm W,\Psi,\mathrm E)$ as in \eqref{prepre}, replacing $(\wh\theta^k,\wh w^k,\wh\psi^k)$ by $(\wh\theta,\wh w,\wh\psi)$, and set
\begin{equation*}
\mathcal U(t):=\sup_{0\leq s\leq t}\mathrm E(s)+\alpha\int_0^t\|\nabla^2\wh w\|_{H^1}^2\,\dd s.
\end{equation*}
The characteristic formula for $\eqref{eq:loc-uniqueness-differences}_1$ and \eqref{eq:loc-X-embedding} give $\wh\theta\in L^\infty([0,T_*]\times\R^n)$. Thus the pressure estimates \eqref{l4l4}--\eqref{l5l5} applied to $(\varrho_i,\psi_i)$ and $(\wh\theta,\wh\psi)$, respectively. Then we can follow the derivation of \eqref{eq:loc-difference-sources} and obtain $\|(\mathcal S^*,\mathcal T^*)\|_{L^6\cap D^1}\leq C_2\sqrt{\mathrm E}$. Applying the estimates \eqref{de-hat-w-l6}--\eqref{eq:loc-difference-h-bound} to \eqref{eq:loc-uniqueness-differences}, we obtain
\begin{equation*}
\sup_{0\leq s\leq t}\mathrm E(s)+\alpha\int_0^t\|\nabla^2\wh w\|_{H^1}^2\,\dd s \leq C_2\Big((t+t^2)\sup_{0\leq s\leq t}\mathrm E(s)+t\int_0^t\|\nabla^2\wh w\|_{H^1}^2\,\dd s\Big),
\end{equation*}
which yields $\mathcal U(t)\leq C_2(t+t^2)\mathcal U(t)$.
Choose $\tau\in(0,T_*]$ so that $C_2(\tau+\tau^2)<1$.
Then $\mathcal U(\tau)=0$, and $(\varrho_1,w_1,\psi_1)=(\varrho_2,w_2,\psi_2)$ on $[0,\tau]$. Via the standard continuation argument, we can prove the uniqueness on $[0,T_*]$.

\appendix

\section{Basic Lemmas}\label{sec:auxiliary-estimates}

The following lemma records the classical Sobolev embeddings.

\begin{lemma}[\cite{AdamsFournier}]\label{lem:sobolev-appendix}
Let $n=2,3$.  If $m\in\N^*$, $1<p<\infty$, $0\leq j<m$, and
\begin{equation*}
        \frac1q=\frac1p-\frac{m-j}{n}>0,
\end{equation*}
then, for every $f$ in the completion of $C_{\rm c}^\infty(\R^n)$ with respect to the $D^{m,p}$-norm, the derivative $\nabla^j f$ has an $L^q(\R^n)$ representative satisfying
\begin{equation*}
\|\nabla^j f\|_{L^q}\leq C\|\nabla^m f\|_{L^p}.
\end{equation*}
If $m-j>\frac{n}{p}$, then the same estimate holds with $L^q$ replaced by
$L^\infty$, provided the right-hand side is replaced by
$\|f\|_{W^{m,p}}$.
Moreover, if $p>n$ and $\nabla f\in L^p$, then $f$ has a continuous
representative, modulo an additive constant, and
\begin{equation*}
|f(x)-f(y)|\leq C\|\nabla f\|_{L^p}|x-y|^{1-\frac np} \qquad\text{for all $x,y\in\R^n$}.
\end{equation*}
The constant $C$ depends only on $(n,m,p)$, and on $q$ when $q<\infty$.
\end{lemma}

The following lemma records the Gagliardo--Nirenberg interpolation estimate.

\begin{lemma}[\cite{Gagliardo,Nirenberg}]\label{lem:GN-appendix}
Let $n=2,3$, $0\leq j<m$, $1\leq p,q,r\leq\infty$, and $0\leq\theta\le1$ satisfy
\begin{equation*} 
\frac1q-\frac jn=(1-\theta)\frac1p+\theta\Big(\frac1r-\frac mn\Big),\qquad\frac jm\leq\theta\le1 .
\end{equation*}
Assume that $f\in L^p\cap D^{m,r}$. For $j = 0$ and $\theta>0$, we take $p<\infty$. With the usual exclusion of the limiting case $(r,m-j,\theta)=(\frac{n}{m-j},m-j,1)$, one has
\begin{equation*} 
\|\nabla^j f\|_{L^q} \leq C\|f\|_{L^p}^{1-\theta}\|\nabla^m f\|_{L^r}^{\theta}.
\end{equation*}
The constant $C$ depends only on $(n,j,m,p,q,r,\theta)$.
\end{lemma}

The following lemma records the homogeneous div-curl estimate.

\begin{lemma}[\cite{Feireisl}]\label{lem:div-curl}
Let $p\in (1,\infty)$ and $k\in \N$. For any vector field $f\in D^{k+1,p}$, 
\begin{equation*} 
\|\nabla^{k+1}f\|_{L^p}\leq C\big(\|\nabla^k\curl f\|_{L^p}+\|\nabla^k\Div f\|_{L^p}\big),
\end{equation*}    
where $C>0$ depends only on $(k,n,p)$.
\end{lemma}

The following lemma records the product and commutator estimates.  
\begin{lemma}[\cite{KatoPonce}]\label{lemma-commutator}
For every integer $k\ge1$ and $2\leq p_1,q_1,p_2,q_2\leq \infty$ satisfying 
\begin{equation*}
\frac{1}{2}=\frac{1}{p_1}+\frac{1}{q_1}=\frac{1}{p_2}+\frac{1}{q_2},
\end{equation*}
There exists a constant $C>0$ depends only on $(n,k,p_1,q_1,p_2,q_2)$ such that
\begin{equation*}
\big\|[\nabla^k,f]g\big\|_{L^2}\leq C\big(\|\nabla f\|_{L^{p_1}}\|\nabla^{k-1}g\|_{L^{q_1}}+\|\nabla^k f\|_{L^{p_2}}\|g\|_{L^{q_2}}\big).
\end{equation*}
\end{lemma}

The next one is on the Fatou lemma.
\begin{lemma}\label{lem:fatou}
Let $\{f_m\}_{m\in\N^*}$ be nonnegative measurable functions on $\R^n$.
\begin{equation*}
\int_{\R^n}\liminf_{m\to\infty}f_m\,\dd x
\leq\liminf_{m\to\infty}\int_{\R^n}f_m\,\dd x.
\end{equation*}
\end{lemma}

Next, we give the energy identities for the transport and
transport--diffusion equations
\begin{align}
g_t+v\cdot\nabla g&=f,\label{diff}\\
g_t+v\cdot\nabla g+\mathcal Lg&=f,\label{diff2}
\end{align}
on $(0,T)\times\R^n$, with initial value $g|_{t=0}=g_0$ in the sense
of distributions. Here $\mathcal Lg=-a_1\Delta g-a_2\nabla\Div g$,
where $a_1>0$ and $a_2\geq0$. In \eqref{diff2}, $g$ takes values in
$\R^n$ when $a_2>0$. When $a_2=0$, $g$ may be scalar or vector valued,
and the terms involving $\Div g$ are omitted.

\begin{lemma}\label{lem:cutoff-transport-ibp}
Let $T>0$ and $v\in L^1([0,T];W^{1,\infty}_{\mathrm{loc}}(\R^n))$. Assume that $\Div v\in L^1([0,T];L^\infty)$ and that, for some $C_T>0$ depending only on $T$,
\begin{equation*}
|v(t,y)|\leq C_T(1+|y|)\qquad\text{for a.e. $t\in(0,T)$ and all $y\in\R^n$.}
\end{equation*}
\begin{enumerate}
\item[{\rm(i)}]
Let $1<p<\infty$. Suppose that $g_0\in L^p$, $g\in L^\infty([0,T];L^p)$, and $f\in L^1([0,T];L^p)$ satisfy
\eqref{diff} in the sense of distributions. Then $g\in C([0,T];L^p)$ with $g|_{t=0}=g_0$. The function $t\mapsto\|g(t)\|_{L^p}$ is absolutely continuous on $[0,T]$, and for a.e. $t\in(0,T)$,
\begin{equation}\label{integral-trans2}
\frac{\dd}{\dd t}\|g\|_{L^p}^p=\int_{\R^n}(\Div v)|g|^p\,\dd x+p\int_{\R^n}|g|^{p-2}g\cdot f\,\dd x.
\end{equation}
Here $|g|^{p-2}g$ is taken to be zero at $g=0$.

\item[{\rm(ii)}]
Suppose that $g_0\in L^2$, $g\in L^\infty([0,T];L^2)\cap L^2([0,T];D^1)$, and $f\in L^2([0,T];H^{-1})$ satisfy \eqref{diff2} in the sense of distributions. Then $g\in C([0,T];L^2)$ with $g|_{t=0}=g_0$. The function $t\mapsto\|g(t)\|_{L^2}^2$ is absolutely continuous on $[0,T]$, and for a.e. $t\in(0,T)$,
\begin{equation}\label{integral-trans3}
\frac{\dd}{\dd t}\|g\|_{L^2}^2+2a_1\|\nabla g\|_{L^2}^2+2a_2\|\Div g\|_{L^2}^2=\int_{\R^n}(\Div v)|g|^2\,\dd x+2\langle f,g\rangle_{H^{-1}\times H^1}.
\end{equation}
\end{enumerate}
\end{lemma}

\begin{proof}
For (i), using the argument in \cite[proof of Corollary II.2, formula (26)]{DiPernaLions1989} and the commutator estimate therein for each component, with the source term included, we obtain \eqref{integral-trans2} and $g\in C([0,T];L^p)$. The absolute continuity of $t\mapsto\|g(t)\|_{L^p}$ follows by multiplying \eqref{integral-trans2} by $(\|g\|_{L^p}^p+\iota)^\frac{1-p}{p}$ and then letting $\iota\to 0$.

For (ii), choose $\chi_R\in C_{\rm c}^\infty(B_{2R})$ such that $0\leq\chi_R\leq1$, $\chi_R=1$ on $B_R$, and $|\nabla\chi_R|\leq\frac{C}{R}$ for $R\geq1$. Since $|v(t,y)|\leq C_T(1+|y|)$ and $g\in L^2([0,T];H^1)$, we have $\chi_R v\cdot\nabla g\in L^2([0,T];L^2)$ for each fixed $R$. Thus \eqref{diff2} gives $\partial_t(\chi_R g)\in L^2([0,T];H^{-1})$. Applying \cite[\S\,5.9.2, Theorem 3]{EvansPDE} to $\chi_R g$ and integrating the transport term by parts in space, we obtain $\chi_R g\in C([0,T];L^2)$ and, for all $0\leq s\leq t\leq T$,
\begin{equation}\label{jieduan-eq}
\|\chi_R g(t)\|_{L^2}^2-\|\chi_R g(s)\|_{L^2}^2 =\int_s^t\int_{\R^n}\Div(\chi_R^2v)|g|^2\,\dd x\,\dd\tau
+2\int_s^t\langle f-\mathcal Lg,\chi_R^2g\rangle\,\dd\tau.
\end{equation}

Since $\chi_R g\in C([0,T];L^2)$ for each $R$ and $\|\chi_R g(t)\|_{L^2}$ is uniformly bounded in $(R,t)$, the density of $C_{\rm c}^\infty(\R^n)$ in $L^2$ implies that $g$ has a weakly continuous representative in $L^2$. The prescribed initial condition then gives $g|_{t=0}=g_0$. Moreover, $\chi_R^2g\to g$ in $L^2([0,T];H^1)$ and $v\cdot\nabla(\chi_R^2)$ is uniformly bounded on $B_{2R}\backslash B_R$. Letting $R\to\infty$ in \eqref{jieduan-eq} by dominated convergence and using $\langle\mathcal Lg,g\rangle=a_1\|\nabla g\|_{L^2}^2+a_2\|\Div g\|_{L^2}^2$ yield the integrated form of \eqref{integral-trans3}. Hence, the map $t\mapsto\|g(t)\|_{L^2}^2$ is absolutely continuous and \eqref{integral-trans3} holds for a.e. $t\in(0,T)$. Combining with the weak continuity, we have $g\in C([0,T];L^2)$.
\end{proof}

Finally, we give the Aubin--Lions Lemma.

\begin{lemma}[\cite{Simon}]\label{lem:aubin-lions-simon}
Let $X_0\subset X \subset X_1$ be three Banach spaces. Suppose that $X_0$ is compactly embedded in $X$ and that $X$ is continuously embedded in $X_1$. If $G$ is bounded in $L^\infty([0,T]; X_0)$ and $\partial_tG$ is bounded in $L^p([0,T]; X_1)$ for $p > 1$, then $G$ is relatively compact in $C([0,T]; X)$.
\end{lemma}

\section{Construction of the Approximate Initial Data}\label{AppendixB}

This appendix constructs positive smooth initial densities that preserve the norms needed in the proof of Theorem \ref{thm:2.3}. We first prove that $C_{\rm c}^\infty(\mathbb R^n)$ is dense in the weighted $L^2$ space.

\begin{lemma}\label{lem:choumi}
Let $h_0>0$ and $h_0\in C(\R^n)$. Denote by  $L^2_{h_0}$ the space of all functions $f$ such that $h_0^\frac{1}{2}f\in L^2$, equipped with the norm $\|f\|_{L^2_{h_0}}:=\|h_0^\frac{1}{2}f\|_{L^2}$. Then $C_{\rm c}^\infty(\mathbb R^n)$ is dense in $L^2_{h_0}$.
\end{lemma}
\begin{proof}
Since $h_0$ is continuous and strictly positive, for every $R>0$, we have
\begin{equation*}
m_R:=\min_{\overline{B_R}}h_0>0, \qquad M_R:=\max_{\overline{B_R}}h_0<\infty.
\end{equation*}
Let $f\in L^2_{h_0}$ and $f_R:=\chi_{B_R}f$, where $\chi_{B_R}$ denotes the characteristic function of $B_R$. For any $\sigma>0$, we can choose $R\geq1$ such that
\begin{equation}\label{qxiao}
\|h_0^{\frac{1}{2}}(f-f_R)\|_{L^2}^2=\int_{\mathbb R^n\backslash B_R}h_0|f|^2 \,\mathrm{d}x<\frac{\sigma^2}{4}.
\end{equation}

Next, since $\|f_R\|_{L^2}\leq m_R^{-\frac{1}{2}}\|h_0^\frac{1}{2}f\|_{L^2}<\infty$, $f_R$ is a compactly supported function belonging to $L^2$. Denote by $0\leq j\in C_{\rm c}^\infty(B_1)$ the standard mollifier with $\int_{\R^n} j\,\dd x =1$, and define $j_\eta(x):=\eta^{-n}j(\eta^{-1} x)$ and $f_{\eta,R}:=j_\eta*f_R$ for $\eta\in (0,1)$. Then $f_{\eta,R}\in C_{\rm c}^\infty(B_{R+1})$ for any $\eta\in (0,1)$, and, for each $R\geq 1$,  $\|f_{\eta,R}-f_R\|_{L^2} \to 0$ as $\eta\to0$. Since both $f_{\eta,R}$ and $f_R$ are supported in $B_{R+1}$, we have 
\begin{equation*}
\|h_0^\frac{1}{2}(f_{\eta,R}-f_R)\|_{L^2}\leq M_{R+1}^\frac{1}{2}\|f_{\eta,R}-f_R\|_{L^2}\to 0\quad\text{as $\eta\to 0$}.
\end{equation*}
Keeping $R\geq 1$ fixed and choosing $\eta\in (0,1)$ sufficiently small such that $\|h_0^\frac{1}{2}(f_{\eta,R}-f_R)\|_{L^2}<\frac{\sigma}{2}$, we then obtain from \eqref{qxiao} that
\begin{equation*}
\|h_0^\frac{1}{2}(f_{\eta,R}-f)\|_{L^2}\leq \|h_0^{\frac{1}{2}}(f-f_R)\|_{L^2} +\|h_0^\frac{1}{2}(f_{\eta,R}-f_R)\|_{L^2}<\frac{\sigma}{2}+\frac{\sigma}{2}=\sigma.
\end{equation*}
Since $f$ and $\sigma>0$ are arbitrary, this proves the lemma. 
\end{proof}

Now, we prove the following approximation result.
\begin{proposition}\label{prop-goal}
Let $n=2,3$ and $\gamma>1$. Suppose that $\rho_0=\rho_0(x)>0$ satisfies
\begin{equation*}
\rho_0\in L^1,\qquad \Psi_0:=\nabla_x\log\rho_0\in L^6,\qquad \rho_0^\frac{\gamma-1}{2}\nabla_x^2\Psi_0\in L^2,
\end{equation*}
Then there are smooth profiles $\rho_0^\nu>0$, with $\Psi_0^\nu:=\nabla_x\log\rho_0^\nu$, such that
\begin{equation}\label{goal0}
\rho_0^\nu\in L^1,\qquad \Psi_0^\nu\in L^6,\qquad \nabla_x\Psi_0^\nu\in H^2,\qquad \|\rho_0^\nu\|_{L^1}\leq\|\rho_0\|_{L^1}.
\end{equation}
Moreover, as $\nu\to0$,
\begin{equation}\label{goal}
\begin{aligned}
&\rho_0^\nu\to\rho_0\quad\text{in }L^1\cap L^\infty, \qquad \Psi_0^\nu\to\Psi_0\quad\text{in }L^6,\\
&(\rho_0^\nu)^\frac{\gamma-1}{2}\nabla_x^2\Psi_0^\nu \to \rho_0^\frac{\gamma-1}{2}\nabla_x^2\Psi_0\quad\text{in }L^2, \qquad \nu\|\nabla_x\Psi_0^\nu\|_{H^2}\to0.
\end{aligned}
\end{equation}
\end{proposition}

\begin{proof} 
We divide the proof into five steps.

\smallskip
\textbf{1. Consequences of the assumptions.} Set $A:=\gamma-1>0$ and  $\phi_0:=\log\rho_0$. Since $\nabla_x\phi_0=\Psi_0\in L^6$, Lemma \ref{lem:sobolev-appendix} in Appendix \ref{sec:auxiliary-estimates} gives
\begin{equation}\label{log-lip}
|\phi_0(x)-\phi_0(z)|\leq C\|\Psi_0\|_{L^6}|x-z|^{1-\frac{n}{6}} \qquad\text{for all }x,z\in\R^n.
\end{equation}
For $|x-z|\leq1$, this estimate implies $\rho_0(z)\geq e^{-C\|\Psi_0\|_{L^6}}\rho_0(x)$. Integration with respect to $z$ over $B_1(x)$ yields
\begin{equation}\label{zhishu-rho}
\|\rho_0\|_{L^\infty} \leq C\|\rho_0\|_{L^1}e^{C\|\Psi_0\|_{L^6}}.
\end{equation}
Thus $\rho_0\in L^1\cap L^\infty$. The continuous function $\rho_0$ has a positive lower bound on each compact set. Consequently, $\rho_0^\frac{A}{2}\nabla_x^2\Psi_0\in L^2$ and $\Psi_0\in L^6$ imply $\Psi_0\in H^2_{\rm loc}$ by local interpolation.

\smallskip
\textbf{2. Mollification at the logarithmic level.} Let $0\leq j\in C_{\rm c}^\infty(B_1)$ be the standard mollifier with $\int j =1$, and set $j_\eta(x):=\eta^{-n}j(\eta^{-1}x)$ for $\eta \in (0,1)$. Define
\begin{equation*}
\phi_0^\eta:=j_\eta*\phi_0,\qquad \Psi_0^\eta:=\nabla_x\phi_0^\eta=j_\eta*\Psi_0,\qquad \rho_0^\eta:=e^{\phi_0^\eta}.
\end{equation*}
For each $\eta \in (0,1)$, the above profiles are smooth, $\rho_0^\eta>0$, and $\Psi_0^\eta=\nabla_x\log\rho_0^\eta$. The Young convolution inequality also yields
$\nabla_x^k\phi_0^\eta=(\nabla_x^{k-1}j_\eta)*\Psi_0\in L^6\cap L^\infty$ for every $k\geq1$.

First, it follows from the regularization theory of the mollifier that
\begin{equation}\label{aa}
\|\rho_0^\eta\|_{L^1}\leq\|\rho_0\|_{L^1},\qquad \Psi_0^\eta\to\Psi_0\qquad\text{in }L^6.
\end{equation}
Next, \eqref{log-lip} and $\operatorname{supp}j_\eta\subset B_\eta$ imply
\begin{equation*}
\|\phi_0^\eta-\phi_0\|_{L^\infty}\leq C\|\Psi_0\|_{L^6}\eta^{1-\frac{n}{6}}\to0.
\end{equation*}
Since $\rho_0^\eta=\rho_0e^{\phi_0^\eta-\phi_0}$, we can directly obtain 
\begin{equation}\label{rho-conv}
\|\rho_0^\eta-\rho_0\|_{L^p}\leq \big(e^{\|\phi_0^\eta-\phi_0\|_{L^\infty}}-1\big) \|\rho_0\|_{L^p}\to0 \qquad\text{for $p=1$ or $\infty$}.
\end{equation}

\smallskip

\textbf{3. Convergence of $\rho_0^\frac{A}{2}\nabla_x^2\Psi_0^\eta$.} Define the space $L^2_{\rho_0^A}$ as in Lemma \ref{lem:choumi}. For $|z|\leq\eta$, \eqref{log-lip} gives
$\rho_0(y)\leq e^{C\|\Psi_0\|_{L^6}\eta^{1-\frac{n}{6}}}\rho_0(y-z)$. Consequently, for every $F$ satisfying  $\rho_0^\frac{A}{2}F\in L^2$, by the Jensen inequality, we have
\begin{equation}\label{bbd}
\begin{aligned}
\|\rho_0^\frac{A}{2}(j_\eta*F)\|_{L^2}^2 &\leq\int_{\R^n}\int_{\R^n}j_\eta(z)\rho_0^A(y)|F(y-z)|^2\,\dd z\,\dd y\\
&\leq e^{CA\|\Psi_0\|_{L^6}\eta^{1-\frac{n}{6}}}\int_{\R^n}\int_{\R^n}j_\eta(z)\rho_0^A(y-z)|F(y-z)|^2\,\dd z\,\dd y \\
&\leq e^{CA\|\Psi_0\|_{L^6}\eta^{1-\frac{n}{6}}}\|\rho_0^\frac{A}{2} F\|_{L^2}^2.
\end{aligned}
\end{equation}
Next, for any $f\in C_{\rm c}^\infty(\R^n)$, \eqref{bbd} yields
\begin{equation*}
\|\rho_0^\frac{A}{2}(j_\eta*F-F)\|_{L^2}\leq(C+1)\|\rho_0^\frac{A}{2}(F-f)\|_{L^2}+ \|\rho_0\|_{L^\infty}^\frac{A}{2}\|j_\eta*f-f\|_{L^2}.
\end{equation*}
By Lemma \ref{lem:choumi}, the space $C_{\rm c}^\infty(\R^n)$ is dense in $L^2_{\rho_0^A}$. Thus, choosing $f\in C_{\rm c}^\infty(\R^n)$ by density and then letting $\eta\to0$, we obtain from the above inequality that
\begin{equation}\label{bbd2}
j_\eta*F\to F\qquad\text{in }L^2_{\rho_0^A}.
\end{equation}
Now take $F:=\nabla_x^2\Psi_0\in L^2_{\rm loc}$. It follows from  $j_\eta*F =\nabla_x^2\Psi_0^\eta$ and \eqref{rho-conv}--\eqref{bbd2} that, as $\eta\to 0$,
\begin{equation}\label{weighted-conv}
\begin{aligned}
&\big\|(\rho_0^\eta)^{\frac{A}{2}}\nabla_x^2\Psi_0^\eta-\rho_0^{\frac{A}{2}}\nabla_x^2\Psi_0\big\|_{L^2}\\
&\leq \Big\|\big(\frac{\rho_0^\eta}{\rho_0}\big)^{\frac{A}{2}}-1\Big\|_{L^\infty}\|\rho_0^{\frac{A}{2}}(j_\eta*F)\|_{L^2} +\|\rho_0^{\frac{A}{2}}(j_\eta*F-F)\|_{L^2}\to0.   
\end{aligned}
\end{equation}

\smallskip

\textbf{4. Modification of the far field.} To construct the desired approximate sequence satisfying $\nabla_x\Psi_0^\nu\in H^2$ in \eqref{goal0},  we construct an artificial tail in the exterior region. Specifically, fix $\eta>0$ and abbreviate $(\rho,\phi,\Psi):= (\rho_0^\eta, \phi_0^\eta, \Psi_0^\eta)$. Choose a radial $\zeta\in C_{\rm c}^\infty(\R^n)$ with $0\leq\zeta\leq1$, $\zeta=1$ on $B_1$, and $\zeta=0$ on $\R^n\backslash B_2$. For $R\geq1$, set
\begin{equation*}
\begin{aligned}
&\zeta_R(x):=\zeta(R^{-1}x),\qquad \mathcal A_R:=\{x:R<|x|<2R\},\qquad m_R:=\min_{R\leq|x|\leq2R}\phi(x) ,\\
&g_R(x):=m_R-(n+1)\log\frac{|x|}{R},\qquad \phi_R(x):=\zeta_R(x)\phi(x)+(1-\zeta_R(x))g_R(x).
\end{aligned}
\end{equation*}
Clearly, $\phi_R=\phi$ on $B_R$, $\rho_R>0$, and the profiles $\rho_R:=e^{\phi_R}$ and $\Psi_R:=\nabla_x\phi_R$ are smooth. On $\mathcal A_R$, the choice of $m_R$ gives $g_R\leq\phi$, and hence $\rho_R\leq\rho$. For $|x|\geq2R$, 
\begin{equation}\label{biaoda}
\rho_R(x)=e^{m_R}\big(\frac{|x|}{R}\big)^{-(n+1)},\qquad
\Psi_R(x)=-(n+1)\frac{x}{|x|^2}.
\end{equation}
In particular, $|\nabla_x^k\Psi_R(x)|\leq C_k|x|^{-k-1}$ for $k\geq1$ and $|x|\geq 2R$, which, along with the smoothness of $\Psi_R$ on $B_{2R}$, gives $\nabla_x\Psi_R\in H^2$. 

We now check that such a modification preserves the required limits. The mass on the annulus controls its minimum:
\begin{equation}\label{eq:B-annular-mass}
R^ne^{m_R}\leq C\|\rho\|_{L^1(\cA_R)}\to0
\qquad\text{as }R\to\infty,
\end{equation}
and $\|\rho_R\|_{L^1(\R^n\backslash B_{2R})}\leq CR^ne^{m_R}$. Together with $\rho_R\leq\rho$ on $\mathcal A_R$, we have 
\begin{equation}\label{masscon}
\|\rho_R-\rho\|_{L^1}\leq \|\rho_R-\rho\|_{L^1(\cA_R)}+\|\rho_R-\rho\|_{L^1(\R^n\backslash B_{2R})}\leq C\|\rho\|_{L^1(\mathbb{R}^n\backslash B_R)}+CR^ne^{m_R}\to 0.
\end{equation}
Moreover, $\rho\leq j_\eta*\rho_0$ and, since $\rho_0\in L^1$, $\rho\leq j_\eta*\rho_0\to 0$ as $|x|\to\infty$. Together with $\rho_R\leq \rho$ on $\cA_R$ and \eqref{biaoda}--\eqref{eq:B-annular-mass}, this gives
\begin{equation}\label{boundcon}
\|\rho_R-\rho\|_{L^\infty} \leq2\sup_{|x|>R}\rho(x)+e^{m_R}\to0.
\end{equation}

Next, the Poincar\'e and Morrey inequalities on annulus $\cA_1$, followed by scaling, yield
\begin{equation}\label{eq:B-annular-oscillation}
\mathrm{osc}_{R\leq|x|\leq2R}\,\phi \leq CR^{1-\frac{n}{6}}\|\Psi\|_{L^6(\mathcal A_R)}.
\end{equation}
which, along with the definition of $g_R$, implies
\begin{equation}\label{L6con}
\begin{aligned}
\|\Psi_R-\Psi\|_{L^6} &\leq  \|\Psi\|_{L^6(\R^n\backslash B_R)}+C\big\||x|^{-1}\big\|_{L^6(\R^n\backslash B_R)}+\frac{C}{R}\|\phi-g_R\|_{L^6(\cA_R)}\\
&\leq \|\Psi\|_{L^6(\R^n\backslash B_R)}+C R^{\frac{n}{6}-1} +CR^{\frac{n}{6}-1}\mathrm{osc}_{R\leq|x|\leq2R}\,\phi\\
&\leq C\|\Psi\|_{L^6(\R^n\backslash B_R)}+C R^{\frac{n}{6}-1} \to 0.
\end{aligned}
\end{equation}

It remains to handle the weighted convergence. For fixed $\eta\in (0,1)$, Step 2 gives $\nabla_x^2\phi=(\nabla_x j_\eta)*\Psi_0\in L^6$. On $\mathcal A_R$, the Leibniz formula implies
\begin{equation*}
|\nabla_x^3\phi_R-\zeta_R\nabla_x^3\phi|
\leq C\big(R^{-1}|\nabla_x^2\phi|+R^{-2}|\Psi|
+R^{-3}|\phi-g_R|+R^{-3}\big).
\end{equation*}
From the definition of $g_R$, we have $|\phi-g_R|\leq\operatorname{osc}_{R\leq|x|\leq2R}\phi+C$ on $\cA_R$. Thus, it follows from the H\"older inequality, $\rho_R\leq \rho$ on $\cA_R$, \eqref{eq:B-annular-mass}, and \eqref{eq:B-annular-oscillation} that
\begin{equation*}
\begin{aligned}
\mathcal{L}_1^R&:=\|\rho_R^\frac{A}{2}(\nabla_x^3\phi_R-\zeta_R\nabla_x^3\phi)\|_{L^2(\mathcal A_R)}\\
&\leq C\|\rho\|_{L^\infty}^{\frac{A}{2}}\big(R^{-1+\frac{n}{3}}\|\nabla_x^2\phi\|_{L^6(\mathcal A_R)} + R^{-2+\frac{n}{3}}\|\Psi\|_{L^6(\mathcal A_R)}+R^{-3+\frac{n}{2}}\big)\to0,\\
\mathcal{L}_2^R&:=\|(\rho_R^\frac{A}{2}\zeta_R-\rho^\frac{A}{2})\nabla_x^3\phi\|_{L^2(\mathcal A_R)} \leq2\|\rho^\frac{A}{2}\nabla_x^3\phi\|_{L^2(\R^n\backslash B_R)}\to0,\\
\mathcal{L}_3^R&:=\|\rho_R^\frac{A}{2}\nabla_x^3\phi_R\|_{L^2(\R^n\backslash B_{2R})} \leq Ce^{\frac{A}{2}m_R}R^{\frac{n}{2}-3}= C\big(R^n e^{m_R}\big)^{\frac{A}{2}}R^{\frac{n(1-A)}{2}-3}\to0.
\end{aligned}
\end{equation*}
Combining the above estimates with $\phi_R=\phi$ on $B_R$ yields
\begin{equation}\label{jiaquancon}
\begin{aligned}
&\big\|\rho_R^\frac{A}{2}\nabla_x^2\Psi_R-\rho^\frac{A}{2}\nabla_x^2\Psi\big\|_{L^2} =\|\rho_R^\frac{A}{2} \nabla_x^3\phi_R- \rho^\frac{A}{2}\nabla_x^3\phi \|_{L^2}\\
&\leq \|\rho_R^\frac{A}{2} \nabla_x^3\phi_R- \rho^\frac{A}{2}\nabla_x^3\phi \|_{L^2(\cA_R)}+\|\rho_R^\frac{A}{2} \nabla_x^3\phi_R- \rho^\frac{A}{2}\nabla_x^3\phi \|_{L^2(\R^n\backslash B_{2R})}\\
&\leq \mathcal{L}_1^R+\mathcal{L}_2^R+\mathcal{L}_3^R+\|\rho^\frac{A}{2}\nabla_x^3\phi\|_{L^2(\R^n\backslash B_{2R})}\to 0.
\end{aligned}
\end{equation}

To ensure that the mass of constructed density can not exceed $\|\rho_0^\eta\|_{L^1}$, we set 
\begin{equation*}
c_{\eta,R}:=\min\{1,\|\rho_R\|_{L^1}^{-1}\|\rho\|_{L^1}\},\qquad \rho_0^{\eta,R}:=c_{\eta,R}\rho_R, \qquad \Psi_0^{\eta,R}:=\Psi_R.
\end{equation*}
Of course, $c_{\eta,R}\to1$ due to\eqref{masscon}, and  $(\rho_0^{\eta,R})^\frac{A}{2} \nabla_x^2\Psi_0^{\eta,R} =c_{\eta,R}^{\frac{A}{2}}\rho_R^\frac{A}{2}\nabla_x^2\Psi_R$. Therefore, it follows from  \eqref{aa}, \eqref{masscon}--\eqref{boundcon}, and \eqref{L6con}--\eqref{jiaquancon} that
\begin{equation}\label{eq:B-cutoff-convergence}
\begin{aligned}
&\rho_0^{\eta,R} \to\rho_0^\eta \quad \text{in }L^1\cap L^\infty, \qquad \|\rho_0^{\eta,R}\|_{L^1}\leq\|\rho_0\|_{L^1},
\qquad \nabla_x\Psi_0^{\eta,R}\in H^2. \\
&\Psi_0^{\eta,R} \to\Psi_0^\eta\quad  \text{in }L^6,\qquad (\rho_0^{\eta,R})^\frac{A}{2} \nabla_x^2\Psi_0^{\eta,R} \to(\rho_0^{\eta})^\frac{A}{2} \nabla_x^2\Psi_0^{\eta}\quad  \text{in }L^2.
\end{aligned}
\end{equation}

\smallskip

\textbf{5. The diagonal choice.}
By \eqref{aa}--\eqref{rho-conv}, \eqref{weighted-conv}, and
\eqref{eq:B-cutoff-convergence}, we may choose $\eta_m\to0$ and then
$R_m\to\infty$, as $m\to\infty$, so that
\begin{equation}\label{duijiaoxian}
\|\rho_0^{\eta_m,R_m}-\rho_0\|_{L^1\cap L^\infty}+\|\Psi_0^{\eta_m,R_m}-\Psi_0\|_{L^6}+\big\|(\rho_0^{\eta_m,R_m})^\frac{A}{2} \nabla_x^2\Psi_0^{\eta_m,R_m}-\rho_0^\frac{A}{2} \nabla_x^2\Psi_0\big\|_{L^2}\leq m^{-1}.
\end{equation}
Set $M_m:=1+\|\nabla_x\Psi_0^{\eta_m,R_m}\|_{H^2}<\infty$. Choose a strictly decreasing sequence $\nu_m>0$ by
\begin{equation*}
\nu_1\leq\min\Big\{\frac{1}{2},\frac{1}{M_1}\Big\},\qquad
\nu_m\leq\min\Big\{\frac{\nu_{m-1}}{2},\frac{1}{2^m},\frac{1}{mM_m}\Big\}\quad \text{for $m\geq2$}.
\end{equation*}
For $\nu_{m+1}<\nu\leq\nu_m$, define $(\rho_0^\nu,\Psi_0^\nu):=(\rho_0^{\eta_m,R_m},\Psi_0^{\eta_m,R_m})$. For $\nu_1<\nu\leq1$, use the profile with $m=1$. Hence, we obtain
\begin{equation*}
\nu\|\nabla_x\Psi_0^\nu\|_{H^2}\leq\nu_mM_m\leq m^{-1}\to0.
\end{equation*}
This, combined with \eqref{duijiaoxian} and $\|\rho_0^\nu\|_{L^1}\leq\|\rho_0\|_{L^1}$ in \eqref{eq:B-cutoff-convergence}, completes the proof.
\end{proof}

\bigskip
\noindent{\bf Acknowledgments:} This research is partially supported by the National Key R\&D Program of China (No. 2022YFA1007300). The research of Shengguo Zhu is also supported in part by the National Natural Science Foundation of China under Grant 12471212, and the Royal Society (UK)-Newton International Fellowships NF170015. The first author is supported by state funding managed by the French National Research Agency (Agence Nationale de la Recherche) under the France 2030 investment plan, with the reference “https://doi.org/10.67599/ANR-23-EXMA-0004.”

\bigskip
\noindent{\bf Conflict of Interest:} The authors declare that they have no conflict of interest. 

\bigskip
\noindent{\bf Data availability:} Data sharing is not applicable to this article as no datasets were generated or analyzed during the current study.

\bigskip
\noindent{\bf Disclosure of AI assistance:} The key ideas of this paper---long-wave scaling, perturbing around the Burgers equations, using the effective velocity, the div-curl reformulation, and weighted logarithmic gradient estimates to close the global energy estimates uniformly in $\nu$, and the choice of the time weights in the energy functionals---were developed by the first and third authors through their discussions in 2019, and by the second author from 2024 to the present. During the preparation of the manuscript, the authors used DeepSeek V4.1 Flash and GPT-6.3 Astra to assist with language polishing and checking proofs. The authors take full responsibility for the accuracy, originality, and integrity of the entire paper.


\begin{thebibliography}{99}

\bibitem{AdamsFournier} R. A. Adams and J. F. Fournier, \textit{Sobolev Spaces}, second ed., Pure and Applied Mathematics, vol. 140, Elsevier/Academic Press, Amsterdam, 2003.


\bibitem{AlazardBresch2020} T. Alazard and D. Bresch, Functional inequalities and strong Lyapunov functionals for free surface flows in fluid dynamics, preprint, 2020, arXiv:2004.03440.


\bibitem{AHS2021} P. Antonelli, L. E. Hientzsch, and S. Spirito, Global existence of finite energy weak solutions to the Quantum Navier--Stokes equations with non-trivial far-field behavior, \textit{J. Differential Equations} \textbf{290} (2021), 147--177.


\bibitem{BP} C. Bernardi and O. Pironneau, On the shallow water equations at low Reynolds number, \textit{Comm. Partial Differential Equations}, \textbf{16} (1991), 59--104.


\bibitem{BreschDesjardins} D. Bresch and B. Desjardins, Existence of global weak solutions for a 2D viscous shallow water equations and convergence to the quasi-geostrophic model, \textit{Comm. Math. Phys.} \textbf{238} (2003), 211--223.


\bibitem{BD2006} D. Bresch and B. Desjardins, On the construction of approximate solutions for the 2D viscous shallow water model and for compressible Navier--Stokes models, \textit{J. Math. Pures Appl.} \textbf{86} (2006), 362--368.


\bibitem{BDZ2015} D. Bresch, B. Desjardins, and E. Zatorska, Two-velocity hydrodynamics in fluid mechanics: Part II. Existence of global $\kappa$-entropy solutions to the compressible Navier--Stokes systems with degenerate viscosities, \textit{J. Math. Pures Appl.} \textbf{104} (2015), 801--836.


\bibitem{BreschNoble2011} D. Bresch and P. Noble,  Mathematical derivation of viscous shallow-water equations with zero surface tension, \textit{Indiana Univ. Math. J.} \textbf{60} (2011), 1137--1170.


\bibitem{BVY} D. Bresch, A. Vasseur, and C. Yu, Global existence of entropy-weak solutions to the compressible Navier-Stokes equations with non-linear density-dependent viscosities, \textit{J. Eur. Math. Soc.} \textbf{24} (2022), 1791--1837.


\bibitem{CCH} R. Carles, K. Carrapatoso, and M. Hillairet,  Large-time behavior of compressible polytropic fluids and
nonlinear Schr\"odinger equation, \textit{Quart. Appl. Math.} \textbf{80} (2022), 549--574.


\bibitem{ChapmanCowling} S. Chapman and T. G. Cowling, \textit{The Mathematical Theory of Non-uniform Gases}, third ed., Cambridge University Press, Cambridge, 1970.


\bibitem{ChenChenZhu2022} G. Chen, G.-Q. Chen and  S. Zhu,  Vanishing viscosity limit of the three-dimensional barotropic compressible  Navier--Stokes equations with degenerate viscosities and far-field vacuum,  \textit{Ann. Inst. H. Poincar\'e Anal. Non Lin\'eaire} \textbf{39} (2022), 121--170.  


\bibitem{CZZ1} G.-Q. Chen, J. Zhang, and S. Zhu, Global regular solutions of the degenerate
compressible Navier–Stokes equations with large initial data of spherical symmetry, submitted, 2025, arXiv:2512.18545v2. 


\bibitem{CZZ3} G.-Q. Chen, J. Zhang, and S. Zhu, Global well-posedness of the vacuum free boundary problem for the degenerate compressible  Navier--Stokes equations with large data of spherical symmetry, submitted, 2026, arXiv:2601.06620.


\bibitem{CZZ2} G.-Q. Chen, J. Zhang, and S. Zhu, Global regular solutions of the compressible Navier--Stokes equations with nonlinear density-dependent viscosities and large initial data of spherical symmetry, submitted, 2026, arXiv:2605.17121.


\bibitem{CJZ} Z. Chen, F. Jiang, and S. Zhu, Global regular solutions to the multidimensional barotropic compressible Navier--Stokes--Korteweg system with large initial data and far-field vacuum, submitted, 2026.


\bibitem{guy} C. Dafermos, {\it Hyperbolic Conservation Laws in Continuum Physics}. Springer, Berlin, 2000


\bibitem{Ding} M. Ding and  S. Zhu, Vanishing viscosity limit of the Navier--Stokes equations to the Euler equations for compressible fluid flow with far field vacuum, \textit{J. Math. Pures Appl.}  \textbf{107} (2017), 288--314.


\bibitem{DiPernaLions1989} R. J. DiPerna and P.-L. Lions, Ordinary differential equations, transport theory and Sobolev spaces, \textit{Invent. Math.} \textbf{98} (1989), 511--547.


\bibitem{EvansPDE} L. C. Evans, \textit{Partial Differential Equations, 2nd ed.,
Graduate Studies in Mathematics}, vol. 19, American Mathematical Society, Providence, RI, 2010.


\bibitem{Feireisl} E. Feireisl, \textit{Dynamics of Viscous Compressible Fluids}, Oxford Lecture Series in Mathematics and its Applications, vol. 26, Oxford University Press, Oxford, 2004.


\bibitem{Gagliardo} E. Gagliardo, Ulteriori propriet\`a di alcune classi di funzioni in pi\`u variabili,
\textit{Ricerche Mat.} \textbf{8} (1959), 24--51.


\bibitem{Gent} P. Gent, The energetically consistent shallow water equations, \textit{J. Atmos. Sci.}
\textbf{ 50} (1993), 1323--1325.
 

\bibitem{gpm} J.-F. Gerbeau and B. Perthame, Derivation of viscous Saint-Venant system for laminar shallow water; numerical validation,  \textit{Discrete Contin. Dyn. Syst. Ser. B}, \textbf{1} (2001), 89--102.


\bibitem{Grassin} M. Grassin, Global smooth solutions to Euler equations for a perfect gas,
\textit{Indiana Univ. Math. J.} \textbf{47} (1998), 1397--1432.

\bibitem{Geng} Y. Geng, Y. Li and  S. Zhu, Vanishing viscosity limit of
the Navier--Stokes equations to the Euler equations for compressible
fluid flow with vacuum,   \textit{Arch. Ration. Mech. Anal.}   \textbf{234} (2019),  727--775.


\bibitem{GengLiZhu2023} Y. Geng, Y. Li and  S. Zhu, On the global-in-time inviscid limit of the 3D degenerate compressible Navier--Stokes equations, \textit{J. Math. Pures Appl.} \textbf{179} (2023), 337--390.


\bibitem{Goldstein2001ClassicalMechanics} H. Goldstein, C. P. Poole, and J. L. Safko,  \textit{Classical Mechanics}, 3rd ed, Addison Wesley, 2001.


\bibitem{GuHuangLei} Y. Gu, X. Huang, and M. Lei, Large data global strong solutions to the quantum Navier-Stokes equations with degenerate viscosity, arXiv:2610.36480, 2026.


\bibitem{Has-MA} B. Haspot, Global strong solution for the Korteweg system with quantum pressure in dimension $N\ge 2$, \textit{Math. Ann.} \textbf {367} (2017), no. 1-2, 667--700.


\bibitem{Hoff1991FailureContinuousDependence} D. Hoff and D. Serre, The failure of continuous dependence on initial data for the Navier--Stokes equations of compressible flow, \textit{SIAM J. Appl. Math.} \textbf{51} (1991), 887--898.


\bibitem{HuangLi} X. Huang and B. Li, Global regularity for 3D large spherically symmetric degenerate
compressible Navier-Stokes equations with superlinear BD viscosity and
far-field vacuum, arXiv:2610.32062, 2026.


\bibitem{H1} H. Hugoniot, M\'{e}moire sur la propagation du mouvement dans les corps et sp\'{e}cialement dans les gaz parfaits.  Deuxi\`{e}me partie,  \textit{J. \'Ecole Polytechnique}   \textbf{58} (1889), 1--125.


\bibitem{KatoPonce} T. Kato and G. Ponce, Commutator estimates and the Euler and Navier--Stokes equations, \textit{Comm. Pure Appl. Math.} \textbf{41} (1988), 891--907.


\bibitem{LiXin} J. Li and Z. Xin, Global existence of weak solutions to the barotropic compressible Navier--Stokes flows with degenerate viscosities, preprint, 2015, arXiv:1504.06826.


\bibitem{Lions} P.-L. Lions, \textit{Mathematical Topics in Fluid Mechanics. Vol. 2: Compressible Models}, Oxford Lecture Series in Mathematics and its Applications, vol. 10,
Oxford University Press, Oxford, 1998.


\bibitem{Mar} F. Marche, Derivation of a new two-dimensional viscous Shallow water model with varying topography, bottom friction and capillary effects, \textit{Eur. J. Mech. B Fluids},  \textbf {26} (2007),  49--63.


\bibitem{MV2007} A. Mellet and A. Vasseur, On the barotropic compressible Navier--Stokes equations,
\textit{Comm. Partial Differential Equations} \textbf{32} (2007), 431--452.


\bibitem{Nirenberg} L. Nirenberg, On elliptic partial differential equations, \textit{Ann. Scuola Norm. Sup. Pisa} (3) \textbf{13} (1959), 115--162.

\bibitem{oran} A. Oron, S.H. Davis, and S.G. Bankoff, Long-scale evolution of thin liquid ﬁlms, \textit{Rev. Mod. Phys} \textbf{69} (1997), 931--980.


\bibitem {R1} W. J. Macquorn Rankine, On the thermodynamic theory of waves of finite longitudinal disturbance, \textit{Philos. Trans. R. Soc. Lond.}  \textbf{160} (1870),  277--288.


\bibitem {R2} L.  Rayleigh,  Aerial plane waves of finite amplitude,  \textit{Proc. Royal Soc. London} \textbf{84A} (1910), 247-284.

 

\bibitem{Rousset2017} F. Rousset, Solutions faibles de l'\'equation de Navier--Stokes des fluides
compressibles (d'apr\`es A. Vasseur et C. Yu), \textit{Ast\'erisque} \textbf{407} (2019), 565--584.


\bibitem{Serre} D. Serre, Solutions classiques globales des \'equations d'euler
pour un fluide parfait compressible,  \textit{Ann. Inst. Fourier}  \textbf {47} (1997) 139--153.


\bibitem{Simon} J. Simon, Compact sets in the space $L^p(0,T;B)$, \textit{Ann. Mat. Pura Appl.} \textbf{146} (1987), 65--96. 


\bibitem{stoke} G. Stokes, On a difficulty in the theory of sound, \textit{Philos. Mag.} \textbf{33} (1848) 349--356.


\bibitem{VasseurYu} A. Vasseur and C. Yu, Existence of global weak solutions for 3D degenerate compressible Navier--Stokes equations, \textit{Invent. Math.} \textbf{206} (2016), 935--974.

\bibitem{XinZhu} Z. Xin and S. Zhu, Global well-posedness of regular solutions to the three-dimensional isentropic compressible Navier--Stokes equations with degenerate viscosities and vacuum,
\textit{Adv. Math.} \textbf{393} (2021), 108072.

\bibitem{Xin2021WellPosedness} Z. Xin and S. Zhu, Well-posedness of the three-dimensional isentropic compressible Navier--Stokes equations with degenerate viscosities and far field vacuum, \textit{J. Math. Pures Appl} \textbf{152} (2021), 94--144.


\end{thebibliography}
\end{document}